\documentclass{article}
\usepackage{graphicx}
\usepackage[margin=1in]{geometry}
\usepackage{amsmath,amsthm,amssymb,amsfonts,hyperref,physics,etoolbox,tikz,tensor,stmaryrd,tikz-cd,adjustbox,pdflscape}
\usepackage{slashed}
\usepackage[backend=biber,style=alphabetic,maxbibnames=99]{biblatex}
\newtheorem{theorem}{Theorem}[section]
\newtheorem{proposition}[theorem]{Proposition}
\newtheorem{corollary}[theorem]{Corollary}
\newtheorem{lemma}[theorem]{Lemma}
\newtheorem{assumption}[theorem]{Assumption}
\theoremstyle{definition}
\newtheorem{definition}[theorem]{Definition}
\newtheorem{remark}[theorem]{Remark}
\newtheorem{example}[theorem]{Example}
\theoremstyle{plain}
\newtheorem{thmx}{Theorem}

\newcommand{\g}{\mathfrak{g}}

\newcommand{\C}{\mathbb{C}}
\newcommand{\Z}{\mathbb{Z}}

\newcommand{\abgrp}{\mathbb{T}}
\newcommand{\Conn}{\mathrm{Conn}}
\newcommand{\cO}{\mathcal{O}}
\newcommand{\cV}{\mathcal{V}}
\newcommand{\tV}{\widetilde{\mathcal{V}}}
\newcommand{\hV}{\widehat{\mathcal{V}}}
\newcommand{\cW}{\mathcal{W}}
\newcommand{\tPi}{\widetilde{\Pi}}
\newcommand{\ff}{\mathcal{FF}}
\providecommand{\SF}{}\providecommand{\SB}{}
\renewcommand{\SF}{\mathcal{SF}}
\renewcommand{\SB}{\mathcal{SB}}
\newcommand{\sing}{\mathcal{M}}
\newcommand{\hei}{\mathcal{H}}

\newcommand{\fock}[2]{\mathcal{\pi}^{#1}_{#2}}
\newcommand{\voa}{V^1(\mathfrak{gl}(1|1))}
\newcommand{\uoa}{V^1(\mathfrak{sl}(1|1))}
\newcommand{\woa}{V^1(\mathfrak{gl}(1|1))\otimes\hei^A}
\newcommand{\hpsi}{\widehat{\psi}}
\newcommand{\hdelta}{\widehat{\delta}}
\newcommand{\lmodes}{\mathfrak{R}}
\newcommand{\lplus}{\slashed{\mathcal{V}}}
\newcommand{\cg}{\widehat{\mathfrak{ml}}(1|1)}
\newcommand{\Cat}{\mathcal{C}}
\newcommand{\tCat}{\widetilde{\mathcal{C}}}
\newcommand{\X}{\mathcal{X}}
\newcommand{\Y}{\mathcal{Y}}
\newcommand{\z}{\mathcal{Z}}
\newcommand{\Sp}{\mathcal{S}}
\newcommand{\charge}{\varrho}
\newcommand{\mono}{\mathfrak{M}}
\newcommand{\indfnc}[2]{\mathcal{I}^{#1}_{#2}}
\newcommand{\wa}{\mathsf{a}}
\newcommand{\wb}{\mathsf{b}}
\newcommand{\wC}{\mathsf{C}}
\newcommand{\wP}{\mathsf{p}}
\newcommand{\vP}{\mathsf{P}}
\newcommand{\vN}{\mathsf{N}}
\newcommand{\vE}{\mathsf{E}}
\newcommand{\vQ}{\mathsf{Q}}
\definecolor{newgreen}{RGB}{0,135,60}
\definecolor{vtwoblue}{RGB}{25,85,200}
\definecolor{eqred}{rgb}{0.80,0.05,0.05}
\makeatletter
\newcommand{\@authoraddresses}{}
\newcommand{\address}[1]{\g@addto@macro\@authoraddresses{\noindent\textsc{#1}\par}}
\newcommand{\email}[1]{\g@addto@macro\@authoraddresses{\noindent\textit{E-mail addresses}: \texttt{#1}.\par}}
\newcommand{\@printauthoraddresses}{\begingroup\renewcommand{\thefootnote}{}\long\def\@makefntext##1{##1}\footnotetext{\@authoraddresses}\endgroup}
\appto\maketitle{\@printauthoraddresses}
\makeatother

\title{Module categories for vertex superalgebras with a large centre and generic semisimplicity}
\author{Thomas Creutzig$^{\clubsuit}$, Andrea E. V. Ferrari$^{\spadesuit}$, Aiden Suter$^{\heartsuit}$}
\address{$^\clubsuit$Department Mathematik, Friedrich-Alexander Universit\"at Erlangen-N\"urnberg,
Erlangen, Germany}
\address{$^\spadesuit$DAMTP, University of Cambridge, Cambridge, United Kingdom}
\address{$^\heartsuit$IMJ-PRG, Universit\'e Paris Cit\'e, CNRS, Paris, France}
\email{thomas.creutzig@fau.de, andrea.e.v.ferrari@gmail.com~and~aidendsuter@gmail.com}

\begin{document}

\maketitle

\begin{abstract}
Given a vertex superalgebra $\mathcal{V}$ with an action of an algebraic group $G$ by automorphisms, Feigin and Lentner defined a vertex superalgebra $\tV$ whose centre contains $\mathcal{O}(\mathrm{Conn}_G(D))$, the algebra of functions on the space of $G$-connections on the formal disc $D$. Because of this large centre $\tV$ is not conformal, and its modules are families over connections on the punctured disc, so that suitable categories of them are in general difficult to define. We address the construction of such categories when $G=\mathbb{T}$ is a torus and the connections have a regular singularity. We first embed $\tV$ in a larger vertex superalgebra $\hV$, which is conformal if $\mathcal{V}$ is, by coupling to infinitesimal gauge transformations so that functions on connections are no longer central. Given an abelian category of $\hV$-modules satisfying mild conditions, we construct an exact, fully faithful functor to $\tV$-modules carrying an action of the regular gauge transformations, with an explicit quasi-inverse on its image. Specialising the connection yields $\mathbb{T}$-graded twisted $\mathcal{V}$-modules. For symplectic fermions, where $\tV=V^1(\mathfrak{sl}(1|1))$ and $\hV=V^1(\mathfrak{gl}(1|1))$, the conditions hold for the category $\mathcal{O}^{\mathrm{fin}}$ of Creutzig, McRae and Yang, and the resulting categories are semisimple precisely when the monodromy of the connection is non-trivial. Finally, we discuss how the functor arises as a BRST reduction, and its relation to gauging in the non-semisimple 3d topological field theories obtained by twisting $\mathcal{N}=4$ gauge theories.
\end{abstract}

\setcounter{tocdepth}{2}
\tableofcontents

\pagebreak
\section{Introduction} \label{sec:0}

Vertex Operator Algebras (VOAs) with a large centre have gained prominence at least since the work of Feigin and Frenkel on affine vertex algebras at critical level \cite{FeiginFrenkel1992,Frenkel2007}, motivated by the Geometric Langlands Program. In this context, given a finite-dimensional, simple complex Lie algebra $\g$, the centre of the vacuum module of the affine vertex algebra $V^{-h^\vee}(\g)$ was identified with functions on the space of opers on the formal disk $D$ for the Langlands dual group $^LG$
\begin{equation*}
    Z(V^{-h^\vee}(\g)) \cong \mathcal{O}(\mathrm{Op}_{^LG}(D))~.
\end{equation*}
Beilinson and Drinfeld \cite{BeilinsonDrinfeld} then used this identification to relate spaces of conformal blocks for $V^{-h^\vee}(\g)$ to D-modules on the moduli stack of holomorphic bundles \cite{FrenkelLectures2007}.

A more recent relation between vertex algebras and moduli spaces of flat connections comes from vertex superalgebras $\cV$ which are endowed with a group $G$ of non-inner automorphisms. One can then construct from such a $\cV$ a vertex superalgebra with a large centre $\tV$ \cite{FL2022,FL2025}, endowed with a homomorphism
\begin{equation*}
    \mathcal{O}(\Conn_{G}(D)) \rightarrow Z(\tV)~,
\end{equation*}
where $\mathcal{O}(\Conn_{G}(D))$ is the algebra of functions on the space of $G$-connections on the formal disc. The above families can be specialised to connections; for any two flat connections the underlying vector spaces of the respective vertex superalgebras $\tV$ are isomorphic, but their module structure changes.

In this paper we are interested in constructing categories of modules for these families of vertex superalgebras $\tV$. It follows from the above construction that certain categories of modules for the family $\tV$ will be categories of $\mathcal{O}(\Conn_G(D^\times))$-modules, where $\Conn_G(D^\times)$ is the space of flat $G$-connections on the formal punctured disc. We will take the connections to have regular singularities and restrict ourselves to the case in which $G = \abgrp = \C^\times$ is a complex torus. Heuristically, one expects a family of categories $\tCat$, whose specialisation to sufficiently generic connections is simpler, and in certain cases semisimple. We will loosely speak of the specialised categories as ``fibres''.

We address this problem in three parts. Part \ref{part:I} applies to any vertex superalgebra $\cV$ with an action of $\abgrp$. It constructs the family of categories by introducing a larger vertex superalgebra $\hV$, in which the functions on connections are no longer central, and restricting its modules to $\tV$-modules. Part \ref{part:II} studies the case of symplectic fermions $\cV=\SF$, where the larger vertex superalgebra is $\voa$, and using the results of \cite{CMY2022} that, deduces the generic fibres are semisimple. Part \ref{part:III} discusses the same example from the point of view of gauge theory, where $\SF$ arises by the BRST reduction.

\paragraph{The family and connections on the disc.} Let $\abgrp$ be a torus. Functions on $\Conn(D)=\C[\![z]\!]\,dz$ form the commutative Heisenberg vertex algebra $\hei^A=\C[A_{-1},A_{-2},\dots]$, whose modes are coordinate functions. That is, given a connection $a = \sum_{n\leq -1} a_n z^{-n-1} dz$, for $ m \leq -1$ we have $A_m(a) = a_m$. The algebra of functions on frames is $\cO(\abgrp[\![z]\!])$, which can be identified with the lattice vertex algebra $V_{\Z\alpha}$ of the lattice $\Z\alpha$ with zero form (Lemma \ref{lemma:arcs-lattice}, see also \cite{GN2026}). The family of Feigin and Lentner is
\begin{align*}
    &&\tV&=(\cV\otimes V_{\Z\alpha})^\abgrp~.&
\end{align*}
Intuitively, the fields of $\tV$ are those of $\cV$ dressed by the frames, and there is a map $\delta:\cV \rightarrow \tV$ given by $v \mapsto v \otimes e^{k\alpha}$ for $v\in\cV_k$, where $\cV_k$ is the weight-$k$ subspace of $\cV$ under the torus action. Their OPEs become corrected by functions over connections (Lemma \ref{lemma:torus-ope}). On modules for $\tV$, all the modes $A_n$, $n\in\Z$ may act, and so a module is a family over the space of connections on the punctured disc that may be singular at the origin. Let $a=\sum_na_nz^{-n-1}dz$ be such a connection, where again $A_m(a)=a_m$. The modules in this paper will be supported over the spaces
\begin{align*}
    &&\Conn_\mu(D^\times)&=\Big\{\Big(\frac{\mu}{z}+\sum_{n\geq1}a_{-n}z^{n-1}\Big)dz\Big\}~,& \mathcal{O}(\Conn_\mu(D^\times))&=\C[A_{-1},A_{-2},\dots]~,&
\end{align*}
of connections with a regular singularity of residue $\mu\in\C$, cut out by the equations $A_n=0$ for $n\geq1$ and $A_0=\mu$.

\paragraph{Perturbative flat gauging and a web of vertex superalgebras.} One of the main tools of this paper is the adjunction of infinitesimal gauge transformations to functions on connections. Let $\Pi\supset V_{\Z\alpha}$ be the lattice-type vertex algebra generated by $e^{\pm\alpha}$ and Heisenberg fields $A=\partial\alpha$, $B=\partial\beta$ with $A(z)B(w)\sim(z-w)^{-2}$, and put
\begin{align*}
    &&\hV&=(\cV\otimes\Pi)^\abgrp~,& N&=A+B~.&
\end{align*}
We call $\hV$ the \textit{perturbative flat gauging} of $\cV$, as this operation is tightly related to gauging bulk symmetries in $B$-twisted 3d $\mathcal{N}=4$ theories in a perturbative way~\cite{costelloHiggsCoulombBranches2018,costelloVertexOperatorAlgebras2019}; we will comment more on this relation below and in Appendix~\ref{app:3d}. For $v\in\cV_k$ the field $\delta(v)=v\otimes e^{k\alpha}\in \tV$ satisfies
\begin{align*}
    &&[N_n,\delta(v)(z)]&=k\,z^n\,\delta(v)(z)~,& [N_n,A(z)]&=nz^{n-1}~,&
\end{align*}
so $N_n$ can be interpreted as an infinitesimal gauge transformation with parameter $z^n$ (Lemma \ref{lemma:B-gauge}).

In $\hV$ the functions on connections are no longer central, and $\hV$ is conformal if $\cV$ has a conformal vector fixed by $\abgrp$. Therefore, better behaved categories of modules for it can in principle be accessible. In order to relate these categories to categories of modules for $\tV$, we introduce a third vertex superalgebra, obtained by gauging $\tV$ once more with a second copy $\tPi$ of $\Pi$. This is generated by $e^{\pm\gamma}$ and by fields $C=\partial\gamma$ and $D$, which can be interpreted as new functions on connections with respective gauge transformations. We then get a diagram:
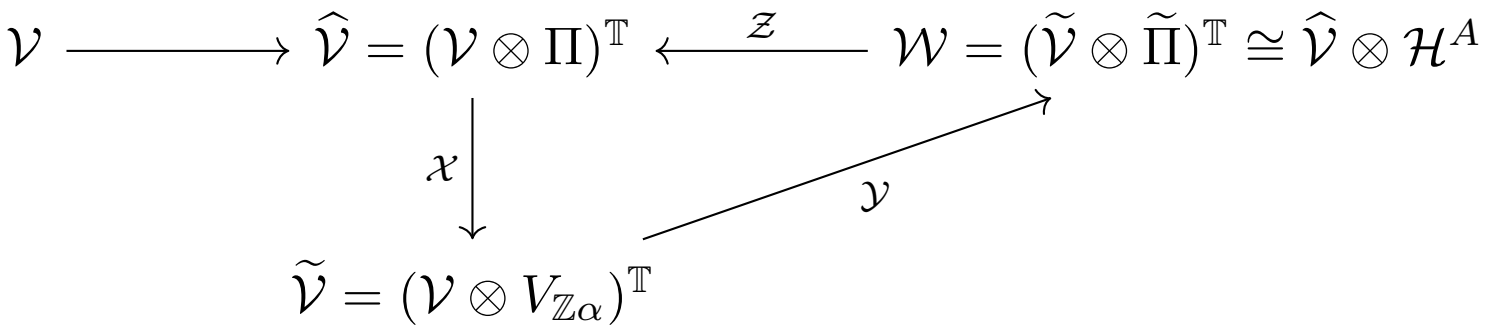
\begin{center}
    \[
\adjustbox{scale=1,center}{%
\begin{tikzcd}[row sep=scriptsize, column sep=scriptsize]
\cV \arrow[r] &[2em] \hV = (\cV\otimes\Pi)^\abgrp \arrow[dd,"\X"']  & & \arrow[ll,"\z"'] \cW=(\tV\otimes\tPi)^\abgrp\cong\hV\otimes\hei^A  \\
& && \\
 &  \tV  = (\cV \otimes V_{\Z\alpha})^\abgrp \arrow[uurr,"\Y"'] & &
\end{tikzcd}
}
\]
\end{center}
Here $\X$ denotes the passage to the subalgebra annihilated by the $A_n$, $n\geq0$. $\Y$ is the perturbative flat gauging of $\tV$, which adjoins a new connection $C(z)dz$ together with its gauge transformations and keeps the old one as a central field. Finally, $\z$ sets the old connection to zero (Section \ref{sec:third}). The physics intuition behind this triangle is that perturbative flat gauging in the presence of background connections should be equivalent to perturbative flat gauging, up to an overall base point.

\paragraph{Equivalence of categories.} Each of the three operations above gives a functor on modules, where $\X^\mu$ and $\z^\mu$ depend on the residue $\mu$:
\begin{align*}
    &&\X^\mu(M)&=\bigcap_{n\geq1}\ker A_n~,& \Y(X)&=\bigoplus_{\lambda\in\C}X^{(\lambda)}\otimes\fock{C,D}{0,\lambda}~,&\\
    &&\z^\mu(W)&=W\Big/\Big(\sum_{n\neq0}A_nW+(A_0-\mu)W\Big)~.&
\end{align*}
Here $X^{(\lambda)}$ is the eigenspace of $N_0$ with eigenvalue $\lambda$ and $\fock{C,D}{0,\lambda}$ is the Fock module on which $C_0$ and $D_0$ act by $0$ and $\lambda$. 

In Part~\ref{part:I} we prove that these functors provide equivalences of categories, as follows. The input for the construction is a category of modules for $\hV$ satisfying mild conditions (see (G1)--(G3) of Section \ref{sec:cat-general}), which, when $\hV$ is conformal, hold for categories of grading-restricted modules on which $A_0$ acts by $\mu$ and $N_0$ acts semisimply.\footnote{For the curious and impatient reader, $\Cat^\mu$ is a category of weak $\hV$-modules on which $A_0$ acts by $\mu$, the $A_n$ for $n\geq1$ act locally nilpotently, the $N_n$ for $n\geq1$ act locally nilpotently on $\X^\mu(M)$, the zero mode $N_0$ acts semisimply, and $\Cat^\mu$ is closed under isomorphisms, submodules, quotients and finite direct sums.} We can apply the functor $\X^\mu$ to this category, to get a category of $\tV$-modules. More precisely, given a module $M \in \Cat^\mu$, $\X^\mu(M)$ is preserved by the modes of $\tV$ and by $N_n$ with $n\geq0$, and so we call this structure a \textit{$\tV$-module with gauge action} (Definition \ref{def:gauge-module}). It is a module for the algebra $\lplus$ spanned by these modes. Our first main theorem is then the following.

\begin{thmx}[Proposition \ref{prop:fnc1}, Lemma \ref{lemma:structure}, Theorems \ref{thm:inv-func-all} and \ref{thm:specialise}, Corollary \ref{cor:family}]\label{thmx:A}
Let $\cV$ be a vertex superalgebra with an action of $\abgrp$, let $\mu\in\C$, and let $\Cat^\mu$ be as above.
\begin{enumerate}
    \item For $M$ in $\Cat^\mu$, we have $\C[N_{-1},N_{-2},\dots]\otimes\X^\mu(M)\cong M$. $\X^\mu$ is an exact and fully faithful functor from $\Cat^\mu$ to $\tV$-modules with gauge action. We write $\tCat^\mu$ for its essential image.
    \item Every $X$ in $\tCat^\mu$ is free over $\mathcal{O}(\Conn_\mu(D^\times))$. With $X_0=\{x\in X\mid N_nx=0\ \text{for all}\ n\geq1\}$, we have an isomorphism $\C[A_{-1},A_{-2},\dots]\otimes X_0\cong X$, under which $N_n$ acts as $n\,\partial/\partial A_{-n}$ for $n\geq1$.
    \item There are natural isomorphisms $\z^\mu\circ\Y\circ\X^\mu\cong\mathrm{Id}$ on $\Cat^\mu$ and $\X^\mu\circ\z^\mu\circ\Y\cong\mathrm{Id}$ on $\tCat^\mu$. Hence $\X^\mu:\Cat^\mu\to\tCat^\mu$ is an equivalence of abelian categories with quasi-inverse $\z^\mu\circ\Y$.
    \item The fibre $\Sp^\mu(X)=X/\sum_{n\geq1}A_{-n}X$ at the connection $\mu\,dz/z$ is a weak $\tV$-module on which $A(z)$ acts as $\mu/z$, graded by the eigenvalues of $N_0$. The functor $\Sp^\mu$ is exact, and fully faithful with respect to the maps of $\tV$-modules that preserve the grading. Hence, with $\mathcal{F}^\mu$ its essential image, $\Cat^\mu\simeq\tCat^\mu\simeq\mathcal{F}^\mu$.
    \item A short exact sequence in $\Cat^\mu$ splits if and only if its image under $\X^\mu$ splits as a sequence of modules for $\tV$ alone. As a functor to such modules, however, $\X^\mu$ is not full, and no non-zero object of $\tCat^\mu$ is semisimple as a module for $\tV$ alone.
\end{enumerate}
\end{thmx}

In other words, the objects of $\tCat^\mu$ are gauge-equivariant modules for $\tV$ supported on $\Conn_\mu(D^\times)$, and the objects of $\mathcal{F}^\mu$ are their fibres at $\mu\,dz/z$ (Lemma \ref{lemma:structure}). Although the first point already shows that $\X^\mu$ is an equivalence onto its image, with inverse given by induction, our construction realises inverses in terms of vertex algebra operations.

\paragraph{Symplectic fermions and semisimplicity.} In Part~\ref{part:II} we apply the above theorem to the case $\cV=\SF$ and deduce generic semisimplicity for a specific category of modules from the results of \cite{CMY2022}. The coupling of symplectic fermions to flat connections goes back to \cite{gaiottoTwistedCompactifications3d2018} and was discussed in \cite{GN2026}. The VOSA $\SF$ has generators $\chi^\pm$ of weight $\pm1$ under $\abgrp$, and the vertex superalgebras of the triangle are
\begin{align*}
    &&\tV&\cong\uoa~,& \hV&\cong\voa~,& \cW&\cong\woa~,&
\end{align*}
with $\psi^\pm=\delta(\chi^\pm)$, $E=A$ and $N=A+B$. We take as input the category $\Cat=\mathcal{O}^{\mathrm{fin}}_1$ of \cite{CMY2022}.\footnote{This is the category of finite-length grading-restricted generalised $\voa$-modules on which $N_0$ and $E_0$ act semisimply. It is the direct sum of its full subcategories $\Cat^\mu$ of modules on which $E_0$ acts by $\mu$, and these satisfy (G1)--(G3).} We use one further theorem of \cite{CR2013,CMY2022}:
\begin{itemize}
    \item[(C)] $\Cat^\mu$ is semisimple if and only if $\mu\notin\Z$; for $\mu\notin\Z$ its simple objects are the Verma modules $V_{\mu,\nu}$, $\nu\in\C$, and their parity shifts.
\end{itemize}
For $\SF$ the Lie superalgebra $\lplus$ can be replaced by the Lie subalgebra spanned by the modes of $\psi^\pm$ and $E$ and by the $N_n$ with $n\geq0$, which we denote $\cg\subset\widehat{\mathfrak{gl}}(1|1)$.

\begin{thmx}[Fibres and semisimplicity; Corollary \ref{cor:semisimple}, Theorem \ref{thm:sf-fibres}, extends \cite{FL2022}]\label{thmx:B}
Let $\cV=\SF$ and $\mu\in\C$, and let $\mathsf{A}_\mu$ be the superalgebra generated by odd elements $\chi^\pm_m$, $m\in\Z$, with relations $[\chi^+_m,\chi^-_n]=(m+\mu)\delta_{m+n,0}$ and $[\chi^\pm_m,\chi^\pm_n]=0$.
\begin{enumerate}
    \item The objects of $\mathcal{F}^\mu$ are $N_0$-graded $\mathsf{A}_\mu$-modules, that is, $\C$-graded modules for $\SF$ twisted by $e^{2\pi i\mu}$; moreover $\mathsf{A}_{\mu+1}\cong\mathsf{A}_\mu$, and $\mathcal{F}^0$ consists of graded $\SF$-modules, among them $\SF$ itself.
    \item The equivalent categories $\Cat^\mu\simeq\tCat^\mu\simeq\mathcal{F}^\mu$ are semisimple if and only if $\mu\notin\Z$.
    \item If $\mu\notin\Z$, every object of $\mathcal{F}^\mu$ is a semisimple $\mathsf{A}_\mu$-module, a finite direct sum of Fock modules, and every object of $\tCat^\mu$ is a semisimple $\cg$-module.
\end{enumerate}
\end{thmx}

Roughly speaking, connections with regular singularities modulo gauge transformations form $\C/\Z\cong\C^\times\ni q$, and one expects a fibration $\tCat \rightarrow \mathbb{C}^\times$ with generic semisimple fibres, whose fibre at $q=1$ is a category of modules for $\SF$. See also~\cite{FL2025,GN2026}.

\paragraph{Non-perturbative gauging, BRST reduction and locality.} Part \ref{part:III} is inspired by $A$-twisted (rather than $B$-twisted) 3d $\mathcal{N}=4$ abelian gauge theory bulk-boundary constructions~\cite{beemFreeFieldRealisation2023,ballin3dMirrorSymmetry2023}. It approaches the same deformation of $\SF$ by functions over background flat connections, and the corresponding generic semisimplicity statements, from the point of view of BRST reductions.

Before delving into the $A$-twist motivation, notice that in $\voa$ the field $E=A$ is a level-zero current, and a functor from $\voa$-modules to $\SF$-modules can be constructed by BRST reduction. To make closer contact with the $A$-twist motivation, however, one can  (still in the $B$-twist) extend $\voa$ by certain simple currents to obtain $\SB\otimes\ff$, a symplectic boson pair and a pair of free fermions, before reducing. We call this operation \emph{non-perturbative flat gauging}, and it gives the boundary VOSA of the $B$-twist of a gauged hypermultiplet.

By 3d mirror symmetry, the result is the boundary VOA for free linear matter valued in $T^*\C$ in the $A$-twist. The boundary VOSA has a diagonal current $E=S+G$ (where $S=:\!\beta\gamma\!:$ and $G =:\!f^+f^-\!:$ are currents in $\SB$ and $\ff$, respectively), whose BRST reduction defines the boundary VOSA of the $A$-twist of a $U(1)$ gauge theory, which is again $\SF$. See \cite{CR2013} and \cite{Creutzig:2011np} for the extension, \cite{costelloVertexOperatorAlgebras2019,beemFreeFieldRealisation2023,ballin3dMirrorSymmetry2023} for the boundary VOSAs, and \cite{intrilgatormirrorsymmetry} for mirror symmetry. In Part~\ref{part:III} we deform the BRST construction from $\voa$ to $\SF$, and from $\SB \otimes \mathcal{FF}$ to $\SF$, to study $\uoa$-modules and their specialisations from this point of view.

The starting point for the construction of module categories for these VOSAs has been the existence of simple current extensions from the singlet algebra \cite{ballin3dMirrorSymmetry2023,BN2024,GN2026}. This enables the use of lifting functors, and modules that survive BRST can be characterised in terms of monodromy conditions. For $\voa$, one can consider a chain
\begin{equation*}
    \sing \otimes \hei^S \subset \SB \subset \SF \otimes V_\Z^-~,
\end{equation*}
and we deform this chain by introducing additional currents.

Let $Z$ be a commutative Heisenberg field (which will play the role of $-E$ in $\uoa$), and $Y$ a field with $Z(z)Y(w)\sim(z-w)^{-2}$, and write $\fock{S}{s}$ and $\fock{Z,Y}{z,y}$ for the Fock modules on which $S_0$, respectively $(Z_0,Y_0)$, act by $s$, respectively $(z,y)$. The chain of extensions above deforms to a chain of vertex superalgebras 
\begin{equation*}
V_1=\sing\otimes\hei^S\otimes\hei^{Z,Y}\subset V_2\subset V_3\cong\voa\otimes V^-_\Z
\end{equation*}
(see Section \ref{sec:def-sce}). For $\lambda\in\C$ let $F_\lambda$ be the $\sing$-module obtained from the Fock module of weight $\lambda$ in the free field realisation of $\SF$. This lies in the block $\Cat_{\sing}^{[\lambda]}$, $[\lambda]\in\C/\Z$, of the category $\mathcal{O}^T_{\mathcal{M}(2)}$ of $\sing$-modules of \cite{CMY2023}.

\begin{thmx}[Theorem \ref{thm:brst-X}, Theorem \ref{thm:a-side}, Proposition \ref{prop:brst-def}]\label{thmx:C}
\leavevmode
\begin{enumerate}
    \item For $M$ in $\Cat^\mu$, the relative BRST cohomology of $M\otimes\C[Z_{-1},Z_{-2},\dots]$ for the current $E+Z$, with $Z_0$ acting by $-\mu$, is concentrated in degree zero, where it is naturally isomorphic to $\X^\mu(M)$ as a $\cg$-module. If instead $Z(z)$ is specialised to $-a(z)$ for a fixed connection $a\in\Conn_\mu(D^\times)$, the cohomology is the fibre of $\X^\mu(M)$ at $a$ (Remark~\ref{rem:other-fibres}), and for $a=\mu\,dz/z$ this fibre is $\Sp^\mu(\X^\mu(M))$.
    \item For $\lambda,s,z,y\in\C$ the $V_1$-module $F_\lambda\otimes\fock{S}{s}\otimes\fock{Z,Y}{z,y}$ lifts to a module for $V_3$ if and only if $s\in\Z$ and $\lambda+z\in\Z$, and on the lift $E_0$ acts by $\mu=-z$. The category $\Cat^\mu_{V_3}$ of the $V_3$-modules obtained in this way on which $E_0$ acts by $\mu$ is induced from the block $\Cat_{\sing}^{[\mu]}$, and it is semisimple if and only if $\mu\notin\Z$.
    \item The relative BRST cohomology of $\SB\otimes\ff\otimes\hei^Z$ for the shifted current $S+G+Z$ is concentrated in degree zero, where it is isomorphic to $\uoa$ through $\psi^+\mapsto[\beta f^+]$, $\psi^-\mapsto[\gamma f^-]$, $E\mapsto-[Z]$. With $\hei^{Z,Y}$ in place of $\hei^Z$ it is $\voa$, with $N\mapsto[G-Y-\tfrac12Z]$.
\end{enumerate}
\end{thmx}
Notice that the third statement is a statement about vertex superalgebras. Modules for $\SB\otimes\ff$ are not explicitly treated in this paper, although the reasoning should be similar (see Remark \ref{rem:brst-modules}). In summary, functions on connections of given monodromy shift the current of the BRST reduction, and the residue $\mu$ replaces the locality condition $\lambda\in\Z$ on the singlet constituent by $\lambda\in\mu+\Z$. A shift of the locality condition by the holonomy of a background connection was found in \cite[\S4.2]{GN2026}, for the boundary VOA of $U(1|1)$ Chern--Simons theory. Generically ($q \neq 1$) one selects semisimple blocks, whereas at trivial monodromy $(q=1)$ one selects the non-semisimple block that gives the modules of $\SF$. This provides an alternative and natural interpretation of generic semisimplicity in terms of locality conditions. 

\paragraph{Acknowledgements.} We would like to thank Christopher Beem, Tudor Dimofte and Simon Lentner for discussions. The work of Andrea E. V. Ferrari is supported by a Royal Society DH Fellowship \emph{A geometric 3dTFT/VOA correspondence} (award reference number DHF{\textbackslash}R1{\textbackslash}261117). The work of Aiden Suter is supported by the French National Research Agency (ANR) under the project ANR-24-CE40-3389 (GRAW).

\paragraph{Declaration on the use of AI.} A preliminary draft, produced without any use of AI, contained the constructions and the main results with proofs. It was reviewed with Claude Opus 5.5 and Claude Fable 5.2. The review suggested the introduction of the Lie superalgebra $\slashed{\mathcal{V}}$ to simplify some of the arguments. We used these models to improve the presentation, and to improve some of the arguments and respective proofs accordingly. The paper was then subjected to a final review by Astra 6.3.

\begin{landscape}
\begin{figure}[p]
\centering
\begin{tikzpicture}[>=cm to, y=0.88cm,
    lab/.style={inner sep=2pt,font=\footnotesize},
    eqline/.style={eqred,line width=0.8pt}]
 \node (F) at (0,0) {$\SF$};
 \node[eqred] (Ct) at (5.2,0) {$\uoa$};
 \node[eqred] (D) at (10,2.7) {$\voa\otimes\hei^A$};
 \node[eqred] (C) at (14.8,0) {$\voa$};
 \node (S) at (21,0) {$\SB\otimes\ff$};
 \draw[->] ([yshift=2.2pt]F.east) -- node[above,lab]{$(-\otimes V_{\Z\alpha})^{\abgrp}$} ([yshift=2.2pt]Ct.west);
 \draw[<-] ([yshift=-2.2pt]F.east) -- node[below,lab]{$(-)/\sum_{n\geq1}E_{-n}(-)$} ([yshift=-2.2pt]Ct.west);
 \draw[->,eqline] (Ct.north east) -- node[above left,lab,pos=0.45]{$\Y=(-\otimes\tPi)^{\abgrp}$} (D.south west);
 \draw[->,eqline] (D.south east) -- node[below left,lab,pos=0.5]{$\z=(-)/\sum_{n\geq1}A_{-n}(-)$} (C.north west);
 \draw[->,eqline] (C.west) -- node[below,lab]{$\X=\bigcap_{n\geq0}\ker E_n\;\textcolor{black}{\cong\;H^0_{E+Z}(-\otimes\hei^Z)}$} (Ct.east);
 \draw[->] ([yshift=2.2pt]C.east) -- node[above,lab,align=center]{add monopole\\[-1pt] operators} ([yshift=2.2pt]S.west);
 \draw[<-] ([yshift=-2.2pt]C.east) -- node[below,lab]{$H^0_{S+G+Z}(-\otimes\hei^{Z,Y})$} ([yshift=-2.2pt]S.west);
 \draw[->] (F.north) .. controls (2.0,5.7) and (12.8,5.7) .. node[above,lab,pos=0.5]{$(-\otimes\Pi)^{\abgrp}$\quad perturbative flat gauging} (C.north);
 \draw[->,dashed,line width=0.9pt] ([xshift=-3pt]F.north) .. controls (2.4,8.5) and (18.6,8.5) .. node[above,lab,pos=0.5]{\normalsize flat gauging} (S.north);
 \draw[->] (C.south) .. controls (12.6,-2.6) and (2.2,-2.6) .. node[lab,fill=white,pos=0.3]{$H^0_{E+Z}(-\otimes\C_0)=H^0_E(-)$} ([xshift=3pt]F.south);
 \draw[->] ([xshift=3pt]S.south) .. controls (18.6,-4.3) and (7.6,-4.3) .. node[below,lab,pos=0.5]{$H^0_{S+G+Z}(-\otimes\hei^Z)$} (Ct.south);
 \draw[->] ([xshift=-3pt]S.south) .. controls (18.4,-5.9) and (2.6,-5.9) .. node[below,lab,pos=0.5]{$H^0_{S+G}(-)$\quad ($A$-twist gauging)} ([xshift=-3pt]F.south);
\end{tikzpicture}
\caption[Vertex superalgebras]{The constructions of this paper for $\cV=\SF$. 
In red: the triangle of Part \ref{part:I}.
Dashed: not constructed in this paper.
}\label{fig:vertex superalgebra}
\end{figure}
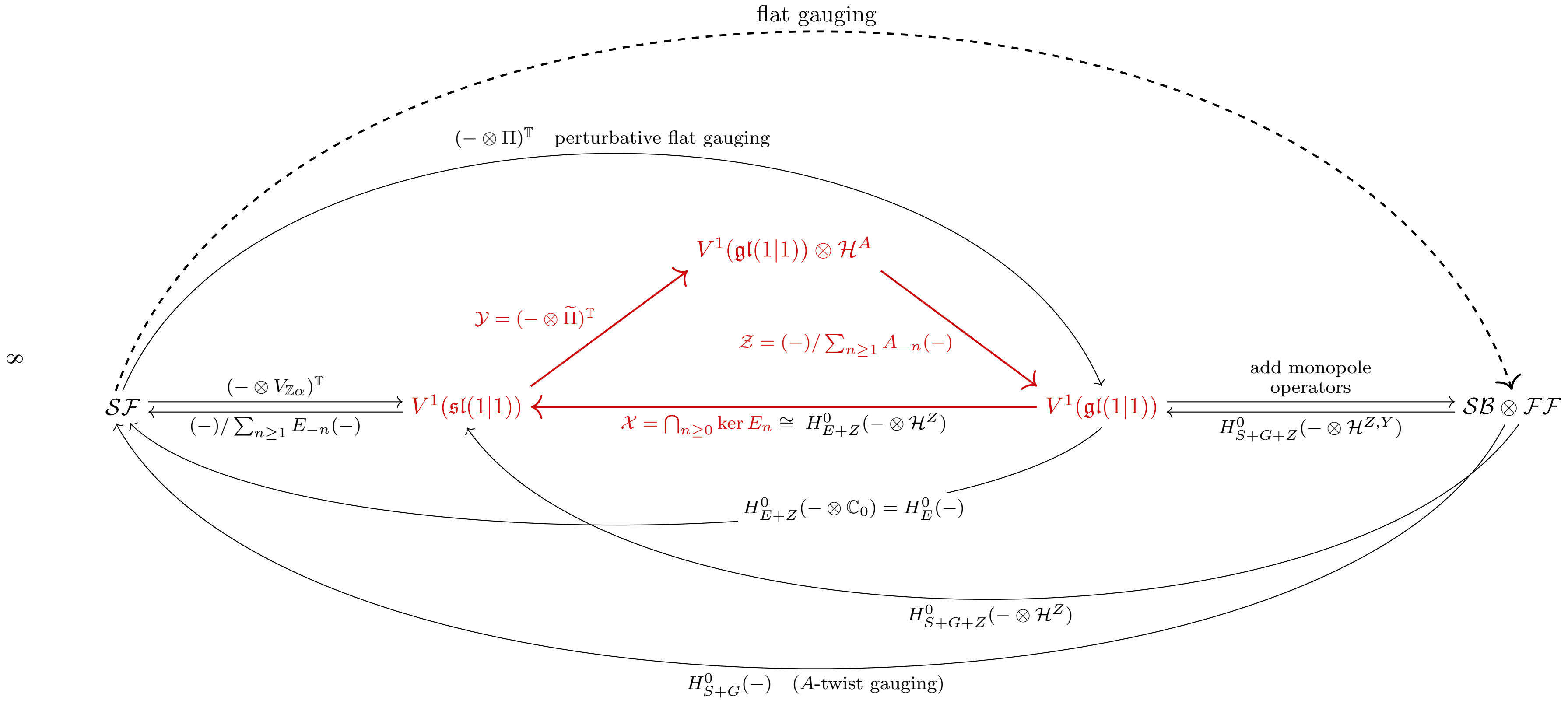
\begin{figure}[p]
\centering
\begin{tikzpicture}[>=cm to, y=0.88cm,
    lab/.style={inner sep=2pt,font=\footnotesize},
    eqline/.style={eqred,line width=0.8pt}]
 \node (F) at (0,0) {$\mathcal{F}^\mu$};
 \node[eqred] (Ct) at (5.2,0) {$\tCat^\mu$};
 \node[eqred] (D) at (10,2.7) {$\mathcal{D}^\mu$};
 \node[eqred] (C) at (14.8,0) {$\Cat^\mu$};
 \node (S) at (21,0) {$(\SB\otimes\ff)\text{-mod}^\mu$};
 \draw[->,dashed] ([yshift=2.2pt]F.east) -- node[above,lab]{$(-\otimes V_{\mu\beta+\C\alpha})^{\abgrp}$} ([yshift=2.2pt]Ct.west);
 \draw[<-] ([yshift=-2.2pt]F.east) -- node[below,lab]{$\Sp^\mu=(-)/\sum_{n\geq1}E_{-n}(-)$} ([yshift=-2.2pt]Ct.west);
 \draw[->,eqline] (Ct.north east) -- node[above left,lab,pos=0.45]{$\Y=\bigoplus_{[\nu]}\big((-)^{[\nu]}\otimes\tPi_{[\nu]}\big)^{\abgrp}$} (D.south west);
 \draw[->,eqline] (D.south east) -- node[below left,lab,pos=0.5]{$\z^\mu=(-)/\sum_{n\geq1}A_{-n}(-)$} (C.north west);
 \draw[->,eqline] (C.west) -- node[below,lab]{$\X^\mu\;\textcolor{black}{\cong\;H^0_{E+Z}(-\otimes\cO^Z_{-\mu})}$} (Ct.east);
 \draw[->,dashed] ([yshift=2.2pt]C.east) -- node[above,lab,align=center]{add monopole\\[-1pt] operators} ([yshift=2.2pt]S.west);
 \draw[<-,dashed] ([yshift=-2.2pt]C.east) -- node[below,lab]{$H^0_{S+G+Z}(-\otimes\fock{Z,Y}{-\mu,0})$} ([yshift=-2.2pt]S.west);
 \draw[->] (F.north) .. controls (2.0,5.7) and (12.8,5.7) .. node[above,lab,pos=0.5]{perturbative flat gauging} (C.north);
 \draw[->,dashed,line width=0.9pt] ([xshift=-3pt]F.north) .. controls (2.4,8.5) and (18.6,8.5) .. node[above,lab,pos=0.5]{\normalsize flat gauging} (S.north);
 \draw[->] (C.south) .. controls (12.6,-2.6) and (2.2,-2.6) .. node[lab,fill=white,pos=0.3]{$\Sp^\mu\circ\X^\mu\cong H^0_{E+Z}(-\otimes\C_{-\mu dz/z})$} ([xshift=3pt]F.south);
 \draw[->,dashed] ([xshift=3pt]S.south) .. controls (18.6,-4.3) and (7.6,-4.3) .. node[below,lab,pos=0.5]{$H^0_{S+G+Z}(-\otimes\cO^Z_{-\mu})$} (Ct.south);
 \draw[->,dashed] ([xshift=-3pt]S.south) .. controls (18.4,-5.9) and (2.6,-5.9) .. node[below,lab,pos=0.5]{$H^0_{S+G+Z}(-\otimes\C_{-\mu dz/z})$\quad ($A$-twist gauging)} ([xshift=-3pt]F.south);
\end{tikzpicture}
\caption[Module categories]{The constructions of Figure \ref{fig:vertex superalgebra} on modules, for a fixed residue $\mu$. Here $\mathcal{F}^\mu$ consists of $N_0$-graded modules for $\SF$ twisted by $q=e^{2\pi i\mu}$; $\tCat^\mu$ of gauge-equivariant families of $\uoa$-modules over $\Conn_\mu(D^\times)$; $\mathcal{D}^\mu$ is the image of $\Y$; $\Cat^\mu$ is the summand $E_0=\mu$ of $\Cat=\mathcal{O}^{\mathrm{fin}}_1$; and $(\SB\otimes\ff)\text{-mod}^\mu$ denotes (possibly twisted) modules for $\SB\otimes\ff$ on which the eigenvalues of $(S+G)_0$ lie in $\mu+\Z$. The dashed arrow from $\mathcal{F}^\mu$ to $\tCat^\mu$ indicates heuristically the quasi-inverse of $\Sp^\mu$ given in Theorem \ref{thm:specialise}(2). Here $V_{\mu\beta+\C\alpha}=\bigoplus_{\lambda\in\C}\hei^A e^{\mu\beta+\lambda\alpha}$ is the module of $V_{\Z\alpha}$, twisted for $\mu\notin\Z$, on which $A_0$ acts by $\mu$; on matched blocks the invariants pair $\hei^Ae^{\mu\beta+\lambda\alpha}$, $\lambda\in\nu+\Z$, with the eigenspace of $N_0$ for $\lambda$. The modules $\cO^Z_{-\mu}$ and $\C_{-\mu dz/z}$ of $\hei^Z$ are defined in Section \ref{sec:brst}. In red: the equivalence of Theorem \ref{thmx:A}(3). The solid arrows commute up to natural isomorphism. The remaining dashed arrows involve modules for $\SB\otimes\ff$, which are not treated in this paper; these arrows are expectations.}\label{fig:modules}
\end{figure}
\end{landscape}
\section{Conventions \& Preliminaries} \label{sec:1}
Throughout, all vector spaces are over $\C$.

\subsection{Vertex superalgebras}

In this paper, we use the standard notions of \textbf{vertex superalgebra} with vacuum vector $\ket{0}$, translation operator $T$ and fields
\begin{align*}
    &&u(z)&=Y(u,z)=\sum_{j\in \Z} u_j z^{-j-1}~.&
\end{align*}
We also use the standard notion of $\frac12\Z$-graded and of conformal vertex superalgebra, and of \textbf{vertex operator superalgebra (VOSA)}, a conformal vertex superalgebra whose weight spaces are finite-dimensional \cite{kacvertexalgebrasforbeginners,frenkelVertexAlgebrasAlgebraic2004}. Here $[\cdot,\cdot]$ always denotes the supercommutator. For the Virasoro field of a conformal vertex superalgebra we use the mode-indexing convention $L(z)=\sum_{j\in\Z} L_j z^{-j-2}$, so that $L_0$ is the grading operator and $L_{-1}=T$.

\begin{definition}
Let
\begin{align*}
    &&L&=\Z\alpha_1\oplus\dots\oplus\Z\alpha_r~,&
\end{align*}
be an integer lattice equipped with a symmetric bilinear form $\langle\cdot,\cdot\rangle$. The \textbf{Heisenberg vertex algebra} associated to this data is strongly generated by fields $\lbrace A_1,\dots,A_r\rbrace$ satisfying OPEs:
\begin{align*}
    &&A_i(z)A_j(w)&\sim \frac{\langle\alpha_i,\alpha_j\rangle}{(z-w)^2}~.&
\end{align*}
We denote this VA by $\hei^{A_1,\dots,A_r}$.
\end{definition}
Throughout this paper we use lowercase Greek letters to denote lattice variables and their capital Latin counterparts to denote the corresponding Heisenberg fields, $A=\partial\alpha$. The bilinear form is allowed to be degenerate. If it vanishes, the Heisenberg vertex algebra is commutative, and we call it a \textit{commutative Heisenberg algebra}. Highest weight representations for $\hei^{A_1,\dots,A_r}$ are given by \textbf{Fock modules}. The Fock module $\fock{A_1,\dots,A_r}{\mu_1,\dots,\mu_r}$ is induced from a highest weight vector $\ket{\mu_1,\dots,\mu_r}$ which is annihilated by the positive modes and on which the zero mode of $A_i$ acts by $\mu_i$; Fock modules are always labelled by these eigenvalues. Thus $\hei^{A_1,\dots,A_r}\cong \fock{A_1,\dots, A_r}{0,\dots,0}$, and for $\lambda\in L\otimes\C$ the vector $e^{\lambda}$ generates the Fock module with $\mu_i=\langle\alpha_i,\lambda\rangle$. If the fields $A_i$ are mutually orthogonal, then $\fock{A_1,\dots,A_r}{\mu_1,\dots,\mu_r}=\fock{A_1}{\mu_1}\otimes\dots\otimes \fock{A_r}{\mu_r}$. The \textbf{lattice vertex (super)algebra} associated to $L$ is the vertex (super)algebra structure on the vector space
\begin{align*}
    &&V_L&=\bigoplus_{\lambda\in L} \hei^{A_1,\dots,A_r}e^{\lambda}~,&
\end{align*}
strongly generated by the $A_i$ and the vertex operators $e^{\lambda}(z)$, $\lambda\in L$, with
\begin{align*}
    && A_i(z)e^{\lambda}(w)&\sim \frac{\langle\alpha_i,\lambda\rangle\,e^{\lambda}(w)}{z-w}~,& e^{\lambda}(z)e^{\lambda'}(w)&=(z-w)^{\langle\lambda,\lambda'\rangle}:\!e^{\lambda}(z)e^{\lambda'}(w)\!: ~, & Te^{\lambda}&=\sum_{i=1}^r \lambda_i\, (A_i)_{-1}e^{\lambda}~,&
\end{align*}
for $\lambda=\sum_i\lambda_i\alpha_i$. We use the same construction for sublattices and for the modules $\bigoplus_{\lambda\in\lambda_0+L}\hei^{A_1,\dots,A_r}e^{\lambda}$.

Let $\g$ be a finite-dimensional Lie superalgebra with basis $\lbrace J_1,\dots, J_r\rbrace$ and invariant bilinear form $(\cdot,\cdot)_\g$, let $\widehat{\g}$ be the associated affine Lie superalgebra, the central extension of $\g\otimes\C[t,t^{-1}]$ by $\C K$, and let $V^k(\g)$ be its vacuum representation at level $k\in \C$, induced from the one-dimensional representation of $\g\otimes\C[t]\oplus\C K$ on which $\g\otimes\C[t]$ acts by zero and $K$ acts by $k$. The \textbf{universal affine vertex superalgebra} of $\g$ at level $k$ is the vertex superalgebra structure on $V^k(\g)$ strongly generated by $J_1,\dots,J_r$ satisfying the OPE:
\begin{align*}
    &&J_a(z)J_b(w)&\sim \frac{[J_a,J_b](w)}{z-w}+\frac{k(J_a,J_b)_\g}{(z-w)^2}~.&
\end{align*}
In this paper, we are primarily concerned with the affine vertex superalgebras corresponding to the Lie superalgebra $\mathfrak{gl}(1|1)$ and $\mathfrak{sl}(1|1)$.
\begin{definition}
$\mathfrak{gl}(1|1)$ is the Lie superalgebra of endomorphisms of the super vector space $\C^{1|1}$. It has a basis $\{ N,E,\psi^+,\psi^-\}$, with $N$ and $E$ even and $\psi^+$ and $\psi^-$ odd, and non-trivial Lie superbracket relations
\begin{align*}
    &&[N,\psi^\pm]&=\pm\psi^\pm~,& [\psi^+,\psi^-]&=E~.&
\end{align*}
$\mathfrak{sl}(1|1)=\mathrm{span}_\C\{E,\psi^+,\psi^-\}$ is the Lie super-subalgebra of supermatrices with supertrace equal to zero.
\end{definition}
We use the bilinear form on $\mathfrak{gl}(1|1)$ determined by the charge matrix of an abelian 3d $\mathcal{N}=4$ gauge theory (see \cite{ballin3dMirrorSymmetry2023} and Appendix \ref{app:3d}), which also restricts to $\mathfrak{sl}(1|1)$; the resulting OPEs are \eqref{eqn: OPEs}. The generators of $V^k(\mathfrak{gl}(1|1))$ can be rescaled, and $N$ shifted by a multiple of $E$ \cite{CR2013}, so that for any $k\neq0$ we have $V^k(\mathfrak{gl}(1|1))\cong V^1(\mathfrak{gl}(1|1))$ and $V^k(\mathfrak{sl}(1|1))\cong V^1(\mathfrak{sl}(1|1))$.

We next define several free field vertex superalgebras that appear frequently throughout our constructions.

\begin{definition}
The \textbf{free fermion} vertex superalgebra, denoted $\ff$, is strongly generated by odd fields $f^+(z)$ and $f^-(w)$ satisfying the OPE
\begin{align*}
    &&f^+(z)f^-(w)&\sim \frac{1}{z-w}~.&
\end{align*}
It has a conformal vector which gives it the structure of a VOSA with generators of conformal weight $1/2$. The generators of the isomorphic $bc$-ghost system (but with different conformal weights, $1$ and $0$ respectively) used for BRST cohomology are denoted by $b$ and $c$. The \textbf{symplectic fermion} vertex superalgebra~\cite{Kausch2000,abe:az2orbifoldmodel}, which we denote $\SF$, is strongly generated by odd fields $\chi^+(z)$, $\chi^-(w)$ that satisfy the OPE
\begin{align}\label{eq:SFOPEs}
    &&\chi^+(z)\chi^-(w)& \sim \frac{1}{(z-w)^2}~.&
\end{align}
The \textbf{symplectic boson} vertex algebra, which we denote $\SB$, is strongly generated by two even fields $\beta(z)$, $\gamma(w)$ that satisfy the OPE
\begin{align*}
    &&\beta (z) \gamma (w)& \sim \frac{1}{z-w}~.&
\end{align*}
\end{definition}
There is an isomorphism $\SF\cong V^k(\mathfrak{psl}(1|1))$ for $k\neq 0$. $\SF$ is a VOSA with conformal vector $\chi^-_{-1}\chi^+_{-1}\ket{0}$, for which $\chi^\pm$ are weight one. The group $\abgrp=\C^\times$ acts on $\SF$ by $\tau\cdot\chi^\pm=\tau^{\pm1}\chi^\pm$, which fixes the conformal vector.
\begin{definition}\label{def:singlet}
The $\mathbf{p=2}$ \textbf{singlet algebra} $\sing$~\cite{Adamovic2003} is given by the $\abgrp$-orbifold of $\SF$~\cite{ballin3dMirrorSymmetry2023}:
\begin{align*}
    &&\sing&=\SF^{\abgrp}~.&
\end{align*}
\end{definition}
The singlet algebra has an interesting vertex tensor category of modules that is non-semisimple, but has become well-understood \cite{CMY2021,CMY2023}. It is used in Part \ref{part:III}.

\subsection{Modules and modes}\label{sec:modules}

\begin{definition}
Let $V$ be a vertex superalgebra. A \textbf{weak $V$-module} is a vector superspace $M$ equipped with an even linear map
\begin{align*}
    &&Y_M:V&\to \mathrm{End}(M)[\![z,z^{-1}]\!]~,& v&\mapsto Y_M(v,z)= \sum_{n\in\Z} v_n z^{-n-1}~,&
\end{align*}
such that $Y_M(\ket{0},z)=\mathrm{Id}_M$, for any $v\in V$ and $m\in M$ there exists $n_0$ such that $v_nm=0$ for all $n\geq n_0$, and the Jacobi identity holds. A morphism is an even linear map commuting with all modes. If $V$ is conformal, a \textbf{generalised $V$-module} is a weak module which is the direct sum of the generalised eigenspaces $M_h$, $h\in\C$, of $L_0$, and it is \textbf{grading-restricted} if in addition $\dim(M_h)<\infty$ and $M_{h+n}=0$ for any $h$ and $n\ll0$.
\end{definition}

 We use two standard facts, recorded in the following lemma \cite{kacvertexalgebrasforbeginners,frenkelVertexAlgebrasAlgebraic2004}.
\begin{lemma}\label{lem:standlem}
Let $R\subset V$ be a subspace which is stable under $T$ and under the products $(u,v)\mapsto u_jv$ for $j\geq0$. Then
\begin{enumerate}
    \item On every weak module the modes satisfy $[u_m,v_n]=\sum_{j\geq0}\binom{m}{j}(u_jv)_{m+n-j}$. The same formula makes the quotient $\mathrm{Lie}(R)$ of $R\otimes\C[t,t^{-1}]$ by the image of $T\otimes1+1\otimes\partial_t$ a Lie superalgebra, and every weak $V$-module is a module for it.
    \item If a subset $S\subset V$ generates $V$ (it need not be stable under $T$ or the products $u_jv$), an even linear map between weak $V$-modules which commutes with the modes of the elements of $S$ is a morphism of weak modules, because on every vector the modes of $u_jv$, $j\in\Z$, are finite linear combinations of products of modes of $u$ and of $v$.
\end{enumerate}
\end{lemma}
\subsection{Vertex tensor categories, simple currents and induction}\label{sec:simple-currents}

A category of modules $\Cat$ for a VOA $V$ is a \textit{vertex tensor category} if it has a fusion product given by (logarithmic) intertwining operators, satisfying an associativity condition~\cite{HL1994,HLZ8}; we refer to \cite{CKM2021} for the definitions, and to \cite{Huang:C1cofinite} for the fact that this structure exists on the category of $C_1$-cofinite grading-restricted generalised modules for a grading-restricted M\"obius vertex algebra $V$ (Appendix \ref{app:mobius}); the extension to vertex superalgebras is remarked in \cite[\S1]{Huang:C1cofinite}. Every vertex tensor category is a braided tensor category, whose tensor product we denote by $\otimes_V$.
\begin{definition}
An object $J$ in a vertex tensor category $\Cat$ of $V$-modules is a \textbf{simple current} if it is a simple $V$-module and there exists a simple object $J^{-1}$ in $\Cat$ such that $J\otimes_V J^{-1}\cong V$.
\end{definition}
Suppose $\{ J^\mu\}$ is a family of $V$-simple currents indexed by an abelian group $H$ such that $J^0\cong V$, $J^\mu\otimes_V J^\nu\cong J^{\mu+\nu}$ for any $\mu,\nu\in H$, and the tensor products are compatible with the parity grading and, if relevant, the conformal grading. Then a \textbf{simple current extension} is the vertex superalgebra
\begin{align*}
    &&W&=\bigoplus_{\mu\in H} J^\mu~,&
\end{align*}
with OPEs given by the product structure amongst the $J^\mu$~\cite{dongsimplecurrentsandextensions,CKL2019}. For example, the lattice VOA $V_\Z$ is an infinite-order simple current extension of a Heisenberg VOA by its Fock modules of integral weight. A \textbf{simple current fixed-point} is a simple object $M$ such that $J^\mu\otimes_V M\cong M$ for some $\mu\neq 0$; the vertex tensor categories we consider in this paper are fixed-point free.

\begin{example} The symplectic boson $\SB$ and symplectic fermion $\SF$ VOSAs introduced above can be constructed in terms of simple current extensions. It follows directly from Definition~\ref{def:singlet} that
\begin{align*}
    &&\SF \cong & \bigoplus_{i\in \mathbb{Z}} \sing_i~,&
\end{align*}
where the $\sing_i$ are simple modules for $\sing$. Like $\SF$, $\SB$ has a $\abgrp$-action, with $\beta$ and $\gamma$ of weights $-1$ and $1$, and its invariant subalgebra can also be expressed in terms of the singlet VA:
\begin{align*}
    && \SB^\abgrp&\cong \sing\otimes\hei^S~,&
\end{align*}
where the Heisenberg field $S=\,:\!\beta\gamma\!:$ corresponds to a lattice variable $\sigma$ satisfying $\langle \sigma,\sigma\rangle=-1$; see \cite[\S6]{linshawInvariantChiralDifferential2009}, \cite[\S4]{CR2013} and \cite[\S2.3]{ballin3dMirrorSymmetry2023}. It follows that
\begin{align}\label{eq:sb-dec}
    &&\SB &\cong \bigoplus_{i\in \mathbb{Z}} \sing_i\otimes \fock{S}{-i}~.&
\end{align}
\end{example}

For every pair of objects $X$ and $X'$ of $\Cat$ there exist
braiding isomorphisms $\mathfrak{B}_{X,X'}:X\otimes_{V} X'\to X'\otimes_{V} X$. The
\textbf{monodromy} between such a pair of objects is the endomorphism
$\mono_X^{X'}=\mathfrak{B}_{X',X}\circ \mathfrak{B}_{X,X'}$ of $X\otimes_{V} X'$.  An
indecomposable object $X$ has \textbf{charge} $\chi$, for a character $\chi:H\to\C^\times$,
if for every $\mu\in H$
\begin{align*}
    &&(\mono_{J^\mu}^X-\chi(\mu)\cdot\mathrm{Id}_{J^\mu\otimes_{V}X})^n&=0~,&
\end{align*}
for some $n\geq1$, and we write $\Cat^{(\chi)}$ for the full subcategory of objects all of
whose indecomposable summands have charge $\chi$ (cf.\
\cite[(8.24)]{ballin3dMirrorSymmetry2023}). The \textbf{monodromy-free} subcategory
$\Cat[1]\subset\Cat^{(1)}$ is the full subcategory of objects $X$ with
\begin{align*}
    &&\mono^X_{J^\mu}&=\mathrm{Id}_{J^\mu\otimes_VX}~,&
\end{align*}
for all $\mu\in H$ \cite[\S8.1]{ballin3dMirrorSymmetry2023}. It is closed under subobjects, quotients, finite direct sums and tensor products, but in general not under extensions. If the monodromies with the $J^\mu$ are scalars on indecomposable objects, as for the category $\Cat_{V_1}$ of Section \ref{sec:locality}, then every indecomposable object has a charge, $\Cat=\bigoplus_\chi\Cat^{(\chi)}$, and $\Cat[1]=\Cat^{(1)}$.

The simple current extension $W$ is a commutative algebra object~\cite{HKL2015}, \cite{CKM2021}, \cite{CMYdirectlimit} in the direct limit completion $\mathrm{Ind}(\Cat)$ of $\Cat$, whose objects are the generalised $V$-modules that are unions of submodules in $\Cat$. Under mild conditions on $\Cat$, $\mathrm{Ind}(\Cat)$ is cocomplete and inherits the vertex tensor category structure of $\Cat$, with tensor product cocontinuous in each factor \cite{CMYdirectlimit,McRaeNegron2026}; infinite order simple current extensions in such completions are treated in \cite{AugerRupert2018}. A $W$-module in $\mathrm{Ind}(\Cat)$ is an object $M$ with a morphism $\varphi_M:W\otimes_V M\to M$ satisfying the associativity and unit axioms; it is \emph{local} if $\varphi_M\circ\mono_W^M=\varphi_M$. Local modules are exactly the generalised modules for the vertex superalgebra $W$ \cite{HKL2015}, \cite{CKM2021}, \cite{CMYdirectlimit}, whereas on a non-local module the action of $W$ is multivalued, with monodromy measured by $\mono_W^M$ \cite{CLR2023}. Let $W\mathrm{-mod}(\Cat)$ be the category of not necessarily local $W$-modules in $\mathrm{Ind}(\Cat)$, $W\mathrm{-mod}_\mathrm{loc}(\Cat)$ its full subcategory of
local modules, viewed as generalised $W$-modules, and
\begin{align*}
    &&\mathcal{L}_W: \Cat&\to W\mathrm{-mod}(\Cat)~,& M&\mapsto W\otimes_V M~,&
\end{align*}
the \textit{induction functor}. An object induces to a local module if and only if it lies
in $\Cat[1]$ \cite[Prop.~2.65]{CKM2021}, so $\mathcal{L}_W$ restricts to 
\begin{align*}
    &&\mathcal{L}_W:\Cat[1]&\to W\mathrm{-mod}_\mathrm{loc}(\Cat)~.&
\end{align*}
\begin{theorem}[\cite{CKM2021,CMY2023b}]\label{thm:ind-functor}
    Let $V$ be a VOA and let $\Cat$ satisfy the conditions of \cite[Thm.~1.1]{CMYdirectlimit}. The category $W\mathrm{-mod}_\mathrm{loc}(\Cat)$ is a braided tensor category, and
    $\mathcal{L}_W:\Cat[1]\to W\mathrm{-mod}_\mathrm{loc}(\Cat)$ is a braided tensor functor. If $W$ is grading-restricted, this also holds for the vertex tensor structures. If the tensor product in $\Cat$ is exact and $\Cat$ is fixed-point free, then
    $\mathcal{L}_W$ is faithful, exact, preserves composition series and maps simple objects
    to simple objects.
\end{theorem}
The following result of \cite{Rupert2024} complements Theorem~\ref{thm:ind-functor}.
\begin{lemma}[{\cite[Lemma~3.7]{Rupert2024}}]\label{lemma:rup}
Let $W$ be a commutative algebra object in $\Cat$ that contains the unit object $V$ as a
summand. If $\mathcal L_W:\Cat\to W\mathrm{-mod}(\Cat)$ is exact, then it is strong exact.
\end{lemma}
In \cite{Rupert2024}, $W$ is an object of $\Cat$. The proof uses only that $\mathcal L_W$ is
exact and that $V$ is a summand of $W$, so it applies to a simple current extension
$W=\bigoplus_{\mu\in H}J^\mu$ in $\mathrm{Ind}(\Cat)$: $\mathcal L_W$ is exact because each
$J^\mu\otimes_V-$ is an equivalence, and $V=J^0$. Since $W\mathrm{-mod}_\mathrm{loc}(\Cat)$
is a full subcategory of $W\mathrm{-mod}(\Cat)$, the restriction
$\mathcal L_W:\Cat[1]\to W\mathrm{-mod}_\mathrm{loc}(\Cat)$ is strong exact as well. In
particular, induction along a simple current extension maps non-split short exact sequences
in $\Cat[1]$ to non-split ones.

\subsection{Strong exactness and the Weyl algebra}\label{sec:weyl}

In this section we provide a few technical results on (strong) exactness and Weyl algebras. We begin with the definition of strong-exact functor, 

\begin{definition}
An exact functor of abelian categories $\mathcal{F}:\Cat\to \mathcal{D}$ is called \textbf{strong exact} if any exact sequence $0\to A\to B\to C\to 0$ in $\Cat$ splits if and only if the exact sequence $0\to \mathcal{F}(A)\to\mathcal{F}(B)\to \mathcal{F}(C)\to 0$ splits in $\mathcal{D}$.
\end{definition}
In other words, a strong exact functor not only preserves exactness, it preserves splitting \textit{and} non-splitting of sequences. Notice that an exact and fully faithful functor is strong exact. In fact, a section of $\mathcal{F}(B)\to\mathcal{F}(C)$ is the image of a morphism $C\to B$, which is a section because $\mathcal{F}$ is faithful.

In the following, we use \cite{Coutinho} as a reference. Let $U$ be a unital associative (super)algebra over the complex numbers containing even elements $\wa_n, \wb_n$ for $n \in \mathbb Z_{>0}$, such that
\begin{align}\label{eqn:weyl-alg-relations}
    &&[\wa_n, \wb_m]&= \delta_{n, m}~, & [\wa_n, \wa_m]&= [\wb_n, \wb_m] = 0~,&
\end{align}
for any $n, m \in \mathbb Z_{>0}$. Let $\wC$ be the centralizer of the $\wa_n$,
\[
\wC := \{ u \in U \,|\, [u, \wa_n] = 0 \quad \text{for all} \ n \in \mathbb Z_{>0} \}.
\]
Let $U_\wb\subset U$ be the subalgebra of $U$ generated by the $\wb_n$. We assume that $U = U_\wb \cdot \wC$, that is every element of $U$ is a finite sum of products of elements in $U_\wb$ and $\wC$.
Let $U$-mod$^{\wa}$ be the category of $U$-modules $M$, such that each $\wa_n$ for $n\in\Z_{>0}$ acts locally nilpotently on $M$ and such that for every $m \in M$ one has $\wa_n m =0$ for all but finitely many $n \in \mathbb Z_{>0}$.
Set
\[
\Omega: U\text{-mod}^{\wa} \rightarrow \wC\text{-mod}, \qquad M \mapsto \bigcap_{n=1}^\infty \ker(\wa_n: M \rightarrow M), \qquad f \mapsto f|_{\Omega(M)}~.
\]

\begin{theorem}\label{thm:strong-exact}
    $\Omega$ is exact and fully faithful. In particular $\Omega$ is strong exact, that is $\Omega$ maps non-split short exact sequences to non-split short exact sequences. The same holds for $\Omega$ regarded as a functor to $\wC'$-modules, for any subalgebra $\wC'\subset \wC$ such that $U=U_\wb\cdot \wC'$.
\end{theorem}

We split the proof in several steps. First we study just a single Weyl algebra $\mathsf{W} = \left<\wa, \wb, 1\,|\, [\wa, \wb] =1\right>$ and $\mathsf{W}\text{-mod}^\wa$, the category of $\mathsf{W}$-modules such that $\wa$ acts locally nilpotently.
\begin{proposition}\label{prop:one-weyl}
    Let $M, M'$ be  in $\mathsf{W}\mathrm{-mod}^\wa$. Set $K = \ker(\wa)$. Then
    \begin{enumerate}
        \item $M = \bigoplus\limits_{j = 0}^\infty \wb^jK$,
        \item $\wb$ is injective and $\wa$ is surjective,
        \item $\wP = \sum\limits_{j=0}^\infty \frac{(-1)^j}{j!}\wb^j\wa^j$ is well-defined and satisfies $\wa\wP=0$, $\wP\vert_K = \mathrm{Id}_K$, $\wP^2=\wP$, $\mathrm{im}\, \wP = K$, $\ker \wP = \bigoplus\limits_{j=1}^\infty \wb^jK$,
        \item $\wP$ commutes with every $f \in \mathrm{Hom}_{\mathsf{W}\mathrm{-mod}^\wa}(M, M')$.
    \end{enumerate}
\end{proposition}
\begin{proof}
(1) Inductively one sees that $[\wa, \wb^m] = m \wb^{m-1}$. Thus for $u \in K$ one has
\begin{equation}\label{eq:ab-id}
    \wa^n\wb^m u = \begin{cases} \frac{m!}{(m-n)!} \wb^{m-n}u  & n \leq m \\ 0 & n > m \end{cases}
\end{equation}
Set $K_n = \ker \wa^{n+1}$, so that $M = \bigcup_{n=0}^\infty K_n$ as $\wa$ acts locally nilpotently on $M$. We prove inductively that $K_n = \sum_{m = 0}^n \wb^mK$. The case $n=0$ is the definition of $K = \ker(\wa)$. Consider $v \in K_n$ for $n>0$. Then $\wa v \in K_{n-1}$ and hence $\wa v = \sum_{m=0}^{n-1}\wb^mu_m$ for certain $u_m \in K$. Set $w = \sum_{m=0}^{n-1} \frac{\wb^{m+1}}{m+1}u_m$ so that by \eqref{eq:ab-id} $\wa v =\wa w$ and hence $v-w \in K$ and thus $v \in \sum_{m = 0}^n \wb^mK$. The sum is direct by \eqref{eq:ab-id}.

(2) follows from (1) and \eqref{eq:ab-id}.

(3) Let $v \in K_n$ then $\wa^{m}v =0$ for $m>n$ and so $\wP$ is well-defined on $v$. Using
$[\wa, \wb^m] = m \wb^{m-1}$
\[
\wa \wP = \sum\limits_{m=0}^\infty \frac{(-1)^m}{m!}\wa\wb^m\wa^m
= \sum\limits_{m=0}^\infty \frac{(-1)^m}{m!}\wb^m\wa^{m+1} + \sum\limits_{m=1}^\infty \frac{(-1)^m}{(m-1)!}\wb^{m-1}\wa^{m} = 0.
\]
$\wP\vert_K = \mathrm{Id}_K$ is clear. For $n>0$ and $u \in K$ we compute using \eqref{eq:ab-id}
\[
\wP \wb^n u = \sum\limits_{m=0}^\infty \frac{(-1)^m}{m!}\wb^m\wa^m\wb^nu
=  \sum\limits_{m=0}^n \frac{(-1)^m}{m!} \frac{n!}{(n-m)!} \wb^n u =
\wb^n u \sum\limits_{m=0}^n (-1)^m {n \choose{m}} = 0.
\]
The last identity is the binomial formula for $(1-x)^n$ evaluated at $x =1$.
This shows the remaining properties of (3), and (4) is clear from the definition of $\wP$.
\end{proof}
An immediate consequence is:
\begin{corollary}\label{cor:projection}
    Let $M \in $ $U$-mod$^{\wa}$ and set $\wP_n = \sum\limits_{j=0}^\infty \frac{(-1)^j}{j!}\wb_{n}^j\wa_n^j$. Then $[\wP_n, \wP_m] = [\wP_n, \wb_{m}] = [\wP_n, \wa_m] = 0$ for all $m \neq n$. If $v \in M$ satisfies $\wa_nv=0$ for all $n>r$, then $\wP_1\cdot \wP_2 \cdots \wP_rv \in \Omega(M)$ and this is independent of the choice of $r$. The map
    \[
    \mathsf{q} :  M  \rightarrow \Omega(M), \qquad v \mapsto  \wP_1\cdot \wP_2 \cdots \wP_rv
    \]
    is a projection and satisfies $f \circ \mathsf{q} = \mathsf{q} \circ f$ for any morphism $f$ in $U$-mod$^{\wa}$.
\end{corollary}
We can turn to the proof of Theorem \ref{thm:strong-exact}:
\begin{proof}
We continue with the set-up of the corollary. Set $M_r = \{ v \in M \ |\  \wa_nv = 0 \ \forall\  n>r \}$. Since for every $w \in M$ one has $\wa_nw =0$ for all but finitely many $n$ one has that $M = \bigcup_{r=0}^\infty M_r$. Each $M_r$ is stable under $\wa_1, \dots, \wa_r, \wb_{1}, \dots, \wb_{r}$. We apply the Proposition to $(\wa, \wb) = (\wa_r, \wb_{r})$. The kernel is by definition $M_{r-1}$  and so $M_r = \bigoplus_{m=0}^\infty \wb_{r}^m M_{r-1}$. Thus inductively $M_r \cong \mathbb C[\wb_{1}, \dots, \wb_{r}] \otimes_{\mathbb C}\Omega(M)$. Passing to the union over all $r$ gives $M \cong U_\wb \otimes_{\mathbb C}\Omega(M)$.

Let $ 0 \rightarrow M' \xrightarrow{f} M \xrightarrow{g} M'' \rightarrow 0$ be short exact in $U$-mod$^{\wa}$. $\Omega(f)$ is injective as it is the restriction of an injective map. $f$ is injective and commutes with every $\wa_n$, so that
\[
\ker(\Omega(g)) = f(M') \cap \Omega(M) = f\left(\{v \in M' \ | \ \wa_nv=0 \ \forall \ n>0\} \right) = \Omega(f)(\Omega(M')),
\]
i.e. $\Omega$ is left-exact. Let $v \in \Omega(M'')$ and choose $w \in M$ with $g(w) = v$.
By the corollary we have $\mathsf{q}(w) \in \Omega(M)$ and $g(\mathsf{q}(w))= \mathsf{q}(g(w)) = \mathsf{q}(v) = v$ and hence $\Omega(g)$ is surjective, that is $\Omega$ is also right-exact.

Let $f: M \rightarrow M'$ be a morphism of $U$-modules. If $\Omega(f) = 0$ then for $v \in M$ we have shown that $v = \sum_\alpha b_\alpha u_\alpha$ for certain $b_\alpha \in U_\wb$ and $u_\alpha \in \Omega(M)$. Since $f$ is a $U$-morphism $f(v) = f(\sum_\alpha b_\alpha u_\alpha) = \sum_\alpha f(b_\alpha u_\alpha) = \sum_\alpha b_\alpha f(u_\alpha) = 0.$  So $\Omega$ is faithful.

Let $\wC'\subset \wC$ be a subalgebra with $U=U_\wb\cdot \wC'$ (for instance $\wC'=\wC$) and let $g: \Omega(M) \rightarrow \Omega(M')$ be a morphism of $\wC'$-modules, then we can define $f: M \rightarrow M'$ via $f(\sum_\alpha b_\alpha u_\alpha) = \sum_\alpha b_\alpha g(u_\alpha)$ for $b_\alpha \in U_\wb$ and $u_\alpha \in \Omega(M)$ as before. This is well defined because $M\cong U_\wb\otimes_\C\Omega(M)$. Let $c \in \wC', b_\alpha \in U_\wb$. Since $U = U_\wb\cdot \wC'$ by assumption we have that $c\, b_\alpha = \sum_\beta b_\beta c_\beta$ for certain $c_\beta \in \wC', b_\beta \in U_\wb$. Let $u \in \Omega(M)$, then also $c_\beta u \in \Omega(M)$ and
\[
f(c\,b_\alpha u) = f(\sum_\beta b_\beta c_\beta u) = \sum_\beta f(b_\beta c_\beta u) = \sum_\beta b_\beta g(c_\beta u) = \sum_\beta b_\beta c_\beta g(u) = c\,b_\alpha g(u)= c\,f(b_\alpha u).
\]
So $f$ commutes with $\wC'$ as well as with $U_\wb$, and hence is a morphism of $U = U_\wb \cdot \wC'$-modules with $\Omega(f)=g$. Thus $\Omega$ is also full.

Finally let $ 0 \rightarrow M' \xrightarrow{f} M \xrightarrow{g} M'' \rightarrow 0$ be short exact such that its image under $\Omega$ splits with section $s: \Omega(M'') \rightarrow \Omega(M)$. Since $\Omega$ is fully faithful there exists a morphism $t: M'' \rightarrow M$ with $\Omega(t) = s$. Thus since $s$ is a section for $\Omega(g)$ we have $\Omega(g \circ t) = \Omega(g) \circ \Omega(t) = \Omega(g) \circ s = \mathrm{Id}_{\Omega(M'')}$. Again since $\Omega$ is fully faithful it follows that $g \circ t = \mathrm{Id}_{M''}$ so that the original sequence splits as well, i.e. $\Omega$ is strong exact.
\end{proof}

Taking coinvariants is not exact in general, but the following holds. 

\begin{proposition}\label{prop:coinvariants}
Let $U'$ be a unital associative algebra containing commuting elements $\wb_{n}$, $n\in\Z_{>0}$, such that $R=\C[\wb_{1},\wb_{2},\dots]$ is central in $U'$. For a $U'$-module $M$ write
\begin{align*}
    &&\overline{M}&=M\Big/\sum_{n\geq1}\wb_{n}M~,&
\end{align*}
for its coinvariants. This is again a $U'$-module.
\begin{enumerate}
    \item Let $0\to M'\to M\to M''\to0$ be an exact sequence of $U'$-modules such that $M''$ is free as an $R$-module. Then $0\to\overline{M'}\to\overline{M}\to\overline{M''}\to0$ is exact.
    \item Suppose that $M$ carries in addition commuting operators $\wa_n$, $n\in\Z_{>0}$, with $[\wa_n,\wb_{m}]=\delta_{n,m}$, which act locally nilpotently and such that every vector is annihilated by all but finitely many of them. Then multiplication gives an isomorphism $R\otimes_\C\Omega(M)\cong M$, where $\Omega(M)=\bigcap_n\ker \wa_n$. In particular $M$ is free over $R$, and the composite $\Omega(M)\hookrightarrow M\twoheadrightarrow\overline{M}$ is an isomorphism of vector spaces; it commutes with every operator on $M$ that commutes with all $\wa_n$ and all $\wb_{n}$.
\end{enumerate}
\end{proposition}
\begin{proof}
(1) We have $\overline{M}=\C\otimes_RM$, where $R$ acts on $\C$ through $\wb_{n}\mapsto0$. The long exact sequence of $\mathrm{Tor}^R_\bullet(\C,-)$ and $\mathrm{Tor}^R_1(\C,M'')=0$ give the claim. (2) The isomorphism $R\otimes\Omega(M)\cong M$ is the first step of the proof of Theorem \ref{thm:strong-exact}, which only uses the operators $\wa_n$ and $\wb_{n}$. Hence $\sum_n\wb_{n}M$ is the span of the $\wb_{n_1}\cdots \wb_{n_k}\Omega(M)$ with $k\geq1$, a complement of $\Omega(M)$. An operator commuting with the $\wa_n$ preserves $\Omega(M)$ and one commuting with the $\wb_{n}$ preserves $\sum_n\wb_{n}M$.
\end{proof}
\part{Perturbative flat gauging}\label{part:I}

In this part, $\cV$ is any vertex superalgebra with an action of the torus $\abgrp=\C^\times$ by automorphisms, and $\cV=\bigoplus_{k\in\Z}\cV_k$ is its decomposition into weight spaces.

\section{Coupling a vertex superalgebra to flat connections}\label{sec:FL}

In this section, connections on the (punctured) disc are denoted with lowercase latin letters, $d+a$ with $a \in \g[\![z]\!]dz$, and so are frames $f\in G[\![z]\!]$ (fundamental solutions).

\subsection{Large centres and connections on the disc}

We mainly follow~\cite{FL2025}. Let a group $G$ act on a vertex superalgebra $\cV$ by non-inner automorphisms. Connections $d+a$ on the trivial $G$-bundle over the formal disc form the affine space
\begin{equation*}
\Conn_{G}(D)=\mathfrak{g}[\![z]\!]\,dz~ .
\end{equation*}
A point $f\in G[\![z]\!]$ can be viewed as a flat frame together with a connection, that is a solution to $df+af=0$. The connection can then be determined from $f$ as $a=-(df)f^{-1}$. Two points determine the same connection if and only if they differ by right multiplication by a constant. Hence $G[\![z]\!]\to\Conn_G(D)$ is a $G$-torsor, and
\begin{equation*}
\mathcal{O}(G[\![z]\!])^G=\mathcal{O}(\mathfrak{g}[\![z]\!])~.
\end{equation*}
The algebra $\mathcal{O}(G[\![z]\!])$ together with the translation operator $T$, induced by $f(z)\mapsto\partial_zf(z)$, satisfies the axioms of a commutative vertex algebra. Following \cite{FL2025}, we set
\begin{equation*}
    \tV=\big(\mathcal{O}(G[\![z]\!])\otimes \cV\big)^{G}~.
\end{equation*}
In particular, an element of $\tV$ is a $\cV$-valued function on $G[\![z]\!]$. Now consider the linear map
\begin{equation*}
    \delta : \cV \rightarrow \tV
\end{equation*}
defined as
\begin{equation*}
    \delta(v) : G[\![z]\!] \rightarrow \cV~,\quad \delta (v) (f) = f(0)^{-1}\cdot v~,
\end{equation*}
where $\cdot$ denotes the non-inner action of $G$. The map $p\otimes v\mapsto p\,\delta(v)$ is a linear isomorphism 
\begin{equation*}
\mathcal{O}(\mathfrak{g}[\![z]\!])\otimes \cV\cong\tV~ .
\end{equation*}
This isomorphism, however, does not hold at the level of vertex algebras. 
Here and below, lower case letters denote points and upper case letters functions: $f$ is a frame and $a$ a connection, while $F(z)$ is the tautological series, with coefficients in $\mathcal{O}(G[\![z]\!])$, whose value at a point $f$ is $f(z)$, and $A(z)=-(\partial_zF(z))F(z)^{-1}$. The field of $\delta(v)$, which following the convention of Section~\ref{sec:1} we denote $\delta(v)(z)=Y(\delta(v),z)$, is $F(z)^{-1} \cdot v(z)$. Hence in the OPE of $\delta(u)(z)$ with $\delta(v)(w)$ the two fields are transformed by different group elements, which results in the appearance of the field $A(z)$.

\subsection{The torus case}

Let $G=\abgrp=\C^\times$. Let $A=\partial \alpha$ generate a commutative Heisenberg algebra $\hei^A$, and let $V_{\Z\alpha}=\bigoplus_{k\in\Z}\hei^Ae^{k\alpha}$ be the lattice vertex algebra of $\Z\alpha$ with zero bilinear form, $\langle\alpha,\alpha\rangle=0$, which is commutative. Let us write
\begin{equation*}
    \mathcal{O}(\abgrp[\![z]\!]) = \C [F_0^{\pm1}, F_1, F_2, \cdots]~,
\end{equation*}
where the $F_n$ are the coordinate functions, which send a point $f(z)=\sum_{n\geq0}f_nz^n$ to $f_n$, and
\begin{equation*}
    F(z) = \sum_{n\geq 0} F_nz^n~.
\end{equation*}

\begin{lemma}\label{lemma:arcs-lattice}
Identify $\Z\alpha$ with the character lattice of $\abgrp$ by letting $\alpha$ correspond to the character $c\mapsto c^{-1}$. Then:
\begin{enumerate}
    \item There is a unique isomorphism of commutative vertex algebras
    \begin{align*}
        &&\Phi:\mathcal{O}(\abgrp[\![z]\!])&\xrightarrow{\;\sim\;}V_{\Z\alpha}~,& \Phi(F_0)&=e^{-\alpha}~,&
    \end{align*}
    which sends $-\partial_z\log F(z)$ to $A(z)=\sum_{n\geq1}A_{-n}z^{n-1}$.
    \item Let $\abgrp$ act on $\abgrp[\![z]\!]$ by $f\mapsto cf$. Then $\Phi$ intertwines this action with the action of weight $-k$ on $\hei^Ae^{k\alpha}$, and
    \begin{align*}
        &&\mathcal{O}(\abgrp[\![z]\!])^\abgrp&=\C[F_n/F_0\mid n\geq1]\cong\hei^A~.&
    \end{align*}
    This is the algebra $\mathcal{O}(\mathfrak{t}[\![z]\!]\,dz)$ of functions of the connection $-d\log f$.
\end{enumerate}
\end{lemma}

\begin{proof}
Define functions $A_{-n}$, $n\geq1$, on $\abgrp[\![z]\!]$ by $-\partial_z\log F(z)=\sum_{n\geq1}A_{-n}z^{n-1}$. Then $A_{-n}$ equals $-nF_n/F_0$ plus a polynomial in the $F_k/F_0$ with $k<n$, and conversely
\begin{align}\label{eqn:g}
    &&F(z)&=F_0\,g(z)^{-1}~,& g(z)&=\exp\Big(\sum_{n\geq1}\frac{A_{-n}}{n}z^n\Big)~,&
\end{align}
so that $F_n$ is $F_0$ times a polynomial in $A_{-1},\dots,A_{-n}$. This change of variables is triangular, hence
\begin{align*}
    &&\mathcal{O}(\abgrp[\![z]\!])&=\C[F_0^{\pm1}]\otimes\C[A_{-1},A_{-2},\dots]&
\end{align*}
as algebras. As a commutative algebra, $V_{\Z\alpha}=\C[e^{\pm\alpha}]\otimes\C[A_{-1},A_{-2},\dots]$ with $e^{k\alpha}e^{l\alpha}=e^{(k+l)\alpha}$. Thus $F_0^k\mapsto e^{-k\alpha}$, $A_{-n}\mapsto A_{-n}$ defines an isomorphism of algebras $\Phi$. On the functions, translation acts on the tautological series by $TF(z)=\partial_zF(z)$, so $TF_0=F_1=-A_{-1}F_0$ and $TA_{-n}=nA_{-n-1}$. In $V_{\Z\alpha}$ we have $Te^{-\alpha}=-A_{-1}e^{-\alpha}$ and $TA_{-n}=nA_{-n-1}$. Both translation operators are derivations and they agree on generators, so $\Phi$ commutes with them. A commutative vertex algebra is the same as a commutative algebra with a derivation, so $\Phi$ is an isomorphism of vertex algebras. It is unique because $F_0^{\pm1}$ generates $\mathcal{O}(\abgrp[\![z]\!])$ as an algebra with derivation. For (2), under $f\mapsto cf$ every $F_n$ has weight one and the $A_{-n}$ are invariant, so $F_0^k\,p(A)$ has weight $k$, and the invariants are $\C[A_{-1},A_{-2},\dots]$.
\end{proof}

From now on we identify $\mathcal{O}(\abgrp[\![z]\!])$ with $V_{\Z\alpha}$ through $\Phi$. Then
\begin{align}\label{eqn:tV}
    &&\tV&=(\cV\otimes V_{\Z\alpha})^\abgrp=\bigoplus_{k\in\Z}\cV_k\otimes\hei^Ae^{k\alpha}~,& \delta(v)&=v\otimes e^{k\alpha}\quad\text{for }v\in\cV_k~,&
\end{align}
and $\hei^A=\cO(\Conn(D))$ is a central subalgebra of $\tV$. The modes $A_{-n}$, $n\geq1$, are the coordinate functions on $\Conn(D)=\C[\![z]\!]\,dz$. The OPEs of $\tV$ are those of $\cV$, corrected by the parallel transport of the connection.

\begin{lemma}\label{lemma:torus-ope}
Let $g(z)$ be as in \eqref{eqn:g}. For $u\in\cV_k$ and $v\in\cV$,
\begin{align*}
    &&\delta(u)(z)\,\delta(v)(w)&\sim\Big(\frac{g(z)}{g(w)}\Big)^{k}\sum_{j\geq0}\frac{\delta(u_jv)(w)}{(z-w)^{j+1}}~,& \Big(\frac{g(z)}{g(w)}\Big)^{k}&=\exp\Big(k\int_w^zA(x)\,dx\Big)~,&
\end{align*}
where the factor is expanded in powers of $z-w$,
\begin{align*}
    &&\Big(\frac{g(z)}{g(w)}\Big)^{k}&=1+k\,(z-w)\,A(w)+\frac{(z-w)^2}{2}\big(k\,\partial_wA+k^2A^2\big)(w)+\dots~.&
\end{align*}
In particular the pole of highest order is that of $\cV$, and if the OPE of $u$ with $v$ has at most a double pole, then
\begin{align*}
    &&\delta(u)(z)\,\delta(v)(w)&\sim\frac{\delta(u_1v)(w)}{(z-w)^2}+\frac{\delta(u_0v)(w)+k\,A(w)\,\delta(u_1v)(w)}{z-w}~.&
\end{align*}
\end{lemma}

\begin{proof}
We may assume $v\in\cV_l$. The field of $\delta(u)=u\otimes e^{k\alpha}$ is $u(z)\otimes e^{k\alpha}(z)$, and $e^{k\alpha}(z)$ is the multiplication by $F(z)^{-k}=e^{k\alpha}g(z)^k$. Hence $e^{k\alpha}(z)\,e^{l\alpha}(w)=\big(g(z)/g(w)\big)^k\,e^{(k+l)\alpha}(w)$, and the claim follows from the OPE of $u$ with $v$, since $u_jv\in\cV_{k+l}$. The expansion follows from $\partial_z\log g(z)=A(z)$.
\end{proof}

\subsection{Connections on the punctured disc and modules}\label{sec:conn-modules}

Connections on the formal punctured disc form the space
\begin{align*}
    &&\Conn(D^\times)&=\C(\!(z)\!)\,dz\ni a=\sum_{n\in\Z}a_nz^{-n-1}dz~,&
\end{align*}
where $a_n=0$ for $n$ large, and $\Conn(D)\subset\Conn(D^\times)$ is cut out by the defining relations $a_n=0$ for $n\geq0$. The modes $A_n$, $n\in\Z$, of the field $A(z)=\sum_nA_nz^{-n-1}$ are again the coordinate functions, $A_n(a)=a_n$. On $\tV$ itself the $A_n$ with $n\geq0$ vanish, but on a weak $\tV$-module $M$ they may act non-trivially. They commute with the modes of $\tV$ by the first statement in Lemma~\ref{lem:standlem}, and every vector is annihilated by $A_n$ for $n$ large. Thus $M$ is a module over the functions on $\Conn(D^\times)$, that is, a family of vector spaces over this space, whose fibre at a point $a$ is
\begin{align*}
    &&M_a&=M\Big/\sum_{n\in\Z}(A_n-a_n)M~.&
\end{align*}
The fibre is a weak $\tV$-module on which the field $A(z)$ acts as the series $\sum_na_nz^{-n-1}$. Such modules are proposed in \cite{FL2025} as the modules of $\cV$ twisted by the connection $d+a$. The fibre is defined for every module but may vanish: if for instance $A_n$ acts nilpotently, then $M_a=0$ unless $a_n=0$. The modules of this paper are supported on the subspaces
\begin{align*}
    &&\Conn_\mu(D^\times)&=\Big\{\Big(\frac{\mu}{z}+\sum_{n\geq1}a_{-n}z^{n-1}\Big)dz\Big\}=\mu\frac{dz}{z}+\Conn(D)~,& \mu&\in\C~,&
\end{align*}
of connections with a regular singularity of residue $\mu$. This is an affine space $\Conn_\mu(D^\times)$ with algebra of functions $\cO(\Conn_\mu(D^\times))=\C[A_{-1},A_{-2},\dots]$. We will use the notation $\mathcal{O}^A_\mu = \mathcal{O}(\Conn_\mu(D^\times))$.

\section{Perturbative flat gauging}\label{sec:gauging}

The vertex algebra $\tV$ is a family over the space of connections on the disc, and as a consequence it has a large centre. It is not a VOSA (Proposition \ref{prop:gauge-vertex superalgebra}). In this section, we introduce a larger vertex superalgebra $\hV$, which contains fields that pair non-trivially with the central subalgebra $\hei^A$, and show that these can be construed as gauge transformations for the functions on connections. This will facilitate the construction of categories of modules for $\tV$. 

\subsection{Gauge transformations}

In the following, $A$ will be the Heisenberg field introduced before, and $V_{\Z\alpha}$ the associated lattice vertex algebra. Let $B$ be a second Heisenberg field, and $\beta$ be its respective lattice variable. We assume $\langle\alpha,\beta\rangle=1$ and $\langle\beta,\beta\rangle=0$. Then
\begin{align*}
    &&A(z)B(w)&\sim\frac{1}{(z-w)^2}~,& B(z)B(w)&\sim0~,& [B_m,A_n]&=m\,\delta_{m+n,0}~,& [B_m,B_n]&=0~.&
\end{align*}
Let $\hei^{A,B}$ be the Heisenberg vertex algebra generated by $A$ and $B$, and let
\begin{equation*}
    \Pi=\bigoplus_{k\in\Z}\hei^{A,B}e^{k\alpha}~,
\end{equation*}
be the vertex algebra generated by $\hei^{A,B}$ and $e^{\pm\alpha}$. It contains $V_{\Z\alpha}$, and $B_0$ acts on $e^{k\alpha}$ by $k$. The modes of $B$ act on $\cV\otimes\Pi$, which contains $\tV$.

Now let $\mathfrak{t}\cong \C$ be the Lie algebra of $\abgrp$. Let $t \in \mathfrak{t}$. Then infinitesimal gauge transformations generated by $tz^m$ transform the connection as $a \mapsto a+ td(z^m)$. Thus, $t z^m$ acts on functions by $t m\,\partial /\partial A_{-m}$.

\begin{lemma}\label{lemma:B-gauge}
The mode $B_m$, $m\in\Z$, acts on $A$ as the infinitesimal gauge transformation with parameter $z^m$. That is,
\begin{equation*}
    [B_m,A(w)]=\partial_w(w^m)~.
\end{equation*}
Moreover, on fields $\delta(v) \in \tV$ with $v\in\cV_k$,
\begin{equation*}
[B_m,\delta(v)(w)]=k\,w^m\,\delta(v)(w)~.
\end{equation*}
\end{lemma}
\begin{proof}
The first formula is $[B_m,A_n]=m\,\delta_{m+n,0}$. Since $d(z^m)=m\,z^{m-1}dz$, the connection $a+t\,d(z^m)$ differs from $a$ only in the coordinate $a_{-m}$, which becomes $a_{-m}+tm$. Thus, the parameter $z^m$ acts on functions by $m\,\partial/\partial A_{-m}$, which has the same commutators with the $A_n$ as $B_m$. The second formula follows from $B(z)\,e^{k\alpha}(w)\sim k\,e^{k\alpha}(w)(z-w)^{-1}$, since the field of $\delta(v)=v\otimes e^{k\alpha}$ is $v(w)\otimes e^{k\alpha}(w)$.
\end{proof}
The gauge transformations generated by the modes $B_m$ can be divided into three categories. The $B_m$ with $m\geq1$ are the regular gauge transformations, which move a connection within $\Conn_\mu(D^\times)$. The $B_{-m}$ with $m\geq1$ are the polar ones, which move it out of $\Conn_\mu(D^\times)$. The zero mode $B_0$ is the constant gauge transformation, which leaves connections unchanged but measures the charge under $\abgrp$. In summary, the modes of $\hei^A$ generate the coordinate functions on connections, and $\hei^{A,B}$ adjoins to them the gauge transformations.

\subsection{The gauged algebra}

We let $\abgrp$ act on $\hei^{A,B}e^{k\alpha}$ with weight $-k$, as in Lemma \ref{lemma:arcs-lattice}, and put
\begin{align*}
    &&\hV&=(\cV\otimes\Pi)^\abgrp=\bigoplus_{k\in\Z}\cV_k\otimes\hei^{A,B}e^{k\alpha}~,&
\end{align*}
and set $N=A+B$. Inspired by boundary VOSAs of $B$-twisted abelian gauge theories~\cite{costelloHiggsCoulombBranches2018,costelloVertexOperatorAlgebras2019,ballin3dMirrorSymmetry2023} (see Appendix~\ref{app:3d} for more details), we call $\hV$ the \textit{perturbative flat gauging} of $\cV$. As the field of gauge transformations is only determined up to adding a multiple of $A$, which is central in $\tV$, we now shift to the field $N$ in such a way that in the special case $\hV\cong \voa$ it becomes a standard generator. 

\begin{proposition}\label{prop:gauge-vertex superalgebra}
\leavevmode
\begin{enumerate}
    \item The subspace of $\hV$ annihilated by the modes $A_n$, $n\geq0$, is the vertex subalgebra $\tV$ of \eqref{eqn:tV}, and multiplication gives an isomorphism $\C[N_{-1},N_{-2},\dots]\otimes\tV\cong\hV$.
    \item $\hV$ is generated by $\tV$ and the field $N$, and for $m,n\in\Z$ and $v\in\cV_k$
    \begin{align}\label{eqn:N-gauge}
        &&[N_m,\delta(v)(z)]&=k\,z^m\,\delta(v)(z)~,& [N_m,A(z)]&=m\,z^{m-1}~,& [N_m,N_n]&=2m\,\delta_{m+n,0}~.&
    \end{align}
    In particular, the modes $N_j$ with $j\geq0$ preserve $\tV$. $N_0$ acts by $k$ on $\cV_k\otimes\hei^Ae^{k\alpha}$, and $N_j$ acts as $j\,\partial/\partial A_{-j}$ for $j\geq1$.
    \item If $\cV$ is conformal with a conformal vector $\omega$ fixed by $\abgrp$, then $\hV$ is conformal with conformal vector $\omega+A_{-1}B_{-1}\ket{0}$, for which $A$, $B$ and $N$ are primary of weight one and $\delta$ preserves weights. The subalgebra $\tV$ is not conformal.
\end{enumerate}
\end{proposition}
\begin{proof}
(1) We have $\hei^{A,B}e^{k\alpha}=\C[A_{-n},B_{-n}\mid n\geq1]\,e^{k\alpha}$, on which $A_n$ acts as $n\,\partial/\partial B_{-n}$ for $n\geq1$ and $A_0$ acts by $\langle\alpha,k\alpha\rangle=0$. So the joint kernel of the $A_n$, $n\geq0$, is $\C[A_{-1},A_{-2},\dots]e^{k\alpha}$, and $\C[A_{-n},B_{-n}]=\C[N_{-n}]\otimes\C[A_{-n}]$. (2) The first claim follows from (1). The field $A$ commutes with $\cV$, with itself and with $e^{k\alpha}$, so \eqref{eqn:N-gauge} follows from Lemma \ref{lemma:B-gauge} and from $[N_m,N_n]=[A_m,B_n]+[B_m,A_n]$. The last statement is \eqref{eqn:N-gauge} applied to the vacuum, using that $\tV$ is spanned by the vectors $p(A_{-1},A_{-2},\dots)\,\delta(v)$, see \eqref{eqn:tV}. (3) The vector $A_{-1}B_{-1}\ket{0}$ is the standard conformal vector of $\Pi$, for which $e^{k\alpha}$ has weight $\tfrac12\langle k\alpha,k\alpha\rangle=0$. If $\tV$ had a conformal vector, then $T=L_{-1}$ would be a mode of a field of $\tV$ and would commute with $A_{-1}$, which is central, whereas $[T,A_{-1}]=A_{-2}\neq0$.
\end{proof}

Thus $\hV$ is the extension of the family $\tV$ by its infinitesimal gauge transformations. It is generated by $\tV$ and $N$ (Proposition~\ref{prop:gauge-vertex superalgebra}(2)), and the modes $N_n$, $n\in\Z$, span a Heisenberg central extension of the Lie algebra $\C[z,z^{-1}]$ of gauge transformations on the punctured disc, acting by \eqref{eqn:N-gauge}. A module for $\hV$ is in particular a module for $\tV$, that is a family over connections, together with a compatible action of this Lie algebra. In $\hV$ the functions on connections are no longer central, and $\hV$ is conformal when $\cV$ has a conformal vector fixed by $\abgrp$, so it may have better behaved categories of modules. Categories of modules for $\tV$ can then be derived from these.

\subsection{Gauging in the presence of the background: a third algebra}\label{sec:third}

Notice that $\abgrp$ acts again on $\tV$, and that the weight-$k$ space of this action is $\cV_k\otimes\hei^Ae^{k\alpha}$. The construction can therefore be applied to $\tV$ itself. By Proposition \ref{prop:gauge-vertex superalgebra} this is the action generated by $N_0$. Let $\tPi$ be a second copy of $\Pi$, generated by $e^{\pm\gamma}$ and by Heisenberg fields $C=\partial\gamma$ and $D$, with
\begin{align*}
    &&C(z)D(w)&\sim\frac{1}{(z-w)^2}~,& C(z)C(w)&\sim0~,& D(z)D(w)&\sim0~,&
\end{align*}
so that $\tPi=\bigoplus_{k\in\Z}\hei^{C,D}e^{k\gamma}$. Here $D_0$ acts on $e^{k\gamma}$ by $k$, $C_0$ acts by zero, and $\abgrp$ acts on $\hei^{C,D}e^{k\gamma}$ with weight $-k$. We put
\begin{align*}
    &&\cW&=(\tV\otimes\tPi)^\abgrp=\bigoplus_{k\in\Z}\cV_k\otimes\hei^Ae^{k\alpha}\otimes\hei^{C,D}e^{k\gamma}~.&
\end{align*}
In $\cW$ the field $A$ is still central. The matter fields are now coupled to two connections, the background $A$ and the new connection $C$, which is gauged perturbatively, in the sense introduced above.

\begin{proposition}\label{prop:third}
For $v\in\cV_k$, that is a vector in the weight $k$ subspace under the $\abgrp$-action, put
\begin{align}\label{eqn:primed}
    &&\delta'(v)&=\delta(v)\otimes e^{k\gamma}~,& A'&=A+C~,& N'&=C+D~.&
\end{align}
These fields generate a vertex subalgebra of $\cW$ isomorphic to $\hV$, in which they play the roles of $\delta(v)$, $A$ and $N$. It commutes with the commutative Heisenberg algebra $\hei^A$ generated by $A$, and multiplication gives an isomorphism of vertex superalgebras
\begin{align}\label{eqn:woa-voa}
    &&\cW&\cong\hV\otimes\hei^A~.&
\end{align}
\end{proposition}
\begin{proof}
Put $B'=N'-A'=D-A$. The fields $A'$ and $B'$ have the OPEs of $A$ and $B$, and $e^{k(\alpha+\gamma)}=e^{k\alpha}\otimes e^{k\gamma}$ has the OPEs with $A'$, $B'$ and with $e^{l(\alpha+\gamma)}$ that $e^{k\alpha}$ has with $A$, $B$ and $e^{l\alpha}$. Hence, as $\Pi$ is simple, these fields generate a copy $\Pi'$ of $\Pi$ inside $V_{\Z\alpha}\otimes\tPi$, compatibly with the actions of $\abgrp$, and $\bigoplus_k\cV_k\otimes\hei^{A',B'}e^{k(\alpha+\gamma)}\subset\cW$ is a copy of $(\cV\otimes\Pi)^\abgrp=\hV$ in which $\delta'(v)$, $A'$ and $N'=A'+B'$ play the stated roles. The field $A$ has regular OPE with $A'$, $B'$, $e^{k(\alpha+\gamma)}$ and $\cV$. Finally $\C[A'_{-n},B'_{-n}]\otimes\C[A_{-n}]=\C[A_{-n},C_{-n},D_{-n}]$, so multiplication is bijective.
\end{proof}

Since the factor $\hei^A$ is central, the ideal of $\cW$ generated by $A$ is $\sum_{n\geq1}A_{-n}\cW$, and the quotient is identified with $\hV$. We label the constructions as follows:
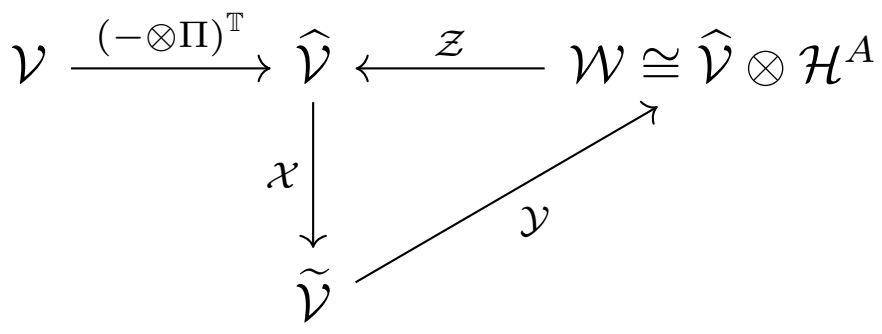
\begin{center}
    \[
\adjustbox{scale=1,center}{%
\begin{tikzcd}[row sep=scriptsize, column sep=scriptsize]
\cV \arrow[r,"(-\otimes\Pi)^\abgrp"] &[2em] \hV \arrow[dd,"\X"']  & & \arrow[ll,"\z"'] \cW\cong\hV\otimes\hei^A  \\
& && \\
 &  \tV \arrow[uurr,"\Y"'] & &
\end{tikzcd}
}
\]
\end{center}
with $\X(\cdot)=\bigcap_{n\geq0}\ker A_n$, $\Y(\cdot)=(\cdot\otimes\tPi)^\abgrp$ and $\z(\cdot)=(\cdot)/\sum_{n\geq1}A_{-n}(\cdot)$. Thus $\Y$ adjoins a new connection $C(z)dz$ together with its gauge transformations, after which the matter fields see the connection $A'=A+C$, and $\z$ sets the old connection to zero. The physical intuition behind the diagram can be encapsulated into the slogan that perturbative flat gauging in the presence of a background connection is the same as perturbative flat gauging up to the choice of a reference point.

\begin{remark}\label{rem:arrows}
The arrows of the diagram denote operations on vertex superalgebras, and only $\z$ is a vertex superalgebra homomorphism. The diagram is commutative in the sense that the three operations of the triangle, applied in turn to $\hV$, return $\hV$. Accordingly, the functors on modules we will define in Section \ref{sec:equivalence} are not pullbacks along homomorphisms.
\end{remark}

\section{The equivalence of categories}\label{sec:equivalence}

We now turn the above constructions between vertex superalgebras into functors, and prove an equivalence of categories between a category of $\hV$-modules that satisfies mild assumptions and a certain category of $\tV$-modules with gauge action (Definition~\ref{def:gauge-module}).

\subsection{Modules with gauge action}\label{sec:cat-general}

By Proposition \ref{prop:gauge-vertex superalgebra} the subspace 
\begin{align*}
    &&R&=\tV\oplus\bigoplus_{n\geq1}\C N_{-n}\ket{0}\subset\hV~&
\end{align*}
generates $\hV$. It is also stable under $T$ and under the products $u_jv$ with $u,v\in R$ and $j\geq0$. Indeed, for $j\geq0$ the $j$-th mode of $N_{-n}\ket{0}=\frac{1}{(n-1)!}T^{n-1}N_{-1}\ket{0}$ is a multiple of $N_{j-n+1}$, and it vanishes for $j<n-1$. The $N_m$ with $m\geq0$ preserve $\tV$ and satisfy $N_mN_{-n}\ket{0}=2m\,\delta_{m,n}\ket{0}$, and the products $u_j(N_{-n}\ket{0})$ with $u\in\tV$ follow by skew-symmetry.

Let $\lmodes=\mathrm{Lie}(R)$ be the Lie superalgebra of modes, as in Lemma~\ref{lem:standlem}. It is spanned by the modes of $\tV$ and by the $N_n$, $n\in\Z$, with
\begin{align}\label{eqn:gauge-relations}
    &&[N_m,u_n]&=\sum_{j\geq0}\binom{m}{j}(N_ju)_{m+n-j}~,& [N_m,N_n]&=2m\,\delta_{m+n,0}~,& u&\in\tV~.&
\end{align}
Here and below, a scalar $c$ in a relation between modes stands for $c\ket{0}_{-1}$. It is a central element of $\lmodes$, and it acts as the identity on every weak module because $Y_M(\ket{0},z)=\mathrm{Id}_M$. As a vector space, $\lmodes$ is the direct sum of two subalgebras:
\begin{align*}
    &&\lmodes&=\bigoplus_{n\geq1}\C N_{-n}\;\oplus\;\lplus~,& \lplus&=\mathrm{Lie}(\tV)\oplus\bigoplus_{n\geq0}\C N_n~.&
\end{align*}
Identifying the $N_n$, $n\geq0$, with $z^n\in\C[z]$, Proposition~\ref{prop:gauge-vertex superalgebra}(2) and \eqref{eqn:gauge-relations} imply that 
\begin{equation*}
    \lplus=\mathrm{Lie}(\tV)\rtimes\C[z]~.
\end{equation*}
This is the extension of the modes of the family $\tV$ by the regular and constant gauge transformations, which act on $\mathrm{Lie}(\tV)$ by derivations. It is the centraliser in $\lmodes$ of the $A_n$, $n\geq1$, the coordinates of the polar part of the connection. By Lemma~\ref{lem:standlem} the weak $\hV$-modules form a full subcategory of the category of $\lmodes$-modules.

\begin{definition}\label{def:gauge-module}
A \textbf{$\tV$-module with gauge action} is a module for $\lplus$ whose restriction to $\mathrm{Lie}(\tV)$ is a weak $\tV$-module and on which every vector is annihilated by $N_n$ for $n$ sufficiently large. Explicitly, it is a weak $\tV$-module $X$ with commuting even operators $N_n$, $n\geq0$, with this property, such that
\begin{align*}
    &&[N_n,Y_X(u,z)]&=\sum_{j=0}^n\binom{n}{j}z^{n-j}\,Y_X(N_ju,z)~,& u&\in\tV~.&
\end{align*}
In particular $[N_n,\delta(v)(z)]=k\,z^n\delta(v)(z)$ for $v\in\cV_k$ and $[N_n,A(z)]=nz^{n-1}$. A morphism is an even linear map commuting with the modes of $\tV$ and with the $N_n$. We call the action of the $N_n$, $n\geq1$, the \textit{gauge action}, and write $X^{(\lambda)}$ for the eigenspace of $N_0$ with eigenvalue $\lambda$. If $A_n$ acts by $\mu\delta_{n,0}$ for $n\geq0$, then $X$ is a family over $\Conn_\mu(D^\times)$ with a compatible action of the regular gauge transformations, and we call it a \textit{gauge-equivariant family}.
\end{definition}
For a $\tV$-module with gauge action $X$ and $[\nu]\in\C/\Z$ put 
\begin{align*}
    &&X^{[\nu]}&=\bigoplus_{\lambda\in\nu+\Z}X^{(\lambda)}~.&
\end{align*}
If $N_0$ acts semisimply, then $X=\bigoplus_{[\nu]\in\C/\Z}X^{[\nu]}$ is a decomposition into $\tV$-modules with gauge action, functorial in $X$: the modes of $\delta(v)$, $v\in\cV_k$, shift the eigenvalue of $N_0$ by $k$, while the modes of $A$ and the $N_n$ commute with $N_0$.

\begin{example}[Perturbative flat gauging of affine vertex superalgebras]\label{rem:affine-ml}
For general $\cV$ the modes of a set of generators of $\tV$ do not span a Lie superalgebra, because by Lemma \ref{lemma:torus-ope} their OPEs involve differential polynomials in $A$. This is why $\lplus$ contains all the modes of $\tV$. When the OPEs of the generators have at most double poles, the only correction to the OPE of $\delta(u)$ with $\delta(v)$, for $u\in\cV_k$, is the product $k\,A\,\delta(u_1v)$. If moreover $u_1v\in\C\ket{0}$ and $u_0v$ is a linear combination of generators, as for affine $\cV$, then the modes of the generators, of $A$ and of $\ket{0}$ span a smaller Lie superalgebra. Let $\cV=V^{\kappa}(\g)$ be a universal affine vertex superalgebra, and let $\abgrp$ act on $\g$ by automorphisms preserving the bilinear form, with infinitesimal generator the derivation $\mathsf{d}$ such that $(\mathsf{d}x,y)_\g+(x,\mathsf{d}y)_\g=0$. By Lemma \ref{lemma:torus-ope}, for any $x,y\in\g$,
\begin{align*}
    &&\delta(x)(z)\,\delta(y)(w)&\sim\frac{\kappa\,(x,y)_\g}{(z-w)^2}+\frac{\delta([x,y])(w)+\kappa\,(\mathsf{d}x,y)_\g\,A(w)}{z-w}~.&
\end{align*}
Writing $E=A$, the fields $\delta(x)$ and $E$ are the generating fields of the affine vertex superalgebra of the central extension by $E$
\begin{align*}
        &&\g_E&=\g\oplus\C E~,& [x,y]_{\g_E}&=[x,y]_\g+\kappa\,(\mathsf{d}x,y)_\g\,E~,&
\end{align*}
and together with $N$ they are those of the double extension~\cite{MedinaRevoy1985,FigueroaOFarrillStanciu1996} (see \cite{BenamorBenayadi1999} for Lie superalgebras)
\begin{align*}
   &&\g_{\mathsf{d}}&=\g\oplus\C E\oplus\C N~,&
\end{align*}
in which $[N,x]=\mathsf{d}x$, with the invariant form that restricts to $\kappa(\cdot,\cdot)_\g$ on $\g$ and has $(N,E)=1$, $(N,N)=2$. By these OPEs, and Proposition \ref{prop:gauge-vertex superalgebra}(2) for the OPEs involving $N$, the fields $\delta(x)$ and $E$ generate a quotient of $V^1(\g_E)$ in $\tV$, and together with $N$ a quotient of $V^1(\g_{\mathsf d})$ in $\hV$, so there are homomorphisms $V^1(\g_E)\to\tV$ and $V^1(\g_{\mathsf{d}})\to\hV$, for this form (restricted to $\g_E$ in the first case). For $\g=\mathfrak{psl}(1|1)$ they are isomorphisms (Section~\ref{sec:three-vertex superalgebras}), and we expect the same for any finite-dimensional $\g$. When they are isomorphisms, the weak modules of $\tV$ and $\hV$ are the smooth modules of level one for the corresponding affine Lie superalgebras (see Section~\ref{sec:three-vertex superalgebras}). Thus $\g_E$ is the Lie superalgebra underlying $\tV$, as $\g_{\mathsf{d}}$ underlies $\hV$; it would be natural to write $\widetilde{\g}$, but we avoid the double accent on its affinisation. So in this case $\lmodes$ and $\lplus$ may be replaced, without changing the categories of modules, by
\begin{align*}
        &&\widehat{\g_{\mathsf{d}}}&=\bigoplus_{n\geq1}\C N_{-n}\;\oplus\;\widehat{\mathfrak{m}}~,& \widehat{\mathfrak{m}}&=\widehat{\g_E}\oplus\bigoplus_{n\geq0}\C N_n~,&
\end{align*}
where $\widehat{\mathfrak{m}}$ is the centraliser of the $E_n$, $n\geq1$.  For $\g=\mathfrak{psl}(1|1)$, which is abelian with $(\chi^+,\chi^-)_\g=1$ and $\mathsf{d}\chi^\pm=\pm\chi^\pm$, and for $\kappa=1$, this gives $\g_E=\mathfrak{sl}(1|1)$ and $\g_{\mathsf{d}}=\mathfrak{gl}(1|1)$, and we denote the resulting $\widehat{\mathfrak{m}}$ by $\cg$ (see Section~\ref{sec:three-vertex superalgebras}).
\end{example}

For a weak $\hV$-module $M$ and $\mu\in\C$ we put
\begin{align*}
    &&\X^\mu(M)&=\lbrace x\in M\mid (A_n-\delta_{n,0}\mu)x=0\ \text{for all}\ n\geq 0\rbrace~.&
\end{align*}
This subspace is preserved by $\lplus$, because the modes of $\tV$ and the $N_n$ with $n\geq0$ commute with the $A_m$, $m\geq0$, by \eqref{eqn:N-gauge}. Since every vector of $M$ is annihilated by $N_n$ for $n$ large, $\X^\mu(M)$ is a $\tV$-module with gauge action, on which the connection has a regular singularity of residue $\mu$.

We fix $\mu\in\C$ and a full subcategory $\Cat^\mu$ of the category of weak $\hV$-modules with the following properties.
\begin{itemize}
    \item[(G1)] On every object $A_0$ acts by $\mu$ and each $A_n$, $n\geq1$, acts locally nilpotently. In particular $\X^\mu(M)=\bigcap_{n\geq1}\ker A_n$.
    \item[(G2)] On every object $M$ the zero mode $N_0$ acts semisimply, and each $N_n$, $n\geq1$, acts locally nilpotently on $\X^\mu(M)$.
    \item[(G3)] $\Cat^\mu$ is closed under isomorphisms, submodules, quotients and finite direct sums.
\end{itemize}
These are conditions on the three kinds of gauge transformations and their conjugate modes. By (G1) the connection has a regular singularity of residue $\mu$, up to nilpotents in the polar directions. By (G2) the regular gauge transformations integrate on $\X^\mu(M)$ to an action of the group $\exp(z\C[\![z]\!])$, with $\exp(\varepsilon)$, $\varepsilon=\sum_{n\geq1}\varepsilon_nz^n$, acting by the finite sums $\exp(\sum_n\varepsilon_nN_n)$. The constant gauge transformation $N_0$ only acts semisimply: its eigenvalues need not be integers, so it grades the modules by $\C$ but does not integrate to an action of $\abgrp$. The polar gauge transformations are unconstrained; by Proposition~\ref{prop:fnc1}(1) they act freely.

\begin{remark}\label{rem:G-conformal}
Suppose that $\hV$ is conformal as in Proposition \ref{prop:gauge-vertex superalgebra}(3). Then $[L_0,A_n]=-nA_n$ and $[L_0,N_n]=-nN_n$, so the nilpotency conditions in (G1) and (G2) hold for every generalised $\hV$-module $M$ such that, for every $h\in\C$, $M_{h-n}=0$ for all large $n\in\Z$, in particular for every grading-restricted one. Hence any full subcategory of such modules on which $A_0$ acts by $\mu$ and $N_0$ acts semisimply, and which is closed as in (G3), satisfies (G1)--(G3).
\end{remark}

\subsection{From the gauged algebra to the family: the functor $\X^\mu$}

Let $\Cat^\mu$ be as defined above.

\begin{proposition}\label{prop:fnc1}
\leavevmode
\begin{enumerate}
    \item $\X^\mu$ is an exact and fully faithful functor from $\Cat^\mu$ to the category of $\tV$-modules with gauge action. In particular, it is strong exact. Moreover, for every $M$ in $\Cat^\mu$ multiplication gives an isomorphism $\C[N_{-1},N_{-2},\dots]\otimes\X^\mu(M)\cong M$.
    \item Composed with the forgetful functor to weak $\tV$-modules, $\X^\mu$ is exact, faithful and strong exact. If $\Cat^\mu\neq0$, it is not full.
\end{enumerate}
\end{proposition}
\begin{proof}[Proof of (1)]
We verify that the hypotheses of Theorem \ref{thm:strong-exact} are satisfied with $\Omega=\X^\mu$. Here $U$ is a quotient of the universal enveloping algebra of $\lmodes$:
\begin{align*}
    &&U&=U(\lmodes)/(\ket{0}_{-1}-1)~,&
\end{align*}
and we take $\wa_n=A_n/n$ and $\wb_{n}=N_{-n}$ for $n\geq1$. In $U$ the central element $\ket{0}_{-1}$ is identified with the unit $1$ of $U(\lmodes)$, so the relations below are those of a Weyl algebra, as Theorem~\ref{thm:strong-exact} requires. Nothing is lost by considering this quotient in place of $U(\lmodes)$: since $\ket{0}_{-1}$ acts as the identity on every weak $\hV$-module, every weak $\hV$-module is a $U$-module, and the $U$-modules form a full subcategory of the $U(\lmodes)$-modules.

By \eqref{eqn:N-gauge}, $[A_n/n,N_{-m}]=\delta_{n,m}$ in $U$ and the $N_{-n}$, $n\geq1$, commute with each other; the $A_n$ commute with each other because $A$ is central in $\tV$. We take $\wC'$ to be the image of $U(\lplus)$ in $U$, which commutes with the $\wa_n$. As a vector space $\lmodes=\bigoplus_{n\geq1}\C N_{-n}\oplus\lplus$ with both summands subalgebras, so the PBW theorem gives $U=U_\wb\cdot \wC'$. Finally, the objects of $\Cat^\mu$ lie in $U\text{-mod}^{\wa}$, by (G1) and because every vector of a weak $\hV$-module is annihilated by $A_n$ for $n$ large, and their morphisms are the maps of $U$-modules by Lemma~\ref{lem:standlem}. Theorem \ref{thm:strong-exact} now gives all claims; the last one is the first step of its proof.
\end{proof}

Roughly speaking, the functor is not full on weak $\tV$-modules because the gauge action is forgotten. For instance, multiplication by $A_{-1}$ is an endomorphism of the weak $\tV$-module $\X^\mu(M)$ which does not commute with $N_1$, and hence does not come from $\Cat^\mu$. The rest of (2) is proved after the following lemma.

\begin{lemma}[Structure of $\X^\mu(M)$]\label{lemma:structure}
Let $M$ be an object of $\Cat^\mu$ and $X=\X^\mu(M)$.
\begin{enumerate}
    \item Put $X_0=\bigcap_{n\geq1}\ker(N_n|_X)$. Multiplication gives an isomorphism
    \begin{align*}
        &&\C[A_{-1},A_{-2},\dots]\otimes X_0&\cong X~,&
    \end{align*}
    under which $N_n$ acts as $n\,\partial/\partial A_{-n}\otimes1$ for $n\geq1$ and $N_0$ as $1\otimes N_0$. In particular $X$ is free over $\cO(\Conn_\mu(D^\times))$, and the composite $X_0\hookrightarrow X\twoheadrightarrow X/\sum_{n\geq1}A_{-n}X$ is an isomorphism.
    \item Let $g(z)=\exp\big(\sum_{n\geq1}A_{-n}z^n/n\big)$ and for $v\in\cV_k$ define the dressed field
    \begin{align}\label{eqn:hat-fields}
        &&\hdelta(v)(z)&=g(z)^{-k}\,\delta(v)(z)=\sum_{m\in\Z}\hdelta(v)_mz^{-m-1}~.&
    \end{align}
    Its modes are well-defined operators on $X$. They commute with the $A_{-n}$ and with the $N_n$, $n\geq1$, and they satisfy $[N_0,\hdelta(v)_m]=k\,\hdelta(v)_m$. In particular they preserve $X_0$, and under the isomorphism of \textup{(1)}, $\delta(v)(z)=g(z)^{k}\otimes\hdelta(v)(z)$.
    \item For $u\in\cV_k$ and $v\in\cV$,
    \begin{align}\label{eqn:twisted-relations}
        &&\hdelta(u)(z)\,\hdelta(v)(w)&\sim\Big(\frac{z}{w}\Big)^{k\mu}\sum_{j\geq0}\frac{\hdelta(u_jv)(w)}{(z-w)^{j+1}}~,& [\hdelta(u)_m,\hdelta(v)_n]&=\sum_{j\geq0}\binom{m+k\mu}{j}\hdelta(u_jv)_{m+n-j}~,&
    \end{align}
    where $(z/w)^{k\mu}=\sum_{i\geq0}\binom{k\mu}{i}(z-w)^iw^{-i}$.
\end{enumerate}
\end{lemma}
\begin{proof}
(1) By \eqref{eqn:N-gauge}, on $X$ the operators $N_n/n$ and $A_{-n}$, $n\geq1$, satisfy the relations \eqref{eqn:weyl-alg-relations}, the $N_n$ act locally nilpotently by (G2), and every vector is annihilated by $N_n$ for sufficiently large $n$ because $M$ is a weak $\hV$-module. So Proposition \ref{prop:coinvariants}(2) is applicable. The $N_n$ for  $n\geq1$ annihilate $X_0$ and $[N_n,A_{-m}]=n\delta_{n,m}$, and $N_0$ commutes with the $A_{-m}$.

(2) The coefficients of $g(z)^{-k}$ are polynomials in the $A_{-n}$, so $\hdelta(v)_m=\sum_{j\geq0}q_j\,\delta(v)_{m+j}$ with $q_j\in\C[A_{-1},A_{-2},\dots]$, and this sum is finite on every vector. Since the $A_{-n}$ commute with the modes of $\tV$, so do the $\hdelta(v)_m$ with the $A_{-n}$. From \eqref{eqn:N-gauge}, $[N_n,g(z)^{-k}]=-k\,z^ng(z)^{-k}$ and $[N_n,\delta(v)(z)]=k\,z^n\delta(v)(z)$ for $n\geq1$, hence $[N_n,\hdelta(v)(z)]=0$, and $N_0$ commutes with $g(z)$.

(3) By Lemma \ref{lemma:torus-ope} the coefficients of the OPE of $\delta(u)$ with $\delta(v)$ are the fields $\delta(u_jv)$ multiplied by differential polynomials in $A$, the coefficients of the expansion of $\exp(k\int_w^zA)$ in powers of $z-w$. On $X$ we have $A(w)=\mu w^{-1}+\partial_w\log g(w)$, so this expansion is that of $(z/w)^{k\mu}(g(z)/g(w))^k$. Multiplying by $g(z)^{-k}g(w)^{-l}$ for $v\in\cV_l$, a power series in $z$ and $w$ whose coefficients commute with all the fields, and using $u_jv\in\cV_{k+l}$, we obtain the first formula. The second is its expression in modes, by the Vandermonde identity $\sum_{i}\binom{m}{j-i}\binom{k\mu}{i}=\binom{m+k\mu}{j}$.
\end{proof}

By \eqref{eqn:twisted-relations} the multivalued fields $z^{-k\mu}\hdelta(v)(z)$, $v\in\cV_k$, on $X_0$ have the OPEs of $\cV$ and are multiplied by $e^{-2\pi ik\mu}$ when $z$ goes once around the origin: the fibre $X_0\cong X/\sum_{n\geq1}A_{-n}X$ of $X$ at the connection $\mu\,dz/z$ (Lemma~\ref{lemma:structure}(1)) satisfies the mode relations of a module for $\cV$ twisted by $q=e^{2\pi i\mu}\in\abgrp$ (an automorphism of infinite order unless $\mu\in\mathbb{Q}$; twisted modules for such automorphisms are defined in \cite{Huang2010twisted,Bakalov2016}), in the convention that on a $q$-twisted module the fields of $\cV_k$ are multiplied by $q^{-k}$ when $z$ goes once around the origin. The flat frame $z^{-\mu}$ of $d+\mu\,dz/z$ is multiplied by $q^{-1}$, so $q$ is the inverse of the monodromy of the connection. Although we do not verify the full twisted Jacobi identity for general $\cV$, we expect it to hold.

\begin{proof}[Proof of Proposition \ref{prop:fnc1}(2)]
Exactness and faithfulness follow from (1). Let 
\begin{align*}
    &&0\to M'&\to M\xrightarrow{p}M''\to0~&
\end{align*}
be exact in $\Cat^\mu$ and write $X=\X^\mu(M)$ and $X''=\X^\mu(M'')$. Suppose that $s:X''\to X$ is a section of $\X^\mu(p)$ commuting with the modes of $\tV$. Then $s$ commutes with the $\hdelta(v)_m$ and preserves $\sum_nA_{-n}X$, so by Lemma \ref{lemma:structure}(1) it induces a map $\overline{s}:X''_0\to X_0$ commuting with the $\hdelta(v)_m$, with $p\circ\overline{s}=\mathrm{Id}$. Since $N_0$ acts semisimply, we may replace $\overline{s}$ by its component $\overline{s}_0$ preserving the eigenvalues of $N_0$; it still commutes with the $\hdelta(v)_m$ and satisfies $p\circ\overline{s}_0=\mathrm{Id}$. By Lemma \ref{lemma:structure}
\begin{align*}
    &&1\otimes\overline{s}_0:\C[A_{-1},\dots]\otimes X''_0&\to\C[A_{-1},\dots]\otimes X_0~&
\end{align*}
is then a morphism of $\tV$-modules with gauge action and a section of $\X^\mu(p)$. By (1) it equals $\X^\mu(\sigma)$ for a morphism $\sigma:M''\to M$, and $p\circ\sigma=\mathrm{Id}$ because $\X^\mu$ is faithful. Hence the sequence splits in $\Cat^\mu$. The converse is clear, so $\X^\mu$ is strong exact as a functor to weak $\tV$-modules.
\end{proof}

We denote by $\tCat^\mu$ the essential image of $\X^\mu$: its objects are the $\tV$-modules with gauge action isomorphic to $\X^\mu(M)$ for some $M$ in $\Cat^\mu$, and its morphisms are the maps of $\tV$-modules with gauge action. By Proposition \ref{prop:fnc1}(1), $\X^\mu:\Cat^\mu\to\tCat^\mu$ is an equivalence of categories. Remark~\ref{rem:intrinsic} describes its objects intrinsically, and the objects of the category $\mathcal{F}^\mu$ of \S\ref{sec:specialisation} are described after Theorem~\ref{thm:specialise}.

\subsection{The functors $\Y$ and $\z^\mu$}

For the second functor we need modules for the lattice-type vertex algebra $\tPi$. For $[\nu]\in\C/\Z$ let
\begin{align*}
    &&\tPi_{[\nu]}&=\bigoplus_{\lambda\in \nu+\Z} \fock{C,D}{0,\lambda}~,& \fock{C,D}{0,\lambda}&=\C[C_{-n},D_{-n}\mid n\geq1]\,e^{\lambda\gamma}~,&
\end{align*}
so that $\tPi=\tPi_{[0]}$, and $\tPi_{[\nu]}$ is a $\tPi$-module. For a $\tV$-module with gauge action $X$ on which $N_0$ acts semisimply, $\tau\in\abgrp$ acts on each $X^{[\nu]}\otimes\tPi_{[\nu]}$ by $\tau^{N_0\otimes1-1\otimes D_0}$. This is well defined because the cosets match, so the eigenvalues of $N_0\otimes1-1\otimes D_0$ are integers; on the unrestricted tensor product they need not be.
\begin{proposition}\label{prop:fnc2}
If $X$ is a $\tV$-module with gauge action on which $N_0$ acts semisimply, then
\begin{align*}
    &&\Y(X)&=\bigoplus_{[\nu]\in\C/\Z}\big(X^{[\nu]}\otimes\tPi_{[\nu]}\big)^\abgrp=\bigoplus_{\lambda\in\C}X^{(\lambda)}\otimes\fock{C,D}{0,\lambda}~,&
\end{align*}
is a weak $\cW$-module. This operation defines a functor $\Y$ which is exact and faithful. For two such modules $X,X'$, the space $\mathrm{Hom}_{\cW}(\Y(X),\Y(X'))$ is the space of maps of weak $\tV$-modules $X\to X'$ that preserve the $N_0$-grading.
\end{proposition}
\begin{proof}
The subalgebra $\cW=(\tV\otimes\tPi)^\abgrp$ preserves each $X^{[\nu]}\otimes\tPi_{[\nu]}$ and commutes with the action of $\abgrp$ on it, since the modes of an element of $\cV_k\otimes\hei^Ae^{k\alpha}\otimes\hei^{C,D}e^{k\gamma}$ shift both $N_0$ and $D_0$ by $k$, and so commute with $N_0\otimes1-1\otimes D_0$. Hence $\Y(X)$, the space of invariants, is a weak $\cW$-module. The functor is exact because it is computed weight by weight, and $X\mapsto X^{(\lambda)}$ is exact since morphisms preserve the $N_0$-grading. By \eqref{eqn:primed} the algebra $\cW$ contains $A$, $C=A'-A$ and $D=N'-C$. A map $f:\Y(X)\to\Y(X')$ of $\cW$-modules therefore commutes with the modes of $C$ and $D$, so it preserves the subspaces annihilated by $C_n$, $D_n$, $n\geq1$, which are $\bigoplus_\lambda X^{(\lambda)}\otimes e^{\lambda\gamma}\cong X$, their complements $\sum_{n\geq1}\big(C_{-n}\Y(X)+D_{-n}\Y(X)\big)$, and the eigenvalue $\lambda$ of $D_0$. The resulting map $X\to X'$ commutes with the modes of $A$, and with those of $\delta(v)$ because the component of $\delta'(v)(z)(x\otimes e^{\lambda\gamma})$ in this subspace is $\delta(v)(z)x\otimes e^{(\lambda+k)\gamma}$. Since $\Y(X)$ is generated by this subspace under the modes of $C$ and $D$, $f$ is determined by this map, and $\Y$ is faithful. Conversely, if $h:X\to X'$ is a map of weak $\tV$-modules preserving the $N_0$-grading, then $h\otimes1$ restricts to a map of weak $\cW$-modules $\Y(X)\to\Y(X')$. This gives the description of morphisms.
\end{proof}

We denote by $\mathcal{D}^\mu$ the full subcategory of weak $\cW$-modules whose objects are isomorphic to $\Y(X)$ for some $X$ in $\tCat^\mu$.

Note that $\Y$ is not full on $\tCat^\mu$: morphisms of $\cW$-modules need not commute with the gauge action. For $X\neq0$, multiplication by $A_{-1}$ is a morphism $\Y(X)\to\Y(X)$ in $\mathcal{D}^\mu$ that does not come from $\tCat^\mu$. It is a monomorphism and an epimorphism in $\mathcal{D}^\mu$, but not an isomorphism, so $\mathcal{D}^\mu$ is not abelian. The functor $\z^\mu$ defined below maps this morphism to zero. Hence neither $\Y$ nor $\z^\mu$ is an equivalence by itself; only the composite $\z^\mu\circ\Y$ is (Theorem~\ref{thm:inv-func-all}).

We can realise the operation $\z$ as taking $\hei^A$-coinvariants of the $\hei^A$-module $\cW$. For each $\mu\in \C$ and any $W$ in $\mathcal{D}^\mu$, we can also take $\mu$-twisted coinvariants and obtain projections
\begin{align*}
    &&\mathsf{c}_\mu: W&\twoheadrightarrow W/\mathcal{I}_\mu(W)~,
    & \mathcal{I}_\mu(W)&=\sum_{n\neq 0} A_{n} W+(A_0-\mu) W~.&
\end{align*}
\begin{proposition}\label{prop:fnc3}
If $W$ is an object in $\mathcal{D}^\mu$, then $\mathcal{I}_\mu(W)=\sum_{n\geq1}A_{-n}W$ is a $\cW$-submodule, and $\z^\mu(W)=W/\mathcal{I}_\mu(W)$ is a weak module for the subalgebra $\hV$ of $\cW$ generated by the fields \eqref{eqn:primed}. This operation defines a functor $\z^\mu$ from $\mathcal{D}^\mu$ to weak $\hV$-modules, which maps every short exact sequence of weak $\cW$-modules with terms in $\mathcal{D}^\mu$ to a short exact sequence.
\end{proposition}
\begin{proof}
On $W\cong\Y(X)$ the modes $A_n$ act by zero for $n\geq1$ and by $\mu$ for $n=0$, which gives the formula for $\mathcal{I}_\mu(W)$. It is a submodule because the $A_n$ are central in the mode algebra of $\cW$. By Lemma \ref{lemma:structure}(1), $X^{(\lambda)}=\C[A_{-1},A_{-2},\dots]\otimes X_0^{(\lambda)}$, so $W$ is free over $\C[A_{-1},A_{-2},\dots]$, and exactness follows from Proposition \ref{prop:coinvariants}(1) with $\wb_{n}=A_{-n}$.
\end{proof}

Note that since $A_0$ is identified with $\mu$ in the quotient module and $C_0$ acts by zero, the operator $A'_0=C_0+A_0$ acts as $\mu$. That is, the weight data of $A_0$ is transferred to the weight of $A'_0$, which plays the role of $A_0$ for the $\hV$-module $\z^\mu(W)$; the role of $N_0$ is played by $N'_0=C_0+D_0$. To summarise the constructions of this section, we present the following diagram of module categories:
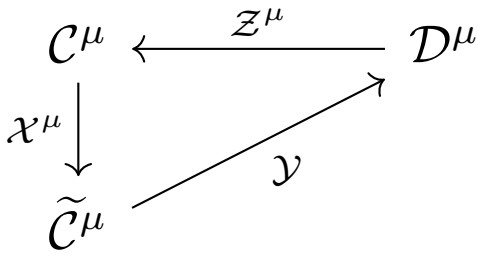
\begin{center}
    \begin{tikzcd}
        \Cat^\mu \arrow[d,swap,"\X^\mu"] & & \mathcal{D}^\mu \arrow[ll,swap,"\z^\mu"] \\
        \tCat^\mu \arrow[urr,swap,"\Y"] &&
    \end{tikzcd}
\end{center}

\subsection{The inverse of $\X^\mu$}

We now show that the composite $\z^\mu\circ\Y$ is a quasi-inverse of $\X^\mu:\Cat^\mu\to\tCat^\mu$.

\begin{theorem}\label{thm:inv-func-all}
\leavevmode
\begin{enumerate}
    \item For $X$ in $\tCat^\mu$ and $x\in X^{(\lambda)}$ put
    \begin{align*}
        &&\Theta_X(x)&=\mathsf{c}_\mu\Big(\exp\Big(\sum_{n\geq1}\tfrac1n\,N_n\otimes C_{-n}\Big)\big(x\otimes e^{\lambda\gamma}\big)\Big)\;\in\;\z^\mu(\Y(X))~.&
    \end{align*}
    Then $\Theta_X$ is an isomorphism of $\tV$-modules with gauge action from $X$ onto $\X^\mu(\z^\mu(\Y(X)))$, the joint kernel of the $A'_n$, $n\geq1$, on which $\lplus$ acts through $(\delta',A',N')$ in place of $(\delta,A,N)$. It is natural in $X$.
    \item For $M$ in $\Cat^\mu$ there is a unique isomorphism of weak $\hV$-modules
    \begin{align*}
        &&\eta_M:M&\xrightarrow{\;\cong\;}\z^\mu(\Y(\X^\mu(M)))~,&
    \end{align*}
    whose restriction to $\X^\mu(M)$ is $\Theta_{\X^\mu(M)}$. It is natural in $M$.
\end{enumerate}
In particular $\z^\mu\circ\Y$ maps $\tCat^\mu$ to $\Cat^\mu$, the functors $\X^\mu:\Cat^\mu\to\tCat^\mu$ and $\z^\mu\circ\Y:\tCat^\mu\to\Cat^\mu$ are mutually quasi-inverse equivalences, and the triangle of functors commutes up to natural isomorphism.
\end{theorem}
\begin{proof}
(1) Write $\overline{X}=X/\sum_{n\geq1}A_{-n}X$ and $\overline{W}=\z^\mu(\Y(X))=\bigoplus_\lambda\overline{X}^{(\lambda)}\otimes\fock{C,D}{0,\lambda}$. On $\overline{W}$ the modes $A_n$ act by $\mu\delta_{n,0}$, so $A'_n=C_n$ for $n\neq0$, $A'_0=\mu$ and $N'_n=C_n+D_n$. For $n\geq1$ the mode $C_n$ acts on $\fock{C,D}{0,\lambda}$ as $n\,\partial/\partial D_{-n}$ and $D_n$ as $n\,\partial/\partial C_{-n}$. Therefore
\begin{align*}
    &&\X^\mu(\overline{W})&=\bigcap_{n\geq1}\ker C_n=\bigoplus_\lambda\overline{X}^{(\lambda)}\otimes\C[C_{-1},C_{-2},\dots]\,e^{\lambda\gamma}~,&
\end{align*}
and on this subspace, for $n\geq1$ and $v\in\cV_k$,
\begin{align}\label{eqn:c-action-on-W}
    &&A'_{-n}&=C_{-n}~,& N'_n&=n\frac{\partial}{\partial C_{-n}}~,& N'_0&=\lambda~,& \delta'(v)(z)&=\delta(v)(z)\otimes \exp\Big(k\sum_{n\geq1}\tfrac1nC_{-n}z^n\Big)\mathsf{S}^{k}~,&
\end{align}
where $\mathsf{S}^{k}e^{\lambda\gamma}=e^{(\lambda+k)\gamma}$ and $\mathsf{S}$ commutes with the $C_{-n}$. By Lemma~\ref{lemma:structure}(1) the exponential $\mathcal{E}=\exp(\sum_n\frac1nN_n\otimes C_{-n})$ acts on $p(A)x_0\otimes e^{\lambda\gamma}$, $x_0\in X_0$, as $p(A+C)\,x_0\otimes e^{\lambda\gamma}$, so it is a finite sum on every vector, and $\Theta_X$ takes values in $\X^\mu(\overline{W})$. Here $x\otimes e^{\lambda\gamma}$, $x\in X^{(\lambda)}$, has weights $(\lambda,\lambda)$, and the $N_n$ and $C_{-n}$ preserve both weights, so $\mathcal{E}(x\otimes e^{\lambda\gamma})$ lies in $X^{(\lambda)}\otimes\fock{C,D}{0,\lambda}\subset\Y(X)$. From \eqref{eqn:N-gauge} we get
\begin{align*}
    &&\mathcal{E}\,(A_{-m}\otimes1)&=(A_{-m}\otimes1+1\otimes C_{-m})\,\mathcal{E}~,& \mathcal{E}\,(\delta(v)(z)\otimes1)&=\Big(\delta(v)(z)\otimes \exp\Big(k\sum_{n\geq1}\tfrac1nC_{-n}z^n\Big)\Big)\mathcal{E}~,&
\end{align*}
while $\mathcal{E}$ commutes with $N_m\otimes1$ for $m\geq0$ and $m\,\partial\mathcal{E}/\partial C_{-m}=(N_m\otimes1)\mathcal{E}$ for $m\geq1$. Applying $\mathsf{c}_\mu$, which annihilates the image of $A_{-m}\otimes1$, and comparing with \eqref{eqn:c-action-on-W} we find
\begin{align*}
    &&\Theta_X(A_{-m}x)&=A'_{-m}\Theta_X(x)~,& \Theta_X(\delta(v)(z)x)&=\delta'(v)(z)\Theta_X(x)~,& \Theta_X(N_mx)&=N'_m\Theta_X(x)~,&
\end{align*}
for $m\geq1$, respectively $m\geq0$ in the last identity, and $A_n$, $A'_n$ act by the same scalars for $n\geq0$. Since $\tV$ is generated by the $\delta(v)$ and $A$, $\Theta_X$ is a map of $\tV$-modules with gauge action. By Lemma \ref{lemma:structure}(1) every element of $X^{(\lambda)}$ is a sum of elements $p(A_{-1},A_{-2},\dots)x_0$ with $x_0\in X_0^{(\lambda)}$, and since the $N_n$, $n\geq1$, annihilate $x_0$,
\begin{align*}
    &&\Theta_X\big(p(A_{-1},A_{-2},\dots)x_0\big)&=\overline{x_0}\otimes p(C_{-1},C_{-2},\dots)\,e^{\lambda\gamma}~.&
\end{align*}
As $X_0\to\overline{X}$ is an isomorphism, $\Theta_X$ is bijective. Naturality is clear from the formula, since morphisms in $\tCat^\mu$ commute with the $N_n$.

(2) Let $\overline{W}=\z^\mu(\Y(\X^\mu(M)))$. Through $(\delta',A',N')$ it is a weak $\hV$-module on which the modes $A'_n=C_n$, $n\geq1$, act locally nilpotently, every vector being annihilated by all but finitely many of them. Hence Theorem \ref{thm:strong-exact} applies to $M$ and $\overline{W}$ with the same data as in the proof of Proposition \ref{prop:fnc1}(1): restriction is a bijection from the homomorphisms of weak $\hV$-modules $M\to \overline{W}$ to the homomorphisms of $\tV$-modules with gauge action $\X^\mu(M)\to\X^\mu(\overline{W})$. Let $\eta_M$ correspond to $\Theta_{\X^\mu(M)}$. It is an isomorphism because a fully faithful functor reflects isomorphisms, and it is natural because $\Theta$ is natural and $\X^\mu$ is faithful. The remaining assertions follow, using that every object of $\tCat^\mu$ is isomorphic to some $\X^\mu(M)$.
\end{proof}

\begin{remark}\label{rem:intrinsic}
A $\tV$-module with gauge action $X$ is an object of $\tCat^\mu$ if and only if
\begin{itemize}
    \item[(a)] $A_n$ acts by $\mu\delta_{n,0}$ for $n\geq0$, $N_0$ acts semisimply, and each $N_n$, $n\geq1$, acts locally nilpotently;
    \item[(b)] the quotient $\Y(X)/\sum_{n\geq1}A_{-n}\Y(X)$, which we again denote by $\z^\mu(\Y(X))$, is an object of $\Cat^\mu$.
\end{itemize}
Indeed, the objects of $\tCat^\mu$ satisfy (a) by the definition of $\X^\mu$ and by (G2); they satisfy (b) by Theorem~\ref{thm:inv-func-all}(2), since $\Cat^\mu$ is closed under isomorphisms. Conversely, the proofs of Lemma~\ref{lemma:structure} and of Theorem~\ref{thm:inv-func-all}(1) use only (a) and Definition~\ref{def:gauge-module}, so (a) gives $X\cong\X^\mu(\z^\mu(\Y(X)))$, and (b) then places $X$ in $\tCat^\mu$.

If $\Cat^\mu$ consists of all weak $\hV$-modules satisfying (G1) and (G2), then (b) follows from (a). Indeed, on $M=\z^\mu(\Y(X))$ the mode $A'_0$ acts by $\mu$ and the modes $A'_n=C_n$, $n\geq1$, act locally nilpotently, so (G1) holds. The zero mode $N'_0=C_0+D_0$ acts semisimply, and by Theorem~\ref{thm:inv-func-all}(1) the $N'_n$, $n\geq1$, act on $\X^\mu(M)$ as the $N_n$ act on $X$, so (G2) holds.
\end{remark}

Theorem~\ref{thm:inv-func-all} is the precise sense in which $\cW$ provides an inverse to the passage from $\hV$ to $\tV$: the functor $\z^\mu\circ\Y$ reconstructs $M$ from $\X^\mu(M)$. For $\cV=\SF$ and a Verma module $M$, the isomorphism $\eta_M$ is computed explicitly in Appendix~\ref{app:verma}.

\begin{corollary}\label{cor:family}
\leavevmode
\begin{enumerate}
    \item $\tCat^\mu$ is an abelian category, equivalent to $\Cat^\mu$ through $\X^\mu$ and $\z^\mu\circ\Y$.
    \item Let $X=\X^\mu(M)$ with $M$ in $\Cat^\mu$. Then $X'\mapsto U(\lmodes)\,X'$ is an inclusion-preserving bijection from the $\lplus$-submodules of $X$ to the submodules of $M$, with inverse $M'\mapsto\X^\mu(M')$. In particular every $\lplus$-submodule of an object of $\tCat^\mu$ is an object of $\tCat^\mu$, and $M$ is simple if and only if $\X^\mu(M)$ is a simple $\lplus$-module. Consequently, if $\Cat^\mu$ is semisimple, then every object of $\tCat^\mu$ is a semisimple $\lplus$-module.
    \item A short exact sequence in $\tCat^\mu$ splits if and only if it splits as a sequence of weak $\tV$-modules. However, no non-zero object $X$ of $\tCat^\mu$ is semisimple as a module for $\tV$ alone: $A_{-1}X$ is a proper $\tV$-submodule without a complement. It is not a subobject in $\tCat^\mu$, because it is not stable under the gauge action: $N_1A_{-1}x=A_{-1}N_1x+x$.
\end{enumerate}
\end{corollary}
\begin{proof}
(1) is Theorem \ref{thm:inv-func-all} and (G3). (2) Let $X'\subset X$ be an $\lplus$-submodule and $M'=U(\lmodes)\,X'$. As in the proof of Proposition \ref{prop:fnc1}(1), $M'=\C[N_{-1},N_{-2},\dots]\,X'$, which under $M\cong\C[N_{-1},N_{-2},\dots]\otimes X$ is $\C[N_{-1},N_{-2},\dots]\otimes X'$. Since $A_n$, $n\geq1$, annihilates $X$ and $[A_n,N_{-m}]=n\delta_{n,m}$, it acts as $n\,\partial/\partial N_{-n}\otimes1$, so $\X^\mu(M')=X'$. Conversely, if $M'\subset M$ is a submodule, then Proposition \ref{prop:fnc1}(1) applied to $M'$ gives $M'=\C[N_{-1},N_{-2},\dots]\,\X^\mu(M')=U(\lmodes)\,\X^\mu(M')$. This proves the bijection; the remaining statements follow because $\Cat^\mu$ is closed under submodules. (3) The first statement is Proposition \ref{prop:fnc1}(2). By Lemma \ref{lemma:structure}(1), $A_{-1}$ acts injectively on $X$ and $A_{-1}X\neq X$. If $X=A_{-1}X\oplus K$ as $\tV$-modules, then $A_{-1}K\subset K\cap A_{-1}X=0$, hence $K=0$, a contradiction. The last formula is \eqref{eqn:N-gauge}.
\end{proof}
Parts (2) and (3) say at which level semisimplicity can hold. The objects of $\tCat^\mu$ can be semisimple as modules for $\tV$ \textit{together with the gauge action}, that is as gauge-equivariant families over $\Conn_\mu (D^\times)$, and not as modules for $\tV$ alone. The submodules that obstruct semisimplicity for $\tV$ alone, such as $A_{-1}X$, consist of sections of the family that vanish along a hypersurface in the space of connections; they are not preserved by gauge transformations. Semisimplicity for modules of $\tV$ without further structure can hold after specialisation to a fibre.

\subsection{Fibres}\label{sec:specialisation}

By Lemma \ref{lemma:structure}(1) the objects of $\tCat^\mu$ are free modules over the algebra $\C[A_{-1},A_{-2},\dots]$ of functions on $\Conn_\mu(D^\times)$. We now specialise to the connection $\mu\,dz/z$. For $X$ in $\tCat^\mu$ we define the \textit{fibre} of $X$ at $\mu\,dz/z$ by
\begin{align*}
    &&\Sp^\mu(X)&=X\Big/\sum_{n\geq1}A_{-n}X~.&
\end{align*}
It is a weak $\tV$-module on which $A(z)$ acts as $\mu/z$, and it is graded by the eigenvalues of $N_0$, for which the modes of $\delta(v)$, $v\in\cV_k$, have degree $k$. We call such an object an \textit{$N_0$-graded $\tV$-module at $\mu\,dz/z$}; morphisms are the maps of weak $\tV$-modules preserving the grading.

\begin{theorem}\label{thm:specialise}
\leavevmode
\begin{enumerate}
    \item $\Sp^\mu$ is an exact and fully faithful functor from $\tCat^\mu$ to $N_0$-graded $\tV$-modules at $\mu\,dz/z$.
    \item On its essential image $\mathcal{F}^\mu$ a quasi-inverse is given by $\mathsf{F}\mapsto\C[A_{-1},A_{-2},\dots]\otimes \mathsf{F}$, on which $A_{-n}$ acts by multiplication, $A_n$ by $\mu\delta_{n,0}$ for $n\geq0$,
    \begin{align*}
        &&\delta(v)(z)&=g(z)^{k}\otimes Y_{\mathsf{F}}(\delta(v),z)\quad(v\in\cV_k)~,& N_n&=n\frac{\partial}{\partial A_{-n}}\otimes1\quad(n\geq1)~,&
    \end{align*}
    $N_0$ acts by the grading of $\mathsf{F}$, and $g(z)$ is as in Lemma \ref{lemma:structure}.
    \item Consequently $\Sp^\mu\circ\X^\mu:\Cat^\mu\to\mathcal{F}^\mu$ is an equivalence of categories.
\end{enumerate}
\end{theorem}
\begin{proof}
Exactness follows from Lemma \ref{lemma:structure}(1) and Proposition \ref{prop:coinvariants}(1). Under the isomorphism $X_0\cong\Sp^\mu(X)$ the action of $\delta(v)_m$ on $\Sp^\mu(X)$ corresponds to that of $\hdelta(v)_m$ on $X_0$, because $g(z)^{k}-1$ has coefficients in the ideal generated by the $A_{-n}$. By Lemma \ref{lemma:structure}, a map of $\tV$-modules with gauge action $X\to X'$ is the same as a map $X_0\to X'_0$ commuting with the $\hdelta(v)_m$ and with $N_0$, and the action of $\lplus$ on $X$ is recovered from $X_0$ by the stated formulas. This proves (1) and (2), and (3) follows from Proposition \ref{prop:fnc1}(1).
\end{proof}

In other words, $\tCat^\mu$ is a category of gauge-equivariant families of modules for $\tV$ over $\Conn_\mu(D^\times)$, and $\mathcal{F}^\mu$ is its fibre. By the remark after Lemma \ref{lemma:structure}, the objects of $\mathcal{F}^\mu$ satisfy the mode relations of modules for $\cV$ twisted by $q=e^{2\pi i\mu}$. By Theorem~\ref{thm:specialise}(2) and Remark~\ref{rem:intrinsic}, an $N_0$-graded $\tV$-module $\mathsf{F}$ at $\mu\,dz/z$ is an object of $\mathcal{F}^\mu$ if and only if the formulas of Theorem~\ref{thm:specialise}(2) make $X=\C[A_{-1},A_{-2},\dots]\otimes\mathsf{F}$ a $\tV$-module with gauge action and $\z^\mu(\Y(X))$ is an object of $\Cat^\mu$. For $\cV=\SF$ and $\mu\notin\Z$, Theorem~\ref{thm:sf-fibres} describes $\mathcal{F}^\mu$ explicitly.

\begin{remark}\label{rem:other-fibres}
Nothing is special about the point $\mu\,dz/z$. For a connection $a\in\Conn_\mu(D^\times)$ the fibre $X_a=X/\sum_{n\geq1}(A_{-n}-a_{-n})X$ is again isomorphic to $X_0$ by Lemma \ref{lemma:structure}, with $\delta(v)(z)$ acting as $g_a(z)^{k}\hdelta(v)(z)$, where $g_a(z)=\exp(\sum_{n\geq1}a_{-n}z^n/n)$. Thus all fibres of $X$ over connections of residue $\mu$ are identified by gauge transformations regular at the origin, and only the residue matters.
\end{remark}

\part{Symplectic fermions and generic semisimplicity}\label{part:II}

We now specialise Part \ref{part:I} to $\cV=\SF$. The perturbative flat gauging of $\SF$ is $\voa$, and its construction follows that of the abelian 3d $\mathcal{N}=4$ $B$-twisted boundary VOSA \cite{costelloVertexOperatorAlgebras2019}. This will allow us to study generic semisimplicity in detail.

\section{Symplectic fermions and $\voa$} \label{sec:2}

\subsection{Three vertex superalgebras}\label{sec:three-vertex superalgebras}

For $\cV=\SF$, the constructions of Sections~\ref{sec:FL} and~\ref{sec:gauging} give the diagram of Section~\ref{sec:third}, with $\hV\cong\voa$, $\tV\cong\uoa$ and $\cW\cong\woa$. We now make these isomorphisms explicit.

\paragraph{Vertex Superalgebra \#1: $\voa$.} Let $\abgrp =\C^\times$ be the algebraic multiplicative group over $\mathbb{C}$, and let $\tau=e^t \in \abgrp$. $\SF$ carries an action of $\abgrp$, where the generators transform in the standard representation and its dual
\begin{align*}
    &&\tau\cdot\chi^\pm &= \tau^{\pm 1} \chi^{\pm}~. &
\end{align*}
\begin{remark}
  This set-up can be generalised to an action of $\mathbb{T}^{r}$, $r\geq 1$, on $n\geq 1$ copies of $\SF$, encoded in a charge matrix $\charge \in \mathrm{Mat}_{n\times r}(\mathbb{Z})$. Most of our arguments will go through in this more general set-up. The main exceptions are the following. The injectivity step in Proposition~\ref{prop:sf-gl11} uses the simplicity of $\voa$; in general one would instead prove generation and compare graded dimensions. The semisimplicity statements of Section~\ref{sec:semisimplification} use the results of \cite{CMY2022} on $\voa$; in general we expect semisimplicity for residues $\mu\in\C^{r}$ such that $\sum_a\mu_a\charge_{ia}\notin\Z$ for all $i$, because the scalars $m+\mu$ in \eqref{eqn:A-mu} are then replaced by the non-zero scalars $m+\sum_a\mu_a\charge_{ia}$. To simplify notation, we will stick to the rank one case.
\end{remark}
Let $\Pi=\bigoplus_{k\in\Z}\hei^{A,B}e^{k\alpha}$ be as in Section~\ref{sec:gauging}, with $A=\partial\alpha$, $B=\partial\beta$, $\langle\alpha,\beta\rangle=1$ and $\langle\alpha,\alpha\rangle=\langle\beta,\beta\rangle=0$, on which $\tau$ acts by $e^{-tB_0}$. We consider the $\abgrp$-invariant vertex superalgebra $(\SF\otimes\Pi)^\abgrp$. A set of $\abgrp$-invariant generators can be written in terms of combinations of the generators for $\SF$ and $\Pi$ (see Proposition~\ref{prop:sf-gl11}):
\begin{align}\label{eqn:dressed-fermions}
    &&\psi^\pm&=\delta(\chi^\pm)=\chi^\pm\otimes e^{\pm \alpha}~,& E&=A~, & N&=A+B~.&
\end{align}
By Lemma \ref{lemma:torus-ope} and \eqref{eqn:N-gauge} the OPEs of these generators are
\begin{align}\label{eqn: OPEs}
    && \psi^+(z)\psi^-(w)&\sim \frac{1}{(z-w)^2}+\frac{E(w)}{z-w}~, & \psi^\pm(z) E(w)&\sim 0, &  N(z)\psi^{\pm}(w)& \sim \frac{\pm \psi^{\pm}(w)}{z-w}~, &\\
    && N(z)N(w)&\sim \frac{2}{(z-w)^2}~, & N(z)E(w)&\sim \frac{1}{(z-w)^2}~, &  \psi^\pm(z)\psi^\pm(w)&\sim0~,\quad E(z)E(w)\sim0~. &\nonumber
\end{align}
\begin{proposition}\label{prop:sf-gl11}
The fields \eqref{eqn:dressed-fermions} satisfy the OPEs \eqref{eqn: OPEs} of the generators of $\voa$, and the resulting homomorphism is an isomorphism
\begin{align*}
    &&\voa&\cong\widehat{\SF}=(\SF\otimes\Pi)^\abgrp~.&
\end{align*}
\end{proposition}
\begin{proof}
By \eqref{eqn: OPEs}, the fields \eqref{eqn:dressed-fermions} generate a quotient of $\voa$ in $\widehat{\SF}$, which gives a homomorphism $\voa\to\widehat{\SF}$. It is injective, since $\voa$ is simple \cite[\S2.2]{CMY2022}; the form of \eqref{eqn: OPEs} is related to the one used there by an automorphism of $\mathfrak{gl}(1|1)$ \cite[Rem.~2.1.1]{CMY2022}. Grade $\voa$ by the $L_0$ of Proposition~\ref{prop:virasoro}, for which $x_{-n}$ has weight $n$ for $x\in\mathfrak{gl}(1|1)$, and $\widehat{\SF}$ by the $L_0$ of Proposition \ref{prop:gauge-vertex superalgebra}(3). The homomorphism preserves these gradings, since the generators have weight one on both sides. Both sides have finite-dimensional weight spaces, since only finitely many charges contribute to each weight of $\widehat{\SF}$, and both have graded dimension
\begin{equation*}
    \prod_{n\geq1}(1+q^n)^2(1-q^n)^{-2}~:
\end{equation*}
for $\voa$ by the PBW theorem, and for $\widehat{\SF}=\bigoplus_{k\in\Z}\SF_k\otimes\hei^{A,B}e^{k\alpha}$ because $e^{k\alpha}$ has weight zero. Hence the homomorphism is an isomorphism.
\end{proof}
This is the construction of the perturbative vertex superalgebra for the 3d $B$-twisted boundary VOSA with gauge group $\abgrp$ and matter representation $T^*\C$ \cite{costelloVertexOperatorAlgebras2019,costelloHiggsCoulombBranches2018,ballin3dMirrorSymmetry2023}. The fields \eqref{eqn:dressed-fermions} are the realisation of $\voa$ by symplectic fermions and two free bosons of \cite{Creutzig:2008an}, see also \cite[App.~C]{CR2013}. From now on we write $E$ for the connection field $A$ of Part \ref{part:I} whenever it is regarded as a generator of $\mathfrak{gl}(1|1)$.

\paragraph{Vertex Superalgebra \#2: $\uoa$.} The fields $\psi^\pm=\delta(\chi^\pm)$ and $E=A$ of $\widetilde{\SF}=(\SF\otimes V_{\Z\alpha})^\abgrp$ satisfy
\begin{align*}
    &&\psi^+(z)\psi^-(w)&\sim\frac{1}{(z-w)^2}+\frac{E(w)}{z-w}~,& \psi^\pm(z)\psi^\pm(w)&\sim0~,& E(z)\psi^\pm(w)&\sim0~,& E(z)E(w)&\sim0~,&
\end{align*}
which are the defining OPEs of $\uoa$ for the restriction of the form of Section~\ref{sec:1}. Note that the field $E$ is central in $\uoa$ but not in $\voa$.
\begin{proposition}\label{prop:sf-sl11}
The homomorphism $\uoa\to\voa$ induced by $\mathfrak{sl}(1|1)\subset\mathfrak{gl}(1|1)$ is injective. Writing $\uoa\subset\voa$ for its image,
\begin{align*}
    &&\lbrace v\in \voa\mid E_nv=0~,\; \forall~n\geq0\rbrace&\mathrel{=} \uoa~.&
\end{align*}
Under the isomorphism of Proposition~\ref{prop:sf-gl11} this subspace is $\widetilde{\SF}$, so that $\uoa\cong\widetilde{\SF}$ with $\psi^\pm\mapsto\delta(\chi^\pm)$ and $E\mapsto A$. In particular, $\widetilde{\SF}$ is generated by these fields.
\end{proposition}
\begin{proof}
Injectivity follows from the PBW theorem. Ordering the PBW basis with the modes $N_{-n}$ first gives
\begin{align*}
    &&\voa&\mathrel{=}\C[N_{-1},N_{-2},\dots]\otimes\uoa~.&
\end{align*}
For $n\geq1$, $E_n$ commutes with the modes of $\psi^\pm$ and $E$, and $[E_n,N_{-m}]=n\,\delta_{n,m}$, so $E_n$ acts as $n\,\partial/\partial N_{-n}\otimes1$; moreover $E_0=0$. This proves the displayed identity. The isomorphism of Proposition~\ref{prop:sf-gl11} sends $E$ to $A$, so by Proposition~\ref{prop:gauge-vertex superalgebra}(1) it maps this subspace onto $\widetilde{\SF}$.
\end{proof}

\paragraph{Vertex Superalgebra \#3: $\woa$.} The third algebra gives the construction in the opposite direction: $\z(\Y(\uoa))\cong\voa$, and on modules $\z^\mu\circ\Y$ is a quasi-inverse of $\X^\mu$ (Theorem~\ref{thm:inv-func-all}). Let
\begin{align*}
    &&\tPi&=\bigoplus_{k\in\Z}\hei^{C,D}e^{k\gamma}~,&
\end{align*}
be the isomorphic copy of $\Pi$ of Section \ref{sec:third}, with $C=\partial \gamma$. As before, $\abgrp$ acts on $\tPi$ by the operator $e^{-tD_0}$ and $\tau\in\abgrp$ acts on the generators of $\uoa$ according to
\begin{align*}
    &&\tau\cdot\psi^{\pm}&=\tau^{\pm1}\psi^{\pm}~, & \tau\cdot E&=E~;&
\end{align*}
this action is generated by the zero mode $N_0$ of $\voa$. We can then consider the $\abgrp$-invariant vertex superalgebra $(\uoa\otimes \tPi)^\abgrp$. By \eqref{eqn:primed} an invariant set of generators for this vertex superalgebra is
\begin{align}\label{eqn:primed-sf}
    &&\phi^\pm&=\delta'(\chi^\pm)=\psi^\pm\otimes e^{\pm\gamma}~, & E'&=C+E~, & N'&=C+D~,& A&=E~. &
\end{align}
The OPEs for these generators are
\begin{align*}
    &&\phi^+(z)\phi^-(w)&\sim \frac{1}{(z-w)^2}+\frac{E'(w)}{z-w}~, & \phi^\pm(z) E'(w)&\sim 0~, & N'(z)\phi^\pm(w)&\sim \frac{\pm\phi^\pm(w)}{z-w}~,&\\
    &&N'(z)N'(w)&\sim \frac{2}{(z-w)^2}~, & N'(z)E'(w)&\sim \frac{1}{(z-w)^2}~,& \phi^\pm(z)\phi^\pm(w)&\sim0~,\quad E'(z)E'(w)\sim0~,&
\end{align*}
and $A$ has regular OPE with all of them. In accordance with Proposition \ref{prop:third},
\begin{align*}
    &&(\uoa\otimes\tPi)^\abgrp &\cong \voa\otimes\hei^A~,&
\end{align*}
where the copy of $\voa$ is generated by $(\phi^\pm,E',N')$, in the roles of $(\psi^\pm,E,N)$. As in the general case, since the $\hei^A$ factor is central, there is an obvious projection $\woa\twoheadrightarrow \voa$ whose kernel is the ideal generated by $A$.

\paragraph{The Lie algebra $\cg$.} For $\cV=\SF$ the structures of Section \ref{sec:cat-general} can be described by affine Lie superalgebras. Since $\voa$ and $\uoa$ are universal affine vertex superalgebras, weak modules for $\voa$ and $\uoa$ are the same as smooth modules of level one for $\widehat{\mathfrak{gl}}(1|1)$ and $\widehat{\mathfrak{sl}}(1|1)$, respectively~\cite{frenkelVertexAlgebrasAlgebraic2004}. A smooth module is a vector superspace with an action of the modes of the generators satisfying the relations of the affine Lie superalgebra, such that every vector is annihilated by the modes of sufficiently large index. Recall from Example~\ref{rem:affine-ml} the Lie superalgebra
\begin{align*}
    &&\cg&=\widehat{\mathfrak{sl}}(1|1)\oplus\bigoplus_{n\geq0}\C N_n\;\subset\;\widehat{\mathfrak{gl}}(1|1)~,&
\end{align*}
where $\widehat{\mathfrak{sl}}(1|1)$ is spanned by the $\psi^\pm_m$, $E_m$, $m\in\Z$, and the central element $K$. The letters $\mathfrak{ml}$ stand for \emph{middle linear} since we have $\widehat{\mathfrak{sl}}(1|1)\subset\cg\subset\widehat{\mathfrak{gl}}(1|1)$. It is a Lie subalgebra, with
\begin{align}\label{eqn:gauge-relations-sf}
    &&[N_n,\psi^\pm_m]&=\pm\psi^\pm_{n+m}~,& [N_n,E_m]&=n\delta_{n+m,0}K~,& [N_n,N_{n'}]&=0~,&
\end{align}
for $n,n'\geq0$ and $m\in\Z$, and $\widehat{\mathfrak{gl}}(1|1)=\bigoplus_{n\geq1}\C N_{-n}\oplus\cg$. It can be characterised as the centraliser of the modes $E_n$, $n\geq1$. In the notation of Section \ref{sec:cat-general}, $\widehat{\mathfrak{gl}}(1|1)$ and $\cg$ are the subalgebras of $\lmodes$ and $\lplus$ spanned by the modes of the generators, and they have the same modules (by Propositions~\ref{prop:sf-gl11} and~\ref{prop:sf-sl11} and Example~\ref{rem:affine-ml}). A $\uoa$-module with gauge action in the sense of Definition \ref{def:gauge-module} is the same as a smooth module of level one for $\cg$, and we call it a $\cg$-module.  Thus a $\cg$-module is a $\uoa$-module together with two further pieces of structure: the action of $N_0$, and the gauge action of the $N_n$, $n\geq1$. Indeed $[N_n,\psi^\pm(z)]=\pm z^n\psi^\pm(z)$ and $[N_n,E(z)]=nz^{n-1}$, so $N_n$ acts as the infinitesimal gauge transformation $z^n$ on fields of charge $\pm1$ and on functions on connections.

\subsection{A category of $\voa$-modules}\label{sec:cat}
The following is \cite[(3.4)]{CR2013} and \cite[(2.2)]{CMY2022}, with the field $N$ used there replaced by $N-E$.
\begin{proposition}[\cite{CR2013,CMY2022}]\label{prop:virasoro}
$\voa$ is a VOSA, with Virasoro field given by
\begin{align*}
    &&L(z)&=\frac{1}{2}:NE+EN+\psi^-\psi^+-\psi^+\psi^-:(z)-\frac{1}{2}:EE:(z)~.&
\end{align*}
With this normalization, the central charge is 0 and the fields $N(z)$, $E(z)$ and $\psi^\pm(z)$ are Virasoro primary fields of conformal dimension 1. 
\end{proposition}
\begin{remark}\label{rem:sf-conformal}
Notice that in terms of \eqref{eqn:dressed-fermions}, $L=\,:\!\chi^-\chi^+\!:+:\!AB\!:$, the conformal vector of Proposition \ref{prop:gauge-vertex superalgebra}(3).
\end{remark}
We begin our analysis with a category of $\voa$-modules $\Cat$, following \cite{CR2013,CMY2022}. We take $\Cat$ to be the category $\mathcal{O}^{\mathrm{fin}}_1$ of \cite{CMY2022}. This is the category of finite-length grading-restricted generalised $\voa$-modules on which $N_0$ and $E_0$ act semisimply. The Verma module $V_{\mu,\nu}$ is the universal module generated by a highest weight vector $\ket{\mu,\nu}$ annihilated by $\psi^+_0$ and by all positive modes, and satisfying
\begin{align*}
    &&E_0\ket{\mu,\nu}&=\mu\ket{\mu,\nu}~,& N_0\ket{\mu,\nu}&=\nu\ket{\mu,\nu}~.&
\end{align*}
In the notation of \cite{CR2013,CMY2022}, whose $N$ is our $N-E$, we have $V_{\mu,\nu}=\widehat{V}_{\nu-\mu-\frac12,\mu}$; for $\mu=0$ below, $A_\nu=\widehat{A}_{\nu,0}$, and $P_\nu$ is the projective cover of $\widehat{A}_{\nu,0}$. The Verma modules with $\mu\notin\Z$ are irreducible, and we call these modules \textit{typical}. For $\mu\in\Z$ they are reducible. We describe the case $\mu=0$. The other integral values of $\mu$ are related to it by the spectral flow automorphisms $\sigma^\ell$, $\ell\in\Z$, of \cite[(3.7)]{CR2013}: twisting by $\sigma^\ell$ is invertible, preserves $\Cat$ \cite[\S2.4]{CMY2022}, and maps modules on which $E_0$ acts by $\mu$ to modules on which $E_0$ acts by $\mu+\ell$. The Verma module $V_{0,\nu}$ has an irreducible quotient which we denote $A_\nu$, and we call these modules \textit{atypical}. The atypical irreducible modules satisfy, up to parity shifts, non-split short exact sequences
\begin{align*}
    &&0\to A_{\nu-1}&\to V_{0,\nu} \to A_{\nu}\to 0~.&
\end{align*}
This collection of modules is not closed under tensor product \cite[(3.31c)]{CR2013}. To remedy this, one also needs the indecomposable reducible modules $P_\nu$, the projective covers of the $A_\nu$ in $\Cat$. The $P_\nu$ are weight modules for $N_0$ and $E_0$, but $L_0$ does not act semisimply on them. They satisfy, up to parity shifts, non-split short exact sequences
\begin{align}\label{eqn:proj-ses}
    &&0\to V_{0,\nu+1}&\to P_\nu \to V_{0,\nu}\to 0~,&
\end{align}
and have composition factors displayed by the following Loewy diagram:
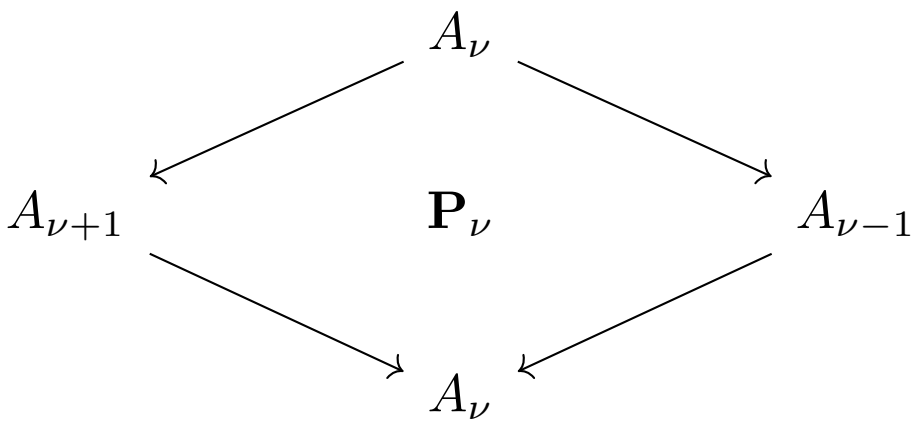
\begin{center}
    \begin{tikzcd}
        && A_\nu \arrow[rrd] \arrow[lld] && \\
        A_{\nu+1} \arrow[rrd] && \mathbf{P_\nu} && A_{\nu-1} \arrow[lld] \\
        && A_\nu &&
    \end{tikzcd}
\end{center}
The category decomposes according to the eigenvalues of $E_0$ and $N_0$ \cite[\S\S2.2, 2.4]{CMY2022}:
\begin{align*}
    &&\Cat &=\bigoplus_{\mu\in\C \atop [\nu]\in\C/\Z } \Cat^{\mu,[\nu]}~,& \Cat^\mu&=\bigoplus_{[\nu]\in\C/\Z}\Cat^{\mu,[\nu]}~,&
\end{align*}
where $\Cat^\mu$ is the full subcategory of modules on which the central element $E_0$ acts by $\mu$, and $\Cat^{\mu,[\nu]}\subset\Cat^\mu$ is the full subcategory of modules on which the eigenvalues of $N_0$ lie in $\nu+\Z$. We call the $\Cat^{\mu,[\nu]}$ \textit{blocks}, although they decompose further; there are no non-zero morphisms or extensions between objects of different blocks. The blocks with $\mu\notin\Z$ are called \textit{typical} and those with $\mu\in\Z$ \textit{atypical}. We will make use of the following fact:
\begin{itemize}
    \item[(C)] $\Cat^\mu$ is semisimple if and only if $\mu\notin\Z$; for $\mu\notin\Z$ its simple objects are the Verma modules $V_{\mu,\nu}$, $\nu\in\C$, and their parity shifts \cite[\S2.2, (2.6)--(2.7) and Theorem~2.4.6]{CMY2022}.
\end{itemize}

\begin{proposition}\label{prop:sf-hyp}
For every $\mu\in\C$ the category $\Cat^\mu$ satisfies the conditions \textup{(G1)--(G3)} of Section \ref{sec:cat-general}. Consequently all the results of Section \ref{sec:equivalence} hold for it. In particular:
\begin{enumerate}
    \item $\X^\mu(M)=\bigcap_{n\geq1}\ker E_n$ defines an exact and fully faithful functor from $\Cat^\mu$ to $\cg$-modules, an equivalence onto its essential image $\tCat^\mu$ with quasi-inverse $\z^\mu\circ\Y$, and $\C[N_{-1},N_{-2},\dots]\otimes\X^\mu(M)\cong M$.
    \item Every $X$ in $\tCat^\mu$ is free over $\C[E_{-1},E_{-2},\dots]$ on $X_0=\bigcap_{n\geq1}\ker N_n$. With $g(z)=\exp\big(\sum_{n\geq1}E_{-n}z^n/n\big)$, the dressed fields
    \begin{align}\label{eqn:hat-fermions}
        &&\hpsi^+(z)&=g(z)^{-1}\psi^+(z)~,& \hpsi^-(z)&=g(z)\,\psi^-(z)~,& \hpsi^\pm(z)&=\sum_{m\in\Z}\hpsi^\pm_mz^{-m-1}~,&
    \end{align}
    commute with the $E_{-n}$ and with the $N_n$, $n\geq1$, preserve $X_0$, and satisfy
    \begin{align}\label{eqn:twisted-relations-sf}
        &&[\hpsi^+_m,\hpsi^-_n]&=(m+\mu)\,\delta_{m+n,0}~,& [\hpsi^\pm_m,\hpsi^\pm_n]&=0~.&
    \end{align}
\end{enumerate}
\end{proposition}
\begin{proof}
By Proposition~\ref{prop:sf-gl11} and Remark~\ref{rem:sf-conformal}, the conformal vector of Proposition~\ref{prop:virasoro} is that of Proposition~\ref{prop:gauge-vertex superalgebra}(3), so Remark~\ref{rem:G-conformal} applies: every object of $\Cat^\mu$ is grading-restricted, $E_0$ acts by $\mu$ and $N_0$ semisimply by definition, and $\Cat^\mu$ is closed under isomorphisms, submodules, quotients and finite direct sums. Part (1) is Proposition \ref{prop:fnc1} and Theorem \ref{thm:inv-func-all}, and part (2) is Lemma \ref{lemma:structure} for $v=\chi^\pm$: in \eqref{eqn:twisted-relations} we have $\chi^+_1\chi^-=\ket{0}$ and $\chi^+_j\chi^-=0$ for the other $j\geq0$, so $[\hpsi^+_m,\hpsi^-_n]=\binom{m+\mu}{1}\delta_{m+n,0}$.
\end{proof}

As a $\uoa$-module, $\X^\mu(V_{\mu,\nu})$ is induced from the space spanned by $\ket{\mu,\nu}$ and $\psi^-_0\ket{\mu,\nu}$, on which the action of $E_0$ and $\psi^\pm_0$ does not depend on $\nu$. So $\X^\mu(V_{\mu,\nu})\cong\X^\mu(V_{\mu,\nu'})$ as $\uoa$-modules for all $\nu,\nu'\in\C$. Since $V_{\mu,\nu}\not\cong V_{\mu,\nu'}$ for $\nu\neq\nu'$, and a fully faithful functor reflects isomorphisms, this shows the failure of fullness in Proposition~\ref{prop:fnc1}(2).

\section{\texorpdfstring{Generic semisimplicity}{Generic semisimplicity}}\label{sec:semisimplification}

\subsection{An example: Verma modules}\label{sec:verma-example}

We first describe $\X^\mu(V_{\mu,\nu})$ explicitly; this is used in the proof of Theorem~\ref{thm:sf-fibres}. For these modules, Appendix~\ref{app:verma} works out the isomorphism of Theorem~\ref{thm:inv-func-all} explicitly.

\begin{example}\label{ex:verma}
Let $\mu,\nu\in\C$. By the PBW theorem, $V_{\mu,\nu}$ has a basis of monomials in the modes $N_{-n}$, $E_{-n}$, $\psi^\pm_{-n}$, $n\geq1$, and $\psi^-_0$, applied to $\ket{\mu,\nu}$. The mode $E_n$, $n\geq1$, acts as $n\,\partial/\partial N_{-n}$ and commutes with the other modes, so $\X^\mu(V_{\mu,\nu})$ is spanned by the monomials without modes of $N$,
\begin{align*}
    E^{r_m}_{-m} (\psi^+_{-m})^{p_m} (\psi^-_{-m})^{q_m}\dots E^{r_1}_{-1} (\psi^+_{-1})^{p_1} (\psi^-_{-1})^{q_1} (\psi^-_0)^{q_0}\ket{\mu,\nu}~,
\end{align*}
with $p_i,q_i\in\lbrace0,1\rbrace$ and $r_i\in\mathbb{N}$, in accordance with $\C[N_{-1},N_{-2},\dots]\otimes\X^\mu(V_{\mu,\nu})\cong V_{\mu,\nu}$. A monomial with $a$ modes of $\psi^+$ and $b$ modes of $\psi^-$ has $N_0$-weight $\nu+a-b$.

\end{example}

\subsection{Semisimplicity of the family}

The following corollary of Theorem \ref{thm:inv-func-all} is one of the primary motivations for this construction.

\begin{corollary}\label{cor:semisimple}
Let $\mu\in\C$.
\begin{enumerate}
    \item $\tCat^\mu$ is an abelian category, equivalent to $\Cat^\mu$ through $\X^\mu$ and $\z^\mu\circ\Y$, and it is semisimple if and only if $\mu\in\C\backslash\Z$.
    \item For $\mu\notin\Z$ every object of $\tCat^\mu$ is a semisimple $\cg$-module: it is a finite direct sum of modules $\X^\mu(V_{\mu,\nu})$ and their parity shifts, and $\X^\mu(V_{\mu,\nu})$ has no proper non-zero subspace stable under the modes of $\psi^\pm$ and $E$ and under the $N_n$, $n\geq0$.
    \item A short exact sequence in $\tCat^\mu$ splits if and only if it splits as a sequence of $\uoa$-modules. However, for no $\mu$ is a non-zero object of $\tCat^\mu$ semisimple as a module for $\uoa$ alone.
\end{enumerate}
\end{corollary}
\begin{proof}
(1) is Corollary \ref{cor:family}(1) and (C). (2) follows from Corollary \ref{cor:family}(2) and the description of the simple objects in (C). (3) is Corollary \ref{cor:family}(3).
\end{proof}
By (1), the semisimplicity of the family is equivalent to the semisimplicity of the typical blocks of $\Cat$, which is quoted from \cite{CMY2022}; what the triangle adds is the identification of $\Cat^\mu$ with a category of $\uoa$-modules with gauge action on which the connection $E(z)dz$ has a regular singularity of residue $\mu$.

\subsection{Semisimplicity of the fibres}\label{sec:sf-fibres}

We now specialise to the connection $\mu\,dz/z$, as in Section \ref{sec:specialisation}. Let $\mathsf{A}_\mu$ be the associative superalgebra generated by odd elements $\chi^\pm_m$, $m\in\Z$, with relations
\begin{align}\label{eqn:A-mu}
    &&[\chi^+_m,\chi^-_n]&=(m+\mu)\,\delta_{m+n,0}~,& [\chi^\pm_m,\chi^\pm_n]&=0~.&
\end{align}
It is the quotient of the mode algebra of $\uoa$ by the relations $E_n=\mu\delta_{n,0}$, so a weak $\uoa$-module on which $E(z)$ acts as $\mu/z$ is the same as an $\mathsf{A}_\mu$-module on which every vector is annihilated by $\chi^\pm_m$ for $m$ large. For $\mu=0$ it is the mode algebra of $\SF$. In general the fields $\chi^\pm(z)=\sum_m\chi^\pm_mz^{-m-1\mp\mu}$ satisfy the OPE \eqref{eq:SFOPEs} and are multiplied by $e^{\mp2\pi i\mu}$ when $z$ goes once around the origin, so $\mathsf{A}_\mu$ is the mode algebra of symplectic fermions twisted by $q=e^{2\pi i\mu}\in\abgrp$, in the convention stated after Lemma~\ref{lemma:structure}. The shift $\chi^+_m\mapsto\chi^+_{m+1}$, $\chi^-_n\mapsto\chi^-_{n-1}$ is an isomorphism $\mathsf{A}_{\mu+1}\cong\mathsf{A}_\mu$, so $\mathsf{A}_\mu$ depends only on $q$ up to isomorphism. For $X$ in $\tCat^\mu$ the fibre
\begin{align*}
    &&\Sp^\mu(X)&=X\Big/\sum_{n\geq1}E_{-n}X&
\end{align*}
is a module for $\mathsf{A}_\mu$, with $\chi^\pm_m$ acting through $\psi^\pm_m$, and it is graded by the eigenvalues of $N_0$, for which $\chi^\pm_m$ has degree $\pm1$.

\begin{theorem}\label{thm:sf-fibres}
Let $\mu\in\C$.
\begin{enumerate}
    \item $\Sp^\mu$ is an exact and fully faithful functor from $\tCat^\mu$ to the category of $N_0$-graded $\mathsf{A}_\mu$-modules on which every vector is annihilated by $\chi^\pm_m$ for $m$ large, with grading-preserving maps, and $\Sp^\mu\circ\X^\mu$ is an equivalence from $\Cat^\mu$ onto its essential image $\mathcal{F}^\mu$.
    \item $\mathcal{F}^\mu$ is semisimple if and only if $\mu\notin\Z$. For $\mu\notin\Z$ its simple objects are, up to parity, the Fock modules $\mathsf{F}_{\mu,\nu}=\Sp^\mu(\X^\mu(V_{\mu,\nu}))$, $\nu\in\C$, generated by a vector $v$ of degree $\nu$ with $\chi^+_mv=0$ for $m\geq0$ and $\chi^-_mv=0$ for $m\geq1$. They are simple as $\mathsf{A}_\mu$-modules, so every object of $\mathcal{F}^\mu$ is a semisimple $\mathsf{A}_\mu$-module.
    \item For $\mu=0$, $\Sp^0(\X^0(\voa))\cong\SF$, and $\mathcal{F}^0$ is a category of $N_0$-graded $\SF$-modules. It is not semisimple; it contains the fibres of the modules $P_\nu$.
\end{enumerate}
\end{theorem}
\begin{proof}
(1) Given by Theorem \ref{thm:specialise}. (2) The first statement follows from (1) and (C). For $X=\X^\mu(V_{\mu,\nu})$ the highest weight vector lies in $X_0$ and is annihilated by $\hpsi^+_m$, $m\geq0$, and $\hpsi^-_m$, $m\geq1$; since $X$ is spanned by the monomials in the $E_{-n}$, $\psi^\pm_{-n}$, $n\geq1$, and $\psi^-_0$ applied to it (Example \ref{ex:verma}), $X_0$ is spanned by the monomials in the $\hpsi^\pm_{-n}$, $n\geq1$, and $\hpsi^-_0$. So $\Sp^\mu(X)\cong X_0$ is a quotient of the Fock module, the $\mathsf{A}_\mu$-module generated by a vector $v$ with the stated relations, which has a basis of monomials in the creation operators $\chi^\pm_{-n}$, $n\geq1$, and $\chi^-_0$ applied to $v$. By \eqref{eqn:A-mu} each creation operator $\chi^\mp_{-m}$ has a non-zero relation with at most one annihilation operator, $\chi^\pm_m$, and the scalar is $\mu\pm m$. For $\mu\notin\Z$ these scalars are all non-zero, so $v$ is obtained, up to a non-zero scalar, from every non-zero vector of the Fock module by applying annihilation operators. Hence the Fock module is simple, and it is isomorphic to $\Sp^\mu(X)$.

(3) $\mathcal{F}^0$ is not semisimple by (2), and it contains the fibres of the $P_\nu$ because these are objects of $\Cat^0$. Moreover $\X^0(\voa)=\uoa$ by Proposition~\ref{prop:sf-sl11}, and $\uoa/\sum_nE_{-n}\uoa\cong\SF$.
\end{proof}

Thus over $\mu$ the fibre is a semisimple category of modules for twisted symplectic fermions if $\mu\notin\Z$, and a non-semisimple category of graded $\SF$-modules if $\mu\in\Z$. The dichotomy is visible in \eqref{eqn:A-mu}: if $\mu\in\Z$, the scalar $m+\mu$ vanishes for $m=-\mu$, so $\chi^+_{-\mu}$ and $\chi^-_{\mu}$ anticommute with all of $\mathsf{A}_\mu$, and the one which is a creation operator generates a proper non-zero submodule of the Fock module.

Up to equivalence, the fibre depends only on $q=e^{2\pi i\mu}\in\C^\times$. Indeed, let $\sigma=\sigma^1$ be the spectral flow of Section~\ref{sec:cat}, which identifies $\Cat^\mu$ with $\Cat^{\mu+1}$. On $\sigma(M)$ the modes $\psi^\pm_m$, $E_m$ and $N_m$ act as $\psi^\pm_{m\pm1}$, $E_m+\delta_{m,0}$ and $N_m+\delta_{m,0}$ act on $M$. So $\X^{\mu+1}(\sigma(M))$ and $\X^\mu(M)$ are the same subspace, and $\Sp^{\mu+1}(\X^{\mu+1}(\sigma(M)))$ is $\Sp^\mu(\X^\mu(M))$ twisted by the isomorphism $\mathsf{A}_{\mu+1}\cong\mathsf{A}_\mu$ above, with the $N_0$-grading shifted by $1$.
\part{Symplectic fermions: non-perturbative gauging and BRST reduction}\label{part:III}

Our construction of Parts~\ref{part:I}~and~\ref{part:II} was motivated by perturbative constructions in the context of boundary VOSAs of $B$-twisted 3d $\mathcal{N}=4$ gauge theories. In fact, $\voa$ is the perturbative boundary VOSA of the $B$-twisted, $U(1)$-gauged hypermultiplet. We now complete this picture and extend $\voa$ by selected simple currents, which physically amounts to adding (non-perturbative) boundary monopole operators. The resulting VOSA is $\SB\otimes \mathcal{FF}$. 

By mirror symmetry, this is (Morita equivalent to) the boundary VOSA of an $A$-twisted free hypermultiplet. In this context, one can go back to $\SF$ by gauging a $U(1)$ symmetry in the $A$-twist, which amounts to performing a BRST reduction of $\SB\otimes \mathcal{FF}$ by an inner $U(1)$ current. See Figure~\ref{fig:vertex superalgebra} for a diagram with these operations, and see Appendix~\ref{app:3d} for more details on the physical motivation. 

At the level of module categories, one can either induce modules to simple-current extensions or do BRST. From this point of view, modules that survive BRST arise from modules that satisfy specific locality conditions.

In this part we first obtain the vertex superalgebra with a large centre $\uoa$, and the functor $\X^\mu$ on modules, as the result of a deformed BRST reduction of the perturbative VOSA $\voa$ (Section~\ref{sec:brst}). We then discuss how generic semisimplicity can be understood in terms of modified locality conditions (Section~\ref{sec:locality}). We conclude by showing that $\uoa$ is also the result of a deformed BRST reduction of $\SB \otimes \mathcal{FF}$ (Section~\ref{sec:monopole}); this last statement is at the level of vertex superalgebras only. See Figure~\ref{fig:modules} for a diagrammatic depiction of these constructions.

\begin{remark}[Notational]In this part $\beta$ and $\gamma$ denote the generators of $\SB$, and the lattice variables of the same name of Part \ref{part:I} are not used. The fields $A$, $B$ of Part \ref{part:I} primarily appear through their combinations $E=A$ and $N=A+B$.
\end{remark}

\section{The way back}\label{sec:brst}

We show that $\uoa$ and $\SF$, and the modules of Parts~\ref{part:I} and~\ref{part:II}, are obtained from $\voa$ and its modules by a BRST reduction with respect to the current $E$, shifted by a background connection $Z$. The result depends on the choice of $Z$: the universal connection gives $\uoa$ and, on modules, the functor $\X^\mu$; a fixed connection gives the fibres of Section~\ref{sec:specialisation}, and $\SF$ for the zero connection. This reverses the perturbative flat gauging of $\SF$.

\subsection{The complex}

Let $Z=\partial\zeta$ be a commutative Heisenberg field, commuting with $\voa$. It will be a new background connection, and $-Z$ takes over the role of $E$ (see \eqref{eqn:E=-Z}). Notice that
\begin{align*}
    &&J&=E+Z~,& J(z)J(w)&\sim0~,&
\end{align*}
is a current of level zero in $\voa\otimes\hei^Z$. Let $b(z)=\sum_nb_nz^{-n-1}$ and $c(z)=\sum_nc_nz^{-n}$ be ghosts, with $[b_m,c_n]=\delta_{m+n,0}$, of cohomological degrees $-1$ and $1$, and let $\Lambda$ be their Fock space, generated by a vector $\ket{0}$ with $b_n\ket{0}=0$ for $n\geq0$ and $c_n\ket{0}=0$ for $n\geq1$. For a weak module $K$ of $\voa\otimes\hei^Z$ we consider the differential and the relative complex
\begin{align}\label{eqn:Q}
    &&Q&=\mathrm{Res}_{z=0}\,c(z)J(z)=\sum_{n\in\Z}c_{-n}J_n~,& C^\bullet_{\mathrm{rel}}(K)&=\lbrace x\in K\otimes\Lambda\mid b_0x=J_0x=0\rbrace~,&
\end{align}
and write $H^\bullet_{E+Z}(K)$ for the cohomology of $(C^\bullet_{\mathrm{rel}}(K),Q)$, the relative semi-infinite cohomology of \cite{voronov1993semi}. We have $Q^2=0$ because the modes of $J$ commute, and $Q$ preserves the relative complex because $[Q,b_0]=J_0$. The kernel of $b_0$ in $\Lambda$ is the exterior algebra $\Lambda[b_{-n},c_{-n}\mid n\geq1]$, on which $c_n$ acts as $\partial/\partial b_{-n}$ for $n\geq1$. Hence on the relative complex
\begin{align}\label{eqn:Q-rel}
    &&Q&=\sum_{n\geq1}c_{-n}\,J_n+\sum_{n\geq1}J_{-n}\,\frac{\partial}{\partial b_{-n}}~.&
\end{align}
The first sum is the differential computing the cohomology of the positive modes of $J$, and the second is the Koszul differential computing the homology of the negative modes. Since $[Q,b_n]=J_n$ and $b_n$ preserves the relative complex, the modes of $J$ act by zero on the cohomology. Thus, acting on elements of $H^\bullet_{E+Z}(K)$,
\begin{equation}\label{eqn:E=-Z}
    E(z)=-Z(z)~.
\end{equation}
The modes of $\psi^\pm$ and of $E$ supercommute with $Q$, $b_0$ and $J_0$, so $H^\bullet_{E+Z}(K)$ is a weak module for $\uoa$. Let $\mu\in\C$. We take $K=M\otimes P$, where $M$ is a weak $\voa$-module on which $E_0$ acts by $\mu$, and $P$ is one of the following three modules:
\begin{enumerate}
    \item Let $\cO^Z_{-\mu}=\mathcal{O} (\Conn_{-\mu}(D^\times)) \cong \C[Z_{-1},Z_{-2},\dots]$ be the $\hei^Z$-module on which $Z_n$ acts by zero for $n\geq1$ and $Z_0$ by $-\mu$. To introduce gauge actions,  write $Y_n=n\,\partial/\partial Z_{-n}$, $n\geq1$, for the gauge vector fields, and put $Y_0=0$, as in (3) below.
    \item For $a\in\Conn_\mu(D^\times)$, we let $\C_{-a}$ be the one-dimensional $\hei^Z$-module on which $Z_n$ acts by $-a_n$. 
    \item Let $\hei^{Z,Y}$ be the Heisenberg algebra generated by $Z$ and a field $Y$ with $Z(z)Y(w)\sim(z-w)^{-2}$ and $Y(z)Y(w)\sim0$, and $\fock{Z,Y}{-\mu,0}$ its Fock module on which $Z_0$ and $Y_0$ act by $-\mu$ and $0$, with highest weight vector $\ket{-\mu,0}$.
\end{enumerate}
On each of these modules $Z_0$ acts by $-\mu$, so that $J_0=0$ on $K$; for any other residue the relative complex would vanish. The first two modules are the functions on $\Conn_{-\mu}(D^\times)$ and their fibres (Section~\ref{sec:conn-modules}), and the third adds the gauge field (Section~\ref{sec:gauging}).

\subsection{The reduction of modules}

We now construct some of the previously introduced modules via BRST reduction. For $x\in M$ and $p\in P$ we write $[x\otimes p\otimes\ket{0}]$ for the class of the vector $x\otimes p\otimes\ket{0}$ of $K\otimes\Lambda$, where $\ket{0}\in\Lambda$ is the ghost vacuum. We take $p=1$, the constant function in $\cO^Z_{-\mu}$ or the basis vector of $\C_{-a}$, or $p=\ket{-\mu,0}$. For $x\in\X^\mu(M)$ this vector is a cocycle of degree zero, since $E_nx=0$ and $Z_np=0$ for $n\geq1$.

\begin{theorem}\label{thm:brst-X}
Let $\mu\in\C$, let $M$ be an object of $\Cat^\mu$ and $X=\X^\mu(M)$.
\begin{enumerate}
    \item $H^i_{E+Z}(M\otimes\cO^Z_{-\mu})=0$ for $i\neq0$, and $x\mapsto[x\otimes1\otimes\ket{0}]$ is an isomorphism
    \begin{align*}
        &&\X^\mu(M)&\xrightarrow{\;\sim\;}H^0_{E+Z}(M\otimes\cO^Z_{-\mu})~,&
    \end{align*}
    natural in $M$. It is an isomorphism of $\cg$-modules, where $N_n$, $n\geq0$, acts on the cohomology through $N_n-Y_n$.
    \item For $a\in\Conn_\mu(D^\times)$ the cohomology $H^\bullet_{E+Z}(M\otimes\C_{-a})$ is concentrated in degree zero, where it is isomorphic to the fibre $X_a$ of Remark \ref{rem:other-fibres}, through $x\mapsto[x\otimes1\otimes\ket{0}]$. In particular
    \begin{align*}
        &&H^0_{E+Z}(M\otimes\C_{-\mu\,dz/z})&\cong\Sp^\mu(\X^\mu(M))~.&
    \end{align*}
    \item The cohomology $H^\bullet_{E+Z}(M\otimes\fock{Z,Y}{-\mu,0})$ is concentrated in degree zero. The fields $\psi^\pm$, $E$ and $N-Y$ commute with $Q$ and satisfy the OPEs \eqref{eqn: OPEs}, so the cohomology is a module for $\voa$, and there is a unique isomorphism of $\voa$-modules $M\to H^0_{E+Z}(M\otimes\fock{Z,Y}{-\mu,0})$ which sends $x\in X$ to the class of $x\otimes\ket{-\mu,0}\otimes\ket{0}$.
\end{enumerate}
\end{theorem}
\begin{proof}
We use two standard facts, the Poincar\'e lemma and the exactness of the Koszul complex. Let $y_n$ and $u_n$, $n\geq1$, be commuting variables and $\theta_n$, $\eta_n$ anticommuting ones.
\begin{itemize}
    \item[(K1)] The complex $\C[y_1,y_2,\dots]\otimes\Lambda[\theta_1,\theta_2,\dots]$ with differential $\sum_n\theta_n\,\partial/\partial y_n$ has cohomology $\C$, in degree zero.
    \item[(K2)] If $K$ is a free module over $\C[u_1,u_2,\dots]$, the complex $K\otimes\Lambda[\eta_1,\eta_2,\dots]$ with differential $\sum_nu_n\,\partial/\partial\eta_n$ has cohomology $K/\sum_nu_nK$, in degree zero.
\end{itemize}
For finitely many variables both are standard. In general, the two complexes are the increasing unions over $r$ of the subcomplexes $\C[y_1,\dots,y_r]\otimes\Lambda[\theta_1,\dots,\theta_r]$ and $K\otimes\Lambda[\eta_1,\dots,\eta_r]$, whose cohomologies are $\C$ and $K/\sum_{n\leq r}u_nK$, in degree zero. Since cohomology commutes with increasing unions, (K1) and (K2) follow.
\bigskip
\noindent\textit{Part (1): the complex.} By Proposition \ref{prop:fnc1}(1), $M\cong\C[N_{-1},N_{-2},\dots]\otimes X$. Under this isomorphism $E_n$, $n\geq1$, acts as $n\,\partial/\partial N_{-n}\otimes1$, and $E_{-n}$ acts as $1\otimes E_{-n}$. On $\cO^Z_{-\mu}$ the modes $Z_n$, $n\geq1$, vanish, and $J_0=E_0+Z_0=0$ on $M\otimes\cO^Z_{-\mu}$. Hence the relative complex is
\begin{align*}
    &&C^\bullet_{\mathrm{rel}}&=\Big(\C[N_{-1},N_{-2},\dots]\otimes\Lambda[c_{-1},c_{-2},\dots]\Big)\otimes\Big(X\otimes\cO^Z_{-\mu}\otimes\Lambda[b_{-1},b_{-2},\dots]\Big)~,&
\end{align*}
and by \eqref{eqn:Q-rel} the differential is the sum of
\begin{align*}
    &&d_1&=\sum_{n\geq1}n\,c_{-n}\frac{\partial}{\partial N_{-n}}~,& d_2&=\sum_{n\geq1}(E_{-n}+Z_{-n})\frac{\partial}{\partial b_{-n}}~,&
\end{align*}
which act on the first and on the second factor respectively. So the complex is a tensor product of two complexes, and its cohomology is the tensor product of their cohomologies.

\medskip
\noindent\textit{Part (1): the cohomology.} By (K1) the cohomology of $d_1$ is $\C$ in degree zero. For $d_2$, put $u_n=E_{-n}+Z_{-n}$. The map
\begin{align*}
    &&\C[u_1,u_2,\dots]\otimes X&\to X\otimes\cO^Z_{-\mu}~,& p\otimes x&\mapsto p(u)(x\otimes1)~,&
\end{align*}
is an isomorphism, since $p(u)(x\otimes1)$ equals $x\otimes p(Z_{-1},Z_{-2},\dots)$ plus terms of lower degree in the $Z_{-n}$. Thus $X\otimes\cO^Z_{-\mu}$ is free over $\C[u_1,u_2,\dots]$ on the subspace $X\otimes1$, and by (K2) the cohomology of $d_2$ is $X$, in degree zero and represented by $X\otimes1\otimes1$.

\medskip
\noindent\textit{Part (1): the module structure.} The map $x\mapsto[x\otimes1\otimes\ket{0}]$ commutes with the modes of $\psi^\pm$ and $E$, which act on $M$ only, and it is natural because a morphism in $\Cat^\mu$ induces a morphism of complexes. For $n\geq1$ we have
\begin{align*}
    &&[N_n,E_m]&=n\delta_{n+m,0}=[Y_n,Z_m]~,&
\end{align*}
so $N_n-Y_n$ commutes with all $J_m$, and $N_0$ commutes with them as well; on the representatives, $(N_n-Y_n)(x\otimes1)=N_nx\otimes1$.

\bigskip
\noindent\textit{Part (2).} The differential $d_1$ is unchanged, and
\begin{align*}
    &&d_2&=\sum_{n\geq1}(E_{-n}-a_{-n})\,\frac{\partial}{\partial b_{-n}}&
\end{align*}
acts on $X\otimes\Lambda[b_{-1},b_{-2},\dots]$. By Lemma \ref{lemma:structure}(1), $X$ is free over $\C[E_{-1},E_{-2},\dots]=\C[E_{-n}-a_{-n}\mid n\geq1]$, so (K2) gives $X/\sum_{n\geq1}(E_{-n}-a_{-n})X=X_a$.

\bigskip
\noindent\textit{Part (3): the cohomology.} On $\fock{Z,Y}{-\mu,0}=\C[Z_{-n},Y_{-n}\mid n\geq1]\ket{-\mu,0}$ the mode $Z_n$, $n\geq1$, acts as $n\,\partial/\partial Y_{-n}$. Hence $J_n$ acts on $\C[N_{-n},Y_{-n}\mid n\geq1]$ as
\begin{align*}
    &&n\Big(\frac{\partial}{\partial N_{-n}}+\frac{\partial}{\partial Y_{-n}}\Big)&=n\,\frac{\partial}{\partial y_n}~,& t_n&=N_{-n}-Y_{-n}~,\quad y_n=Y_{-n}~,&
\end{align*}
in the variables $t_n$ and $y_n$. The relative complex is again a tensor product, of
\begin{itemize}
    \item the complex $\C[t_n,y_n]\otimes\Lambda[c_{-n}]$ with differential $\sum_nn\,c_{-n}\partial/\partial y_n$, whose cohomology is $\C[t_1,t_2,\dots]$ by (K1), and
    \item the complex of $d_2$ in (1), whose cohomology is $X$.
\end{itemize}
So the cohomology is $\C[(N-Y)_{-1},(N-Y)_{-2},\dots]\otimes X$, in degree zero.

\medskip
\noindent\textit{Part (3): the module structure.} The field $N-Y$ commutes with $J$ because the second order poles of $N$ with $E$ and of $Y$ with $Z$ cancel; its OPE with itself is that of $N$, and its OPEs with $\psi^\pm$ and $E$ are those of $N$. As in (1), $x\mapsto[x\otimes\ket{-\mu,0}\otimes\ket{0}]$ is a map of $\cg$-modules from $X$ to the cohomology, where $\cg$ acts through $(\psi^\pm,E,N-Y)$. Since 
\begin{align*}
    &&M&\cong\C[N_{-1},N_{-2},\dots]\otimes X&
\end{align*}
is induced from $\cg$ to $\widehat{\mathfrak{gl}}(1|1)$, this map extends uniquely to a homomorphism of $\voa$-modules from $M$, which is bijective by the description of the cohomology.
\end{proof}

\begin{corollary}\label{cor:brst-alg}
$H^i_{E+Z}(\voa\otimes\hei^Z)=0$ for $i\neq0$, and $\psi^\pm\mapsto[\psi^\pm]$, $E\mapsto[E]=-[Z]$ extends to an isomorphism of vertex superalgebras $\uoa\cong H^0_{E+Z}(\voa\otimes\hei^Z)$. Similarly $H^\bullet_{E}(\voa)\cong\SF$, in degree zero.
\end{corollary}
\begin{proof}
The cohomology of a vertex superalgebra with respect to the zero mode of an odd field, if this zero mode squares to zero, is a vertex superalgebra, and the relative complex is a vertex subalgebra. The subalgebra $\uoa\otimes\ket{0}\otimes\ket{0}$ consists of closed elements, which gives a homomorphism $\uoa\to H^0$. It is bijective by Theorem \ref{thm:brst-X}(1) for $M=\voa$ and $\mu=0$, since $\X^0(\voa)=\uoa$. Since $H^\bullet_E(\voa)=H^\bullet_{E+Z}(\voa\otimes\C_0)$, the last statement follows in the same way from Theorem \ref{thm:brst-X}(2) with $a=0$ and Theorem \ref{thm:sf-fibres}(3).
\end{proof}

To sum up, we have shown that the inverse to perturbative flat gauging is (in this case) a BRST reduction.

\section{Deformed simple current extensions and locality}\label{sec:locality}

We now reinterpret the generic semisimplicity results of Part~\ref{part:II} in terms of locality conditions. We deform the simple current extensions of the singlet algebra that give $\SF$ and the symplectic bosons $\SB$ by the connection $Z$ of Section~\ref{sec:brst}, and study the induction of modules along them.

\subsection{Deformed simple current extensions}\label{sec:def-sce}

Recall from Section~\ref{sec:simple-currents} the decompositions $\SF\cong\bigoplus_{i\in\Z}\sing_i$ and \eqref{eq:sb-dec} of $\SB$, where the $\sing_i$ have weight $-i$ under the action of $\abgrp$. Let $\Sigma^n$, $n\in \Z$ be the spectral flow automorphisms \cite[\S4.1]{CR2013}, \cite[\S2.3]{ballin3dMirrorSymmetry2023}. Then
\begin{align*}
    &&\Sigma^n (\SB ) & =  \bigoplus_{i\in \mathbb{Z}} \sing_i\otimes \fock{S}{n-i}~, & \bigoplus_{n\in\mathbb{Z}} \Sigma^n (\SB ) &=  \bigoplus_{i,j\in \mathbb{Z}} \sing_i\otimes \fock{S}{j}=\SF\otimes V_{\Z}^-~, &
\end{align*}
where $V_{\Z}^-$ is the lattice vertex superalgebra determined by the lattice $\Z\sigma$. Since $\langle\sigma,\sigma\rangle=-1$ is odd, $e^{j\sigma}$ has parity $j \bmod 2$; for a lattice of rank one the trivial cocycle is admissible, and we use it, so that the formulas of Section \ref{sec:1} apply verbatim. By \eqref{eq:sb-dec}, $\beta\in\sing_1\otimes\fock{S}{-1}$ and $\gamma\in\sing_{-1}\otimes\fock{S}{1}$, and the embedding $\SB\subset\SF\otimes V_\Z^-$ is given by $\beta\mapsto\chi^-e^{\sigma}$ and $\gamma\mapsto\chi^+e^{-\sigma}$.

We can therefore construct a commuting square of inclusions:
\begin{equation}\label{cd:first-square}
    \begin{tikzcd}
        \sing\otimes\hei^S \arrow[r] \arrow[d] & \SF\otimes\hei^S \arrow[d] \\
        \SB \arrow[r] & \SF\otimes V_{\Z}^-
    \end{tikzcd}
\end{equation}
The lattice vertex superalgebra $V_\Z^-$ is Morita-trivial \cite[proof of Cor.~5.7]{ballin3dMirrorSymmetry2023}, so a category of modules associated to the bottom-right node is also a category of $\SF$-modules. The significance of this diagram becomes apparent when one considers the construction in \cite{ballin3dMirrorSymmetry2023} of the category of modules that corresponds to the braided tensor category of line operators for the 3d $\mathcal{N}=4$ twisted gauge theory: one begins with a vertex tensor category of modules for $\SB$, and induces these to a category of modules for $\SF\otimes V_\Z^-$. In this section we deform the simple current extensions appearing in this diagram, and hence the induction functors associated with these maps.

We begin by deforming the simple current extensions of the commutative diagram (\ref{cd:first-square}). Recall that the deformed algebra is $\uoa=(\SF\otimes V_{\Z\alpha})^\abgrp$. To match the conventions of the BRST reduction we write $\zeta=-\alpha$ and $Z=\partial\zeta=-E$; this is the commutative Heisenberg field of Section \ref{sec:brst}, by \eqref{eqn:E=-Z}. Then $\psi^\pm=\chi^\pm e^{\mp\zeta}$, and since $\sing_i$ has weight $-i$,
\begin{align*}
    && \uoa&\cong \bigoplus_{i \in \mathbb{Z}} \sing_i\otimes\hei^Ze^{i\zeta}~.&
\end{align*}
The summands $\sing_i\otimes\hei^Ze^{i\zeta}$ can be thought of as deformations of the simple currents $\sing_i$. Since $\langle\zeta,\zeta\rangle=0$ the mode $Z_0$ acts by zero on every $\hei^Ze^{i\zeta}$, and as $\hei^Z$-modules they are all isomorphic to $\hei^Z$. We tensor each node of the diagram \eqref{cd:first-square} with the commutative Heisenberg algebra $\hei^Z$, and in each extension that involves the currents $\sing_i$ we extend by $\sing_i\otimes\hei^Ze^{i\zeta}$ instead. This yields a deformation of our original commutative square:
\begin{equation}\label{cd:second-square}
    \begin{tikzcd}
        \sing \otimes \hei^S \otimes \hei^Z \arrow[r] \arrow[d] & \uoa \otimes \hei^S \arrow[d] \\
        \SB^Z \arrow[r] & \uoa \otimes V_\Z^-
    \end{tikzcd}
\end{equation}
All four algebras are subalgebras of $\SF\otimes V^-_\Z\otimes V_{\Z\zeta}$, and
\begin{align}\label{eqn:sfz morita decomp}
    &&\uoa \otimes V_{\Z}^- &\cong \bigoplus_{i,j\in\Z} \sing_i\otimes\hei^Ze^{i\zeta}\otimes\fock{S}{j}~, & \SB^Z&\cong \bigoplus_{i\in\Z} \sing_i\otimes\hei^Ze^{i\zeta}\otimes \fock{S}{-i}~.&
\end{align}
The algebra $\SB^Z$ is generated by $\hei^Z$ and the fields $\widetilde{\beta}=\beta e^{\zeta}$, $\widetilde{\gamma}=\gamma e^{-\zeta}$, which satisfy $\widetilde\beta(z)\widetilde\gamma(w)\sim(z-w)^{-1}$ and
\begin{align*}
    &&:\!\widetilde\beta\widetilde\gamma\!:&=\,:\!\beta\gamma\!:+Z=S+Z~.&
\end{align*}
Thus $\SB^Z$ is isomorphic to $\SB\otimes\hei^Z$ as a vertex algebra, although it is a different subalgebra of the ambient algebra: the deformation is not visible in $\SB^Z$ itself, but in the current $S+Z$ of its symplectic bosons, which is shifted by the connection. Taking the direct sum of the spectrally flowed modules $\Sigma^n(\SB^Z)=\bigoplus_{i}\sing_i\otimes\hei^Ze^{i\zeta}\otimes \fock{S}{n-i}$, $n\in\Z$, reproduces the first decomposition in (\ref{eqn:sfz morita decomp}), so that (\ref{cd:second-square}) indeed commutes.

Because $\hei^Z$ is commutative, ``simple current extension'' is used here in a formal sense only: $\hei^Z$ does not have a category of modules in which the $\hei^Ze^{i\zeta}$ are distinguished simple currents. To circumvent this, we adjoin the Heisenberg field $Y$ of Section \ref{sec:brst}, with
\begin{align*}
    &&Z(z)Y(w) &\sim \frac{1}{(z-w)^2}~,& Y(z)Y(w)&\sim0~.&
\end{align*}
Unlike $\hei^Z$, the algebra $\hei^{Z,Y}$ is non-degenerate. Its Fock modules $\fock{Z,Y}{z,y}$ are labelled by the eigenvalues $z$ of $Z_0$ and $y$ of $Y_0$, and $\fock{Z,Y}{z,y}$ has lowest conformal weight $zy$. The module generated by $e^{i\zeta}$ is $\fock{Z,Y}{0,i}$: adjoining $Y$ turns the $\hei^Ze^{i\zeta}$, which were indistinguishable as $\hei^Z$-modules, into pairwise non-isomorphic simple currents. We consider the chain of vertex superalgebras $V_1\subset V_2\subset V_3$,
\begin{align}\label{eqn:V123}
    &&V_1&=\sing\otimes\hei^{S}\otimes\hei^{Z,Y}~,&\\
    &&V_2&=\bigoplus_{i\in\Z}\sing_i\otimes\fock{S}{-i}\otimes\fock{Z,Y}{0,i}~,&\nonumber\\
    &&V_3&=\bigoplus_{i,j\in\Z}\sing_i\otimes\fock{S}{j}\otimes\fock{Z,Y}{0,i}=\voa\otimes V^-_\Z~.&\nonumber
\end{align}
The algebra $V_2$ is generated by $\widetilde\beta$, $\widetilde\gamma$ and $\hei^{Z,Y}$, and it is a simple current extension of $V_1$ by the modules
\begin{align*}
    &&J_k&=\sing_k\otimes\fock{S}{-k}\otimes\fock{Z,Y}{0,k}~,& k&\in\Z~.&
\end{align*}
The algebra $V_3$ is a simple current extension of $V_2$ by the modules $\Sigma^n(V_2)=\bigoplus_i\sing_i\otimes\fock{S}{n-i}\otimes\fock{Z,Y}{0,i}$, $n\in\Z$. Finally, $\bigoplus_i\sing_i\otimes\fock{Z,Y}{0,i}$ is the algebra $(\SF\otimes\Pi)^\abgrp\cong\voa$ of Section \ref{sec:three-vertex superalgebras}, with $A=-Z$ and $B=-Y$ for the fields of $\Pi$, so that
\begin{align}\label{eqn:AB-dictionary}
    &&\psi^\pm&=\chi^\pm e^{\mp\zeta}~,& E&=-Z~,& N&=-Z-Y~.&
\end{align}
This is the extension of $\uoa$ to $\voa$ by the field $Y$; in the BRST description of Section \ref{sec:brst} it is Theorem \ref{thm:brst-X}(3).

\subsection{The singlet algebra module category}

We will make use of the free-field realisation of $\SF$. Let $\rho$ be a free boson with $\langle \rho,\rho\rangle=1$ and $\hei^R$ be the corresponding Heisenberg algebra with generating field $R=\partial\rho$. By the boson-fermion correspondence
\begin{align}\label{eq:sf-ff}
    &&\iota:\SF & \hookrightarrow \ff \cong \bigoplus_{i\in \mathbb{Z}} \fock{R}{i}~,& \iota( \chi^+)&= :R e^{-\rho}: ~,& \iota (\chi^- )&=: e^{\rho}:~. &
\end{align}
The image of $\iota$ can be identified with the kernel of the screening operator $\mathfrak{s} = \mathrm{Res}_{z=0} :e^{\rho}:$ \cite[(2.54)--(2.57), (2.61)]{ballin3dMirrorSymmetry2023}; see also \cite[\S3.4]{beemFreeFieldRealisation2023}, and \cite{Adamovic2003} for $\sing$ as the kernel of $\mathfrak{s}$ on $\fock{R}{0}$, and as $\sing$-modules we have
\begin{align*}
    &&\ker (\mathfrak{s})|_{\fock{R}{i}} &\cong \sing_i~,& \ker (\mathfrak{s})& \cong \SF~.&
\end{align*}

In \cite{BN2024}, a non-semisimple vertex tensor category of $\SB$-modules was constructed, such that it describes the braided tensor category of bulk line operators for the 3d $\mathcal{N}=4$ $A$-twisted free hypermultiplet. This was generalised to any abelian theory with cotangent matter representation and unimodular charge matrix in \cite{ballin3dMirrorSymmetry2023}, by induction from $\SB^{\otimes n}$. Our goal is to observe the effect that the deformation has on the induction along the chain $V_1\subset V_2\subset V_3$.

The source is the category $\Cat_\sing=\mathcal{O}^T_{\mathcal{M}(2)}$ of \cite[Def.~3.12]{CMY2023}; see also the summaries in \cite{CLR2021,CLR2023}. Its objects are the finite direct sums of finite-length $\sing$-modules on each of which the monodromy with $\sing_1$ acts by a scalar. The category of all finite-length $\sing$-modules is too large for our purposes: it contains non-split self-extensions of typical Fock modules and has no non-zero projective objects \cite[\S1.3]{CMY2023}. Our category is also smaller than those of \cite{BN2024,ballin3dMirrorSymmetry2023}, which contain self-extensions of typical modules \cite[Thm.~8.5]{ballin3dMirrorSymmetry2023}. Restricting to semisimple monodromy is the counterpart of working with $\mathcal{O}^{\mathrm{fin}}_1$ rather than the Kazhdan--Lusztig category in Part \ref{part:II}, and it is needed for the semisimplicity statements below.

The category $\Cat_\sing$ is not semisimple. Its indecomposable objects, their extensions and its block decomposition are described in \cite{CMY2023,CLR2021,CLR2023}, and we only isolate the facts that are used below, in a labelling adapted to the free field realisation \eqref{eq:sf-ff}. For $\lambda\in\C$ let $F_\lambda$ denote the restriction to $\sing\subset\hei^R$ of the Fock module of $\hei^R$ on which $R_0$ acts by $\lambda$. With the conformal vector of $\SF$, for which $\chi^-=e^{\rho}$ and $\chi^+=\,:\!Re^{-\rho}\!:$ have weight one, its lowest conformal weight is $\tfrac12\lambda(\lambda+1)$.

In the notation of \cite{CMY2023} with $p=2$, so that $\alpha_+=2$, $\alpha_-=-1$ and $\alpha_0=1$, our $R$ is $-h$, our $F_\lambda$ is their $\mathcal{F}_{-\lambda}$, our $\sing_i$ is their $\mathcal{M}_{1+i,1}$, and the $F_\lambda$ with $\lambda\in\tfrac12+\Z$ are their simple projectives $\mathcal{M}_{r,2}$. We use the following.
\begin{itemize}
    \item[(S1)] $\Cat_\sing$ is a braided tensor category with twist $\theta=e^{2\pi iL_0}$, the $\sing_i$ are simple currents with $\sing_i\otimes_\sing\sing_j\cong\sing_{i+j}$, and their conformal weights lie in $\tfrac12i(i+1)+\Z$ \cite{CMY2023}, \cite[\S3.2]{CMY2021}.
    \item[(S2)] $\sing_i\otimes_\sing F_\lambda\cong F_{\lambda+i}$ for $\lambda\in\C\setminus\Z$ and $i\in\Z$ \cite[Lemma~3.15]{CMY2023}.
    \item[(S3)] There is a block decomposition $\Cat_\sing=\bigoplus_{[\lambda]\in\C/\Z}\Cat_\sing^{[\lambda]}$ preserved by fusion with the simple currents. The block of $[\lambda]\neq[0]$ is semisimple with simple objects $F_{\lambda+i}$, $i\in\Z$, and the block of $[0]$ is not semisimple; it contains the $\sing_i$, the $F_i$ and their projective covers, and the non-split sequences $0\to\sing_i\to F_i\to\sing_{i+1}\to0$ given by the screening operator. Here the block of $[\lambda]$ is the homogeneous summand of $\mathcal{O}^T_{\mathcal{M}(2)}$ containing $F_\lambda$ \cite[Thm.~1.2, Thm.~3.13, Cor.~3.20]{CMY2023}; for $[\lambda]\neq[0]$ it is a direct sum of blocks in the usual sense, while $\Cat_\sing^{[0]}$ is a single block.
\end{itemize}

We let $\Cat_{V_1}$ be the category of $V_1$-modules that are finite direct sums of objects $X\otimes\fock{S}{s}\otimes\fock{Z,Y}{z,y}$, with $X$ in $\Cat_\sing$ and $s,z,y\in\C$. On its objects $S_0$, $Z_0$ and $Y_0$ act semisimply; morphisms only connect summands with equal Fock labels, where they are morphisms of the singlet factors. $\Cat_{V_1}$ inherits a vertex tensor structure, with exact tensor product, from the rigid category $\Cat_\sing$ \cite{CMY2023} and from the semisimple categories of Fock modules \cite{CKLR2019}; for tensor products of vertex algebras see \cite{CKMgluing,McRaeDeligne}.

\subsection{Induction and locality}

The first induction functor is given by (see Section \ref{sec:simple-currents})
\begin{align*}
    &&\indfnc{V_2}{V_1}:\Cat_{V_1}[1]&\to V_2\mathrm{-Mod}_{\mathrm{loc}}(\mathrm{Ind}(\Cat_{V_1}))~,& M&\mapsto V_2\otimes_{V_1}M~,&
\end{align*}
where we recall that $\Cat_{V_1}[1]$ denotes the subcategory of objects in $\Cat_{V_1}$ that have trivial monodromy with the $J_k$, and hence are precisely the $V_1$-modules that lift to local $V_2$-modules under induction.

\begin{lemma}\label{lemma: monodromy 1}
Let $\lambda,s,z,y\in\C$. The monodromy of $J_k$ with $F_\lambda\otimes\fock{S}{s}\otimes\fock{Z,Y}{z,y}$ in $\Cat_{V_1}$ is given by
\begin{align*}
    &&\mono_{J_k}&=\exp\left(2\pi i\, k (\lambda+s+z) \right)\mathrm{Id}~.&
\end{align*}
Hence this module belongs to $\Cat_{V_1}[1]$ if and only if $\lambda+s+z\in\Z$.
\end{lemma}
\begin{proof}
By the balancing equation the monodromy of $J$ with $X$ is $\theta_{J\otimes X}\circ(\theta_J^{-1}\otimes\theta_X^{-1})$, where $\theta=e^{2\pi iL_0}$. For $\lambda\notin\Z$, by (S2) and the fusion rules of Fock modules \cite{CKLR2019}, $J_k\otimes_{V_1}\big(F_\lambda\otimes\fock{S}{s}\otimes\fock{Z,Y}{z,y}\big)\cong F_{\lambda+k}\otimes\fock{S}{s-k}\otimes\fock{Z,Y}{z,y+k}$. On each of the three modules involved $L_0$ acts semisimply with eigenvalues in a single coset of $\Z$, so the twists are scalars. The lowest conformal weight of $\fock{S}{s}$ is $-\tfrac12s^2$, so the difference of the lowest conformal weights of the product and of the module is
\begin{align*}
    \tfrac12(\lambda+k)(\lambda+k+1)-\tfrac12\lambda(\lambda+1)-\tfrac12(s-k)^2+\tfrac12s^2+z(y+k)-zy=k(\lambda+s+z)+\tfrac12k~,
\end{align*}
and the conformal weights of $J_k$ lie in $\tfrac12k(k+1)-\tfrac12k^2+\Z=\tfrac12k+\Z$ by (S1). For $\lambda\in\Z$, $F_\lambda$ lies in $\Cat_\sing^{[0]}$, on which the monodromy of $\sing_1$, and hence of every $\sing_k$, is the identity \cite[Def.~3.9]{CMY2023}. Since twists are multiplicative over the three tensor factors of $V_1$, the monodromy of $J_k$ is then that of the Fock factors, which is $\exp(2\pi i\,k(s+z))=\exp(2\pi i\,k(\lambda+s+z))$ by the same computation.
\end{proof}

For the remaining indecomposable objects of the atypical block $[\lambda]=[0]$ we use that the monodromy of $\sing_k$ with every indecomposable object of $\Cat_\sing$ is a scalar. This holds by the definition of $\mathcal{O}^T_{\mathcal{M}(2)}$ \cite[Def.~3.9, Def.~3.12]{CMY2023}: an indecomposable object lies in a single homogeneous summand, on which the monodromy of $\sing_1$ is a scalar, and by the hexagon identity that of $\sing_k$ is its $k$-th power. Since $S_0$, $Z_0$ and $Y_0$ act semisimply, the monodromy of $J_k$ with every indecomposable object of $\Cat_{V_1}$ is then a scalar; on $X\otimes\fock{S}{s}\otimes\fock{Z,Y}{z,y}$ with $X$ in $\Cat_\sing^{[\lambda]}$ it equals its value for $X=F_\lambda$, given by Lemma~\ref{lemma: monodromy 1}. Hence every indecomposable object of $\Cat_{V_1}$ has a charge, $\Cat_{V_1}[1]=\Cat_{V_1}^{(1)}$, and an object $X\otimes\fock{S}{s}\otimes\fock{Z,Y}{z,y}$ of $\Cat_{V_1}$ with $X$ in the block $\Cat^{[\lambda]}_\sing$ lifts to a $V_2$-module if and only if $\lambda+s+z\in\Z$.

The second induction functor is
\begin{align*}
    &&\indfnc{V_3}{V_2}:\Cat_{V_2}[1]&\to V_3\mathrm{-Mod}_{\mathrm{loc}}(\Cat_{V_2})~,& M&\mapsto V_3\otimes_{V_2}M~,&
\end{align*}
whose source category is the target of the first induction functor, $\Cat_{V_2}=V_2\mathrm{-Mod}_{\mathrm{loc}}(\mathrm{Ind}(\Cat_{V_1}))$, which contains the image $\indfnc{V_2}{V_1}(\Cat_{V_1}[1])$. By Theorem \ref{thm:ind-functor}, $\Cat_{V_2}$ is a vertex tensor category. The objects of $\Cat_{V_1}$ are $C_1$-cofinite (for the singlet factor by \cite[Thm.~1.1]{CMY2023}), so $\mathrm{Ind}(\Cat_{V_1})$ is cocomplete with tensor product cocontinuous in each factor \cite{CMYdirectlimit}, \cite[Thm.~6.8, Thm.~6.10]{McRaeNegron2026}, and hence so is $\Cat_{V_2}$. The infinite order simple current extension $V_3=\bigoplus_{n\in\Z}\Sigma^n(V_2)$ is therefore a commutative algebra in $\Cat_{V_2}$ itself, and no further completion is needed (cf.\ \cite{AugerRupert2018}). Since $V_2\subset V_3$ are commutative algebras in $\mathrm{Ind}(\Cat_{V_1})$, local $V_3$-modules in $\Cat_{V_2}$ are the same as local $V_3$-modules in $\mathrm{Ind}(\Cat_{V_1})$, and $\indfnc{V_3}{V_2}\circ\indfnc{V_2}{V_1}\cong\indfnc{V_3}{V_1}$. The simple currents of $V_2$ appearing in $V_3$ are
\begin{align*}
    &&\Sigma^n(V_2)&=\bigoplus_{k\in\Z}\sing_k\otimes\fock{S}{n-k}\otimes\fock{Z,Y}{0,k}=\indfnc{V_2}{V_1}\big(\sing\otimes\fock{S}{n}\otimes\fock{Z,Y}{0,0}\big)~,& n&\in\Z~,&
\end{align*}
where $\sing\otimes\fock{S}{n}\otimes\fock{Z,Y}{0,0}$ lies in $\Cat_{V_1}[1]$: by the computation in the proof of Lemma \ref{lemma: monodromy 1} its monodromy with $J_k$ is $e^{2\pi i\,nk}=1$.
\begin{lemma}\label{lemma: monodromy 2}
Let $\mathsf{X}=\indfnc{V_2}{V_1}\big(F_\lambda\otimes\fock{S}{s}\otimes\fock{Z,Y}{z,y}\big)$ with $\lambda+s+z\in\Z$. The monodromy of $\Sigma^n(V_2)$ with $\mathsf{X}$ in $\Cat_{V_2}$ is given by
\begin{align}\label{eqn: monodromy 2}
    &&\mono_{\Sigma^n(V_2)}&=e^{-2\pi i\, ns}\,\mathrm{Id}~.&
\end{align}
Hence $\mathsf{X}$ belongs to $\Cat_{V_2}[1]$ if and only if $s\in\Z$.
\end{lemma}
\begin{proof}
By Theorem \ref{thm:ind-functor} the induction functor is a braided tensor functor, so the monodromy of two induced modules is the image of the monodromy of the $V_1$-modules they are induced from. The monodromy of $\sing\otimes\fock{S}{n}\otimes\fock{Z,Y}{0,0}$ with $F_\lambda\otimes\fock{S}{s}\otimes\fock{Z,Y}{z,y}$ is that of the Heisenberg factors $\fock{S}{n}$ and $\fock{S}{s}$, which by the balancing equation is the exponential of $2\pi i$ times $-\tfrac12(s+n)^2+\tfrac12s^2+\tfrac12n^2=-ns$. Since $\sing$ is the unit object, the same holds with $F_\lambda$ replaced by any object $X$ of $\Cat_\sing^{[\lambda]}$.
\end{proof}

Let $\Cat_{V_3}$ denote the category of $V_3$-modules obtained by the two inductions from those objects of $\Cat_{V_1}$ that satisfy both locality conditions. Recall from \eqref{eqn:V123} and \eqref{eqn:AB-dictionary} that $V_3\cong \voa\otimes V_{\Z}^-$ with $E=-Z$. Since $E_0$ is central, $\Cat_{V_3}$ decomposes according to its eigenvalue $\mu$; we write $\Cat_{V_3}^\mu$ for the summands.

\begin{theorem}\label{thm:a-side}
Let $X$ be a non-zero object of the block $\Cat_\sing^{[\lambda]}$ and $s,z,y\in\C$.
\begin{enumerate}
    \item The $V_1$-module $X\otimes\fock{S}{s}\otimes\fock{Z,Y}{z,y}$ lifts to a $V_3$-module if and only if
    \begin{align*}
        &&s&\in\Z~,& \lambda+z&\in\Z~.&
    \end{align*}
    On the resulting $V_3$-module $E_0$ acts by $\mu=-z$. In other words, $\Cat^\mu_{V_3}$ is induced from the block $\Cat_\sing^{[\mu]}$ of the singlet algebra, tensored with Fock modules.
    \item $\Cat^\mu_{V_3}$ is semisimple if and only if $\mu\notin\Z$.
\end{enumerate}
\end{theorem}
\begin{proof}
(1) is the combination of Lemmas \ref{lemma: monodromy 1} and \ref{lemma: monodromy 2} with \eqref{eqn:AB-dictionary}, for general $X$ in the form of the paragraph after Lemma \ref{lemma: monodromy 1} and the last sentence of the proof of Lemma \ref{lemma: monodromy 2}. (2) By Theorem \ref{thm:ind-functor} and Lemma \ref{lemma:rup}, applied to $V_1\subset V_2$ and to $V_1\subset V_3$, the functors $\indfnc{V_2}{V_1}$ and $\indfnc{V_3}{V_2}\circ\indfnc{V_2}{V_1}\cong\indfnc{V_3}{V_1}$ are exact and strong exact and send simple objects to simple objects. Here $V_3$ is the simple current extension of $V_1$ by the $\sing_k\otimes\fock{S}{n-k}\otimes\fock{Z,Y}{0,k}$, and there are no fixed points because the simple currents shift the eigenvalues of $Y_0$, respectively of $(S_0,Y_0)$. If $\mu\notin\Z$, the block $\Cat_\sing^{[\mu]}$ is semisimple by (S3), so every object of $\Cat^\mu_{V_3}$ is a direct sum of simple objects. If $\mu\in\Z$, the block $\Cat_\sing^{[0]}$ contains the non-split sequences of (S3); tensoring with Fock modules satisfying the conditions of (1) and inducing gives non-split sequences in $\Cat^\mu_{V_3}$.
\end{proof}

Part (1) is the interpretation of the deformation in terms of locality. Turning on the connection, $Z_0=z=-\mu$, shifts the locality condition for the singlet constituent from $\lambda\in\Z$ to $\lambda\in\mu+\Z$: the deformed extension selects a different block of the singlet algebra, and this block is semisimple unless $\mu\in\Z$ (compare \cite[\S4.2]{GN2026}, where the locality condition is shifted by the holonomy in the same way). Part (2) thus gives an alternative interpretation of generic semisimplicity in terms of locality conditions.

\paragraph{Relation with Part \ref{part:II}.} By Theorem~\ref{thm:a-side}(1), a $V_1$-module $X\otimes\fock{S}{s}\otimes\fock{Z,Y}{z,y}$ lifts to $V_3$ only if $s\in\Z$, and then its factor $\fock{S}{s}$ induces to $V_\Z^-$ itself, up to parity. So every object of $\Cat^\mu_{V_3}$ is of the form $M\otimes V_\Z^-$ for a $\voa$-module $M$ on which $E_0$ acts by $\mu$ and $N_0$ acts semisimply. For $\mu\notin\Z$ the simple objects are obtained from
\begin{align*}
    &&M&=\bigoplus_{k\in\Z}F_{\mu+k}\otimes\fock{Z,Y}{-\mu,y+k}~,& y&\in\C~,&
\end{align*}
which are simple $\voa$-modules with conformal weights bounded below, hence isomorphic to Verma modules $V_{\mu,\nu}$, with $\nu$ determined by $y$ through $N=-Z-Y$. We expect, more precisely:
\begin{assumption}\label{ass:AB}
The $\voa$-modules $M$ such that $M\otimes V^-_\Z$ lies in $\Cat^\mu_{V_3}$ are exactly the objects of the category $\Cat^\mu$ of Section \ref{sec:cat}.
\end{assumption}
Under Assumption \ref{ass:AB} we can apply the functor $\X^\mu$ and the specialisation $\Sp^\mu$ to produce modules for the deformed boundary vertex superalgebra $\uoa$, or equivalently the reductions of Theorem \ref{thm:brst-X}. By Corollary \ref{cor:semisimple} and Theorem \ref{thm:sf-fibres}, the resulting category of $\uoa$-modules with gauge action, and its fibre at $E(z)=\mu/z$, are semisimple if and only if $\mu\notin\Z$.

\section{Monopole operators, the $A$-twist reduction and BRST}\label{sec:monopole}

We conclude by extending $\voa$ to $\SB\otimes \mathcal{FF}$, the boundary VOSA of a gauged $B$-twisted hypermultiplet. Then (through the lenses of mirror symmetry) we recover $\uoa$ as a deformed BRST reduction analogous to the one of Section~\ref{sec:brst}. Unlike in Sections~\ref{sec:brst} and~\ref{sec:locality}, the results of this section are at the level of vertex superalgebras: modules for $\SB\otimes \mathcal{FF}$ are not treated, and we only comment on them in Remark~\ref{rem:brst-modules}.

\subsection{Boundary monopole operators and non-perturbative flat gauging}

We now explain how to go from $\voa$ to $\SB \otimes \mathcal{FF}$ via simple current extensions. Let $G=\,:\!f^+f^-\!:$ be the current of $\ff$, with $G(z)G(w)\sim(z-w)^{-2}$, so that $\ff=\bigoplus_j\fock{G}{j}$ and
\begin{align*}
    &&\SB \otimes \ff  & \cong \bigoplus_{i,j\in \mathbb{Z}} \sing_i\otimes \fock{S}{-i} \otimes \fock{G}{j}~. &
\end{align*}
The charges of $\beta,\gamma$ for $S$ are $-1,+1$ and those of $f^+,f^-$ for $G$ are $+1,-1$.

\begin{lemma}\label{lemma:ff-gl}
The assignment
\begin{align*}
    &&\psi^+&\mapsto\beta f^+~,& \psi^-&\mapsto\gamma f^-~,& E&\mapsto S+G~,& N&\mapsto G+\tfrac12(S+G)~,&
\end{align*}
extends to a homomorphism of vertex superalgebras $\voa\to\SB\otimes\ff$. Under it the current $E$ is the current $J_{\mathrm{BRST}}$ of the $A$-twist.
\end{lemma}
\begin{proof}
A direct computation gives
\begin{align*}
    &&(\beta f^+)(z)\,(\gamma f^-)(w)&\sim\frac{1}{(z-w)^2}+\frac{:\!\beta\gamma\!:(w)+:\!f^+f^-\!:(w)}{z-w}=\frac{1}{(z-w)^2}+\frac{(S+G)(w)}{z-w}~.&
\end{align*}
The OPE of $S+G$ with $\beta f^+$ and with $\gamma f^-$ is regular, because the charges cancel, and its OPE with itself is regular. The field $G+\tfrac12(S+G)$ has charges $\pm1$ on $\beta f^+$ and $\gamma f^-$; its OPE with $S+G$ is that of $G$ with $G$, and its OPE with itself has coefficient $1+2\cdot\tfrac12=2$. These are the OPEs \eqref{eqn: OPEs}, so these fields generate a quotient of $\voa$ in $\SB\otimes\ff$.
\end{proof}
By \eqref{eq:sb-dec}, $\beta f^+$ lies in $\sing_1\otimes\fock{S}{-1}\otimes\fock{G}{1}$, so in the realisation of Lemma \ref{lemma:ff-gl} the field $\psi^+$ lies over $\sing_1\ni\chi^-$, whereas in Section \ref{sec:def-sce} the field $\psi^+=\chi^+e^{-\zeta}$ lies over $\sing_{-1}\ni\chi^+$. The two identifications of $\sing$ with the commutant in $\voa$ of the Heisenberg subalgebra generated by $E$ and $N$ are therefore related by the automorphism of $\sing$ induced by the automorphism $\chi^+\mapsto\chi^-$, $\chi^-\mapsto-\chi^+$ of $\SF$, which exchanges $\sing_i$ and $\sing_{-i}$. The $E_0$-charges agree in the two realisations, so the comparison with Section \ref{sec:locality} in Remark \ref{rem:brst-modules}, which is phrased in terms of these charges, is unaffected; singlet labels are matched through this automorphism.
The image of this homomorphism lies in the subalgebra of $\SB\otimes\ff$ of charge zero for $E_0=(S+G)_0$. The zero mode $E_0=(S+G)_0$ acts semisimply on $\SB\otimes\ff$ with integer
eigenvalues, and by the decomposition above
\begin{align*}
    &&\SB\otimes\ff&=\bigoplus_{n\in\Z}U_n~,&
    U_n&=\bigoplus_{i\in\Z}\sing_i\otimes\fock{S}{-i}\otimes\fock{G}{i+n}~,&
\end{align*}
where $U_n$ is the eigenspace of eigenvalue $n$. The summand $U_0$ is a vertex
subalgebra which contains the image of the homomorphism of Lemma
\ref{lemma:ff-gl}, and it is equal to it \cite[(2.80)]{ballin3dMirrorSymmetry2023}; since $\voa$ is simple \cite[\S2.2]{CMY2022}, the homomorphism is injective,
so that $U_0\cong\voa$. Each $U_n$ is then a $\voa$-module on which $E_0$ acts
by $n$. These modules are simple currents, with $U_m\otimes U_n\cong U_{m+n}$ \cite{CR2013,CMY2022},
and $\SB\otimes\ff$ is the corresponding simple current extension of $\voa$ \cite[\S5]{CR2013}, \cite{Creutzig:2011np} in
the sense of Section \ref{sec:simple-currents}. In the gauge theory the $U_n$
are the boundary monopole operators of charge $n$, and $\SB\otimes\ff$ is the
boundary VOSA of the $B$-twisted theory once they are included
\cite{costelloVertexOperatorAlgebras2019} (see Appendix \ref{app:3d}).

\subsection{BRST as the way back}

 Let us now recall how $\SF$ arises as the BRST reduction of the VOSA $\SB \otimes \mathcal{FF}$ by a diagonal $U(1)$ current. This VOSA has a level-0 current
\begin{align*}
    && J_{\mathrm{BRST}}(z) &= S(z) + G(z)~,&
\end{align*}
and we can take relative BRST cohomology with respect to it, as in \eqref{eqn:Q}. Since the cohomology of $\fock{S}{-i} \otimes \fock{G}{j}$ is one-dimensional, in degree zero, if $i=j$ and vanishes otherwise, one obtains (see \cite{beemFreeFieldRealisation2023,ballin3dMirrorSymmetry2023})
\begin{align}\label{eqn:SF-brst}
     &&H^k_{S+G}( \SB \otimes \ff) &\cong \delta_{k,0}\bigoplus_{i\in \mathbb{Z}}\sing_i \cong \delta_{k,0}\,\SF~.&
\end{align}

By Lemma \ref{lemma:ff-gl} every module for $\SB\otimes\ff$ is a module for $\voa$, and the reduction of Section \ref{sec:brst} can be applied to it: the differential is $Q=\mathrm{Res}\,c\,(S+G+Z)$, the BRST differential of the $A$-twist shifted by the connection $Z$. Notice that the current
\begin{equation*}
    J_{\mathrm{BRST}}^Z (z) = S(z) + G(z) + Z(z)
\end{equation*}
is again level-$0$ because the field $Z(z)$ is commutative and hence central. We write $H^\bullet_{S+G+Z}$ for the cohomology of the relative complex.

\begin{proposition}\label{prop:brst-def}
\leavevmode
\begin{enumerate}
    \item $H^i_{S+G+Z}\left(\SB \otimes \ff \otimes \hei^{Z}\right)=0$ for $i\neq0$, and
    \begin{align*}
        &&\psi^+&\mapsto[\beta f^+]~,& \psi^-&\mapsto[\gamma f^-]~,& E&\mapsto[S+G]=-[Z]~,&
    \end{align*}
    extends to an isomorphism $\uoa\cong H^0_{S+G+Z}\left(\SB \otimes \ff \otimes \hei^{Z}\right)$.
    \item $H^i_{S+G+Z}(\SB\otimes\ff\otimes\hei^{Z,Y})=0$ for $i\neq0$, and the assignment of \textup{(1)} together with $N\mapsto[\,G+\tfrac12(S+G)-Y\,]=[\,G-Y-\tfrac12Z\,]$ extends to an isomorphism $\voa\cong H^0_{S+G+Z}(\SB\otimes\ff\otimes\hei^{Z,Y})$.
\end{enumerate}
\end{proposition}

\begin{proof}
On $\hei^Z$ and on $\hei^{Z,Y}$ the zero mode $Z_0$ acts by zero, so the condition $(S+G+Z)_0=0$ defining the relative complex \eqref{eqn:Q} selects the summand $U_0$ of $\SB\otimes\ff$. Through the isomorphism $\voa\cong U_0$ induced by Lemma~\ref{lemma:ff-gl}, under which $E+Z$ becomes $S+G+Z$, the relative complexes of $\SB\otimes\ff\otimes\hei^Z$ and $\SB\otimes\ff\otimes\hei^{Z,Y}$ are therefore those of $\voa\otimes\hei^Z$ and $\voa\otimes\hei^{Z,Y}$ for the current $E+Z$ of Section~\ref{sec:brst}, as vertex superalgebras with differential. Part (1) is then Corollary~\ref{cor:brst-alg}. Part (2) is Theorem~\ref{thm:brst-X}(3) for $M=\voa$ and $\mu=0$, since $\fock{Z,Y}{0,0}=\hei^{Z,Y}$; as in the proof of Corollary~\ref{cor:brst-alg}, the isomorphism of $\voa$-modules there sends the vacuum to the vacuum, so it is an isomorphism of vertex superalgebras. It sends $N$ to $[N-Y]=[G+\tfrac12(S+G)-Y]$, which equals $[G-Y-\tfrac12Z]$ because $S+G+Z$ vanishes in cohomology by \eqref{eqn:E=-Z}.
\end{proof}

To sum up, the deformation of $\SF$ to $\uoa$ is obtained by shifting the current used in the BRST reduction, $S+G\mapsto S+G+Z$. For $Z=0$ this is the statement that the $A$-twist reduction of $\SB\otimes\ff$ is $\SF$.

\begin{remark}\label{rem:brst-modules}
The shift of the locality condition in Theorem \ref{thm:a-side}(1) is also seen in the BRST description of Proposition \ref{prop:brst-def}. If $P$ is a module for $\SB\otimes\ff$, the relative BRST complex of $P\otimes\fock{Z,Y}{z,y}$ for the current $S+G+Z$ is contained in the eigenspace of $(S+G)_0$ with eigenvalue $-z$: without the connection the reduction imposes $(S+G)_0=0$, and coupling to the connection replaces this by $(S+G)_0=-z=\mu$. For $\mu\notin\Z$ only modules of $\SB\otimes\ff$ with non-integral charges contribute. These do not appear in the reduction at $\mu=0$. We do not compute the cohomology for a suitable category of $\SB\otimes\ff$-modules; by Lemma \ref{lemma:ff-gl} and Theorem \ref{thm:brst-X} it is computed whenever the restriction of the module to $\voa$ lies in $\Cat^\mu$. The comparison of this remark with Theorem \ref{thm:a-side}(1) yields the statement that modules surviving BRST reduction are those satisfying a locality condition.
\end{remark}
\appendix

\section{Verma modules: an explicit computation}\label{app:verma}

In this appendix we demonstrate explicitly, for Verma modules, that the triangle of functors commutes as Theorem \ref{thm:inv-func-all} asserts; the computation of $\X^\mu(V_{\mu,\nu})$ is Example~\ref{ex:verma}. Let $M$ be an object in $\Cat^\mu$. Then applying the three functors in turn yields
\begin{align*}
    &&\z^\mu(\Y(\X^\mu(M)))&=\bigoplus_{[\nu]}\big(\X^\mu(M)^{[\nu]}\otimes\tPi_{[\nu]}\big)^\abgrp\Big/\mathcal{I}_\mu~.&
\end{align*}

\begin{lemma}\label{lemma:inv-func-typical}
Let $\mu,\nu\in\C$. For the Verma module $V_{\mu,\nu}$ there is an isomorphism of $\voa$-modules
\begin{align*}
    &&\z^\mu(\Y(\X^\mu(V_{\mu,\nu})))&\cong V_{\mu,\nu}~,&
\end{align*}
and consequently, for $\widetilde{V}_{\mu,\nu}=\X^\mu(V_{\mu,\nu})$ in $\tCat^\mu$, an isomorphism
\begin{align*}
     &&\X^\mu(\z^\mu(\Y(\widetilde{V}_{\mu,\nu})))&\cong \widetilde{V}_{\mu,\nu}~.&
\end{align*}
In particular, the same holds for every typical module.
\end{lemma}
\begin{proof}
We begin by considering the first statement for a Verma module $V_{\mu,\nu}$ in $\Cat^\mu$, $\mu\in\C$. As a graded vector space, $V_{\mu,\nu}$ has a decomposition
\begin{align*}
    &&V_{\mu,\nu}&= \vP\otimes \vN~,&
\end{align*}
where as a graded vector space $\vN= \C[N_{-1},N_{-2},\dots]$ is the space of polynomials in the negative modes of $N(z)$, and has a basis consisting of monomials of the form
\begin{align}\label{eq:mon-N}
     N^{r_n}_{-n}\dots N_{-1}^{r_1}\ket{\mu,\nu}~,
\end{align}
where $r_i\in\mathbb{N}$. The graded vector space $\vP$ consists of the degree 0 elements of $V_{\mu,\nu}$, as well as polynomials in the negative modes of the fields $E(z)$ and $\psi^\pm(z)$ and has a basis of monomials of the form
\begin{align*}
    E^{r_m}_{-m} (\psi^+_{-m})^{p_m} (\psi^-_{-m})^{q_m}\dots E^{r_1}_{-1} (\psi^+_{-1})^{p_1} (\psi^-_{-1})^{q_1} (\psi^-_0)^{q_0}\ket{\mu,\nu}~,
\end{align*}
where $p_i,q_i\in\lbrace 0,1\rbrace$ and $r_i\in\mathbb{N}$. At the level of graded vector spaces, applying $\X^\mu$ has the effect of selecting the monomials annihilated by the $E_n-\delta_{n,0}\mu$, $n\geq0$. These operators only have non-trivial relations with the modes $N_i$, and hence annihilate $\vP$. On the other hand $E_k$, $k\geq1$, acts on the factor $\vN$ as $k\,\partial/\partial N_{-k}$, so the only elements of $\vN$ annihilated by all of them are the multiples of $\ket{\mu,\nu}$; for instance
\begin{align*}
    &&E_{k}\cdot N_{-k}\ket{\mu,\nu}&=k\ket{\mu,\nu}~.&
\end{align*}
It follows that as graded vector spaces
\begin{align*}
    &&\X^\mu(V_{\mu,\nu})&\cong \vP~.&
\end{align*}
The label $\nu$ is remembered by the $N_0$-grading of $\vP$: a monomial with $a$ modes of $\psi^+$ and $b$ modes of $\psi^-$ has $N_0$-weight $\nu+a-b$. So $\X^\mu(V_{\mu,\nu})=\X^\mu(V_{\mu,\nu})^{[\nu]}$, and by Proposition~\ref{prop:fnc2} only the summand with $\tPi_{[\nu]}$ contributes. To apply $\Y$, we first must tensor with $\tPi_{[\nu]}$:
\begin{align*}
    &&\vP\otimes\tPi_{[\nu]}&=\bigoplus_{\lambda\in \nu+\Z} \vP\otimes\fock{C,D}{0,\lambda}~.&
\end{align*}
As a graded vector space, $\vP\otimes\tPi_{[\nu]}$ has a basis of monomials of the form
\begin{align}\label{eq:mon-YP}
    &&
    C_{-n}^{c_n}D_{-n}^{d_n} E_{-n}^{r_n} (\psi^+_{-n})^{p_n} (\psi^-_{-n})^{q_n} \dots C_{-1}^{c_1}D_{-1}^{d_1} E_{-1}^{r_1} (\psi^+_{-1})^{p_1} (\psi^-_{-1})^{q_1} (\psi^-_0)^{q_0} \ket{0,\lambda,\mu}~,
\end{align}
where $p_i,q_i\in\lbrace 0,1\rbrace$ and $c_i,d_i,r_i\in \mathbb{N}$ and
\begin{align*}
    &&C_0\ket{0,\lambda,\mu}&=0~,&
    &&D_0\ket{0,\lambda,\mu}&=\lambda\ket{0,\lambda,\mu}~,&
    &&E_0\ket{0,\lambda,\mu}&=\mu\ket{0,\lambda,\mu}~.&
\end{align*}
We again have a decomposition of graded vector spaces:
\begin{align*}
    &&\vP\otimes\tPi_{[\nu]} &\cong   \vE\otimes \vQ~,&
\end{align*}
where similarly to before, $\vE=\C[E_{-1},E_{-2},\dots]$ is the space of polynomials in the negative modes of $E(z)$, and has a basis of monomials of the form:
\begin{align}\label{eqn:mon-E}
    &&&E_{-m}^{r_m}\dots E_{-1}^{r_1}\ket{0,\lambda,\mu}~,&
\end{align}
where $r_i\in\mathbb{N}$. Also similarly to before, $\vQ$ consists of the degree 0 elements of $\vP\otimes\tPi_{[\nu]}$, as well as polynomials in the negative modes of $C(z)$, $D(z)$ and $\psi^\pm(z)$. It has a basis of monomials of the form
\begin{align}\label{eqn:mon-Q}
    C_{-n}^{c_n}D_{-n}^{d_n}(\psi^+_{-n})^{p_n} (\psi^-_{-n})^{q_n} \dots C_{-1}^{c_1}D_{-1}^{d_1} (\psi^+_{-1})^{p_1} (\psi^-_{-1})^{q_1} (\psi^-_0)^{q_0} \ket{0,\lambda,\mu}~,
\end{align}
where the indices satisfy the same restrictions as before and the monomials range over $\lambda\in\nu+\Z$. Since the $\hei^A$ factor commutes with the elements of $\vQ$, this decomposition respects the decomposition $\woa$ of \eqref{eqn:woa-voa}, with $\hei^A$ generated by $E$. To fully apply the functor $\Y$, we must compute the $\abgrp$-invariants:
\begin{align*}
    &&\Y(\vP)&=(\vP\otimes\tPi_{[\nu]})^\abgrp\cong \vE\otimes \vQ^\abgrp~,&
\end{align*}
where the isomorphism of graded vector spaces is due to the fact that $\tau\in\abgrp$ acts via $\tau^{N_0\otimes 1-1\otimes D_0}$, meaning that $\vE$ is $\abgrp$-invariant. To compute $\vQ^\abgrp$ we consider the action of $\tau$ on a monomial in $\vQ$
\begin{align}\label{eq:mon-y}
    &&&\tau\cdot C_{m_1}\dots C_{m_c}D_{n_1}\dots D_{n_d}\psi^+_{p_1}\dots \psi^+_{p_a}\psi^-_{q_1}\dots\psi^-_{q_b}\ket{0,\lambda,\mu} &\\
    &&&\qquad =\tau^{\nu+a-b-\lambda} C_{m_1}\dots C_{m_c}D_{n_1}\dots D_{n_d}\psi^+_{p_1}\dots \psi^+_{p_a}\psi^-_{q_1}\dots\psi^-_{q_b}\ket{0,\lambda,\mu}~, &\nonumber
    \end{align}
    where $m_1\leq \dots \leq m_c <0$, $n_1\leq \dots \leq n_d<0$, $p_1<\dots < p_a<0$ and $q_1 < \dots <q_b\leq 0$. The exponent is an integer since $\lambda\in\nu+\Z$. It follows that a monomial in $\vQ$ is invariant if
\begin{align}\label{eqn:invariance-condition}
    &&\lambda&=\nu+a-b ~.&
\end{align}
Next we apply $\z^\mu$ to $\vE\otimes \vQ^\abgrp$. This is achieved by quotienting by the subspace $\mathcal{I}_\mu$. It is easy to see that every monomial in $\vE\otimes \vQ^\abgrp$ that contains a mode of $E(z)$ lies in $\mathcal{I}_\mu$ and that since the $E_n$ are central, that every element of $\mathcal{I}_\mu$ is represented by a non-trivial element of $\vE$ tensored with some element of $\vQ^\abgrp$. It follows then that at the level of graded vector spaces we have
\begin{align*}
    &&\z^\mu(\vE\otimes \vQ^\abgrp)&\cong \vQ^\abgrp~.&
\end{align*}
Let $\mathcal{B}_1$ denote the basis for $\vQ^\abgrp$ consisting of monomials of the following form:
\begin{align}\label{eqn:QT-monomials}
    &&&D_{n_1}\dots D_{n_d}C_{m_1}\dots C_{m_c}\psi^+_{p_1}\dots \psi^+_{p_a}\psi^-_{q_1}\dots\psi^-_{q_b}\ket{0,\nu+a-b,\mu},&
\end{align}
where the indices are the same as in (\ref{eq:mon-y}) and the invariance condition (\ref{eqn:invariance-condition}) has been enforced. Here we have also chosen the ordering where the modes of $D(z)$ appear to the left to make the following change of basis easier to describe.

To make the $\abgrp$-invariance of $\z^\mu(\vE\otimes \vQ^\abgrp)$ more apparent, we will perform a change of basis to monomials that are manifestly invariant. The idea is similar to the dressed symplectic fermions seen in (\ref{eqn:dressed-fermions}). Recall the fields
\begin{align}\label{eqn:monomial-invariance}
    &&\phi^\pm&=\psi^\pm\otimes e^{\pm \gamma}~,&
\end{align}
of \eqref{eqn:primed-sf}, and note that
\begin{align*}
    &&\tau\cdot \phi^\pm=(\tau\cdot \psi^\pm)\otimes (\tau\cdot e^{\pm\gamma})&= (\tau^{\pm1}\psi^\pm)\otimes (\tau^{\mp1}e^{\pm\gamma})=\phi^\pm~.&
\end{align*}
The modes of the dressed fields $\phi^\pm(z)$ can be expressed in terms of the modes of $\psi^\pm(z)$ and $e^{\pm\gamma}(z)$ by:
\begin{align*}
    && \phi^\pm_k&=\sum_{m+n=k-1} \psi^\pm_m \otimes e^{\pm \gamma}_n~.&
\end{align*}
Acting with dressed modes on a ground state $\ket{0,\lambda,\mu}$ yields the formula
\begin{align}\label{eqn:dressed-states}
    &&\phi^\pm_{k}\ket{0,\lambda,\mu}&=\sum_{j\geq 0} \psi^\pm_{k+j} \otimes S^\pm_j(C) \ket{0,\lambda\pm1,\mu} ~,&
\end{align}
where $k\in\Z_{\leq0}$ and the $S^\pm_j(C)$ are polynomials in the modes of $C(z)$. In particular, the $S_j^\pm(C)$ are the coefficients for the creation operator terms  appearing in the expansion of $:e^{\pm \gamma}:$, that is, of $\exp\big(\pm\sum_{n\geq1}C_{-n}z^n/n\big)$.

We will now show that there exists an upper-triangular change of basis from the basis $\mathcal{B}_1$ to a basis with dressed fermions, which we denote $\mathcal{B}_2$, and which consists of monomials of the form
\begin{align}\label{eqn:invariant-basis}
    D_{n_1}\dots D_{n_d}C_{m_1}\dots C_{m_c}\phi^+_{p_1}\dots \phi^+_{p_a}\phi^-_{q_1}\dots \phi^-_{q_b}\ket{0,\nu,\mu}~,
\end{align}
where the indices satisfy the same conditions as earlier for $\mathcal{B}_1$. Also note that in the elements of $\mathcal{B}_2$, the ground state $D_0$ weight is $\nu$, as the shifts by $a-b$ have been absorbed by the dressed fields.
\begin{lemma}\label{lemma:unitriangular}
The set of monomials $\mathcal{B}_2$ is a basis for $\vQ^\abgrp$, and the change of basis from $\mathcal{B}_1$ is unitriangular.
\end{lemma}
\begin{proof}
We can define the degree of homogeneous elements of $\vQ^\abgrp$ using the basis $\mathcal{B}_1$ as follows:
\begin{multline*}
    \deg\big(D_{n_1}\dots D_{n_d}C_{m_1}\dots C_{m_c}\psi^+_{p_1}\dots \psi^+_{p_a}\psi^-_{q_1}\dots\psi^-_{q_b}\ket{0,\nu+a-b,\mu}\big)\\=-\sum_{i=1}^d n_i-\sum_{i=1}^c m_i -\sum_{i=1}^a p_i -\sum_{i=1}^b q_i~.
\end{multline*}
The fixed degree subspaces of $\vQ^\abgrp$ are finite-dimensional, because the indices are bounded by the degree and $\psi^-_0$ occurs at most once. Hence, we can now restrict our attention to finite-dimensional subspaces with some fixed degree.

There is also a fermionic degree filtration on $\vQ^\abgrp$. The $\ell$th piece of this filtration is defined by
\begin{multline*}
    \mathrm{Fil}_\ell(\vQ^\abgrp)=\mathrm{span}_\C \Big\lbrace D_{n_1}\dots D_{n_d}C_{m_1}\dots C_{m_c}\psi^+_{p_1}\dots \psi^+_{p_a}\psi^-_{q_1}\dots\psi^-_{q_b}\ket{0,\nu+a-b,\mu} \;\Big|\\ -\sum_{i=1}^a p_i-\sum_{i=1}^b q_i\leq \ell\Big\rbrace~.
\end{multline*}
A monomial in $\mathcal{B}_2$ belongs to some such subspace and can be expressed as a linear combination of elements in $\mathcal{B}_1$ as follows:
\begin{align*}
   &C_{m_1}\dots C_{m_c}\phi^+_{p_1}\dots \phi^+_{p_a}\phi^-_{q_1}\dots \phi^-_{q_b}\ket{0,\nu,\mu}\\
     &\quad=\sum_{r_1,\dots, r_a \atop s_1,\dots, s_b } C_{m_1}\dots C_{m_c} \Big(\prod_{i=1}^a S^+_{r_i}(C) \Big)\Big(\prod_{j=1}^b S^-_{s_j}(C) \Big) \psi^+_{p_1+r_1}\dots \psi^+_{p_a+r_a}\psi^-_{q_1+s_1}\dots \psi^-_{q_b+s_b}\ket{0,\nu+a-b,\mu} \\
 &\quad=C_{m_1}\dots C_{m_c} \psi^+_{p_1}\dots \psi^+_{p_a}\psi^-_{q_1}\dots \psi^-_{q_b}\ket{0,\nu+a-b,\mu} +\text{lower order terms in } \mathrm{Fil}_{\ell_{a,b}} ~,
\end{align*}
where we have made use of the fact that $S_0^\pm=1$, that the (negative) $C(z)$ modes commute with each other and the fermionic modes, and
\begin{align*}
    &&\ell_{a,b}&=-\sum_{i=1}^a p_i-\sum_{i=1}^b q_i~.&
\end{align*}
The second equality holds because the anticommutators of the fermionic modes are scalars of degree zero, so writing a term in the basis $\mathcal{B}_1$ does not change its fermionic degree, which is $\ell_{a,b}-\sum_ir_i-\sum_js_j$. This is strictly smaller than $\ell_{a,b}$ unless all $r_i$ and $s_j$ vanish. Also note that we have suppressed the $D(z)$ modes as we have ordered these to the far left of the monomials and they are unaffected by the transformation.

As seen in equation (\ref{eqn:dressed-states}), this transformation preserves the degree of elements, since each term in (\ref{eqn:dressed-states}) is homogeneous with respect to degree. It follows that on each finite-dimensional fixed-degree subspace, the change of basis matrix from $\mathcal{B}_1$ to $\mathcal{B}_2$ is unitriangular and hence invertible.
\end{proof}
With the preceding lemma, we may now express $\z^\mu(\vE\otimes \vQ^\abgrp)$ using the dressed fermion basis $\mathcal{B}_2$. To prove the statement, we use the generators \eqref{eqn:primed-sf} of $\woa$,
\begin{align*}
    &&E'&=C+E~,& N'&=C+D~,& \phi^\pm&=\psi^\pm\otimes e^{\pm\gamma}~.&
\end{align*}
On $\z^\mu(\vE\otimes \vQ^\abgrp)\cong \vQ^\abgrp$ the modes $E_{-n}$, $n\geq1$, act by zero and $E_0$ acts by $\mu$, so $E'_n=C_n$ for $n\neq0$, $E'_0=\mu\,\mathrm{Id}$, and $N'_n=C_n+D_n$. Hence the $E_0$-weight label $\mu$ is transferred to the $E'_0$-weight label, and the image $v$ of the ground state $\ket{0,\nu,\mu}$ satisfies
\begin{align*}
    &&E'_0v&=\mu v~, & N'_0v&=\nu v~.&
\end{align*}
The subspace of lowest degree in $\vQ^\abgrp$ is spanned by $v$ and $\phi^-_0v$, whose $N'_0$-weights are $\nu$ and $\nu-1$. Therefore $v$ is annihilated by $\phi^+_0$ and by all positive modes of $E'$, $N'$ and $\phi^\pm$, and by the universal property of the Verma module there is a homomorphism of $\voa$-modules
\begin{align*}
    &&V_{\mu,\nu}&\to\z^\mu(\Y(\X^\mu(V_{\mu,\nu})))~, & \ket{\mu,\nu}&\mapsto v~,&
\end{align*}
where $\voa$ acts on the right-hand side through $(E',N',\phi^\pm)$ in place of $(E,N,\psi^\pm)$. It maps the PBW basis of $V_{\mu,\nu}$ to the vectors
\begin{align*}
    &&N'_{n_1}\dots N'_{n_d}E'_{m_1}\dots E'_{m_c}\phi^+_{p_1}\dots\phi^+_{p_a} \phi^-_{q_1}\dots\phi^-_{q_b}v~,&
\end{align*}
where the indices are the same as those used to describe $\mathcal{B}_2$. These are obtained from $\mathcal{B}_2$ by replacing each $D_n$ by $N'_n=D_n+C_n$, which is again a unitriangular change of basis. Hence the homomorphism is an isomorphism. This proves the first statement.

The second statement follows by applying $\X^\mu$ to the first. All objects in a typical block $\Cat^{\mu,[\nu]}$ are direct sums of Verma modules and their parity shifts, hence the identities extend to all typical modules.
\end{proof}

The isomorphism constructed in this proof is the map $\eta_M$ of Theorem \ref{thm:inv-func-all} for $M=V_{\mu,\nu}$: the highest weight vector is annihilated by the $N_n$, $n\geq1$, so $\Theta$ sends it to $v$, and a homomorphism from a Verma module is determined by the image of the highest weight vector. Thus for Verma modules the bijectivity of $\eta_M$ is the unitriangularity of Lemma \ref{lemma:unitriangular}, and \eqref{eqn:dressed-states} is the last formula of \eqref{eqn:c-action-on-W}. Theorem \ref{thm:inv-func-all} extends the statement to all objects of $\Cat$, in particular to the modules $P_\nu$, and makes it natural.

\section{M\"{o}bius structures}\label{app:mobius}

The proofs of Parts \ref{part:I} and \ref{part:II} do not use the M\"obius structures of the three vertex superalgebras of the triangle. We record them here, for $\cV=\SF$, because a M\"obius structure is needed to define vertex tensor categories \cite{Huang:C1cofinite}, and because they explain why the fibres of the family are of twisted type. Roughly speaking, a M\"{o}bius structure can be thought of as requiring that a vertex superalgebra has an $\mathfrak{sl}_2$-triple $\lbrace L_{-1},L_0,L_1\rbrace$ whereby $L_0$ acts as a Hamiltonian operator.

\begin{definition}
A $\frac{1}{2}\Z$-graded vertex superalgebra is a \textbf{M\"{o}bius} vertex superalgebra if there exists a representation of $\mathfrak{sl}_2$ on $V$ via operators $\lbrace L_{-1}, L_0, L_1\rbrace$ satisfying
\begin{align*}
        &&[L_0,L_1]&=-L_1~,& [L_0,L_{-1}]&=L_{-1}~,& [L_1,L_{-1}]&=2L_0~,&
\end{align*}
such that $L_0$ is the grading operator and $L_{-1}$ is the translation operator of $V$. Additionally, for $n\in\lbrace -1,0,1\rbrace$ and any $u\in V$ the following identity must hold:
\begin{align*}
    &&[L_n,u(z)]&=\sum_{k=0}^{n+1} {n+1\choose k} z^{n+1-k} (L_{k-1}u)(z)~.&
\end{align*}
A module for a M\"obius vertex superalgebra is a weak module on which the M\"obius operators act compatibly, such that $M$ is the direct sum of the generalised eigenspaces of $L_0$ and $Y_M(L_{-1}v,z)=\frac{d}{dz}Y_M(v,z)$ for any $v\in V$.
\end{definition}
Every VOSA is M\"{o}bius, with the $\mathfrak{sl}_2$ representation given by the obvious modes of the Virasoro field. In particular $\voa$ is M\"obius, by Proposition \ref{prop:virasoro}. By Proposition \ref{prop:gauge-vertex superalgebra}(3), $\uoa$ is not conformal: its translation operator is not a mode of any field of $\uoa$. However, we can still define a M\"{o}bius structure on $\uoa$ that agrees with the one on $\voa$.

\begin{proposition}\label{prop:mobius 1}
 $\uoa$ inherits a M\"{o}bius structure from $\voa$.
\end{proposition}
\begin{proof}
The restrictions of the M\"{o}bius operators of $\voa$ to $\uoa$ satisfy the axioms of a M\"{o}bius vertex superalgebra. In particular, in $\voa$ $E$ is a conformal weight-1 primary field with
\begin{align}
    &&[L_n,E_m]&=-mE_{m+n}~,&
\end{align}
for any $n,m\in\Z$. Recall that $\uoa$ is the subspace of $\voa$ annihilated by the $E_m$, $m\geq0$. Observe that for $n\in\{-1,0,1\}$, $m\geq 0$ and $v\in \uoa$ we have
\begin{align*}
    &&E_m L_n v&=(L_nE_m+mE_{m+n})v~.&
\end{align*}
Since $E_mv=0$ and $mE_{m+n}v=0$, this implies $E_mL_nv=0$, which in turn implies $L_nv\in \uoa$. Hence, the M\"{o}bius operators of $\voa$ restrict to M\"{o}bius operators on $\uoa$.
\end{proof}

\begin{remark}\label{rem:mobius-modules}
Proposition \ref{prop:mobius 1} concerns the vertex algebra, that is the case $\mu=0$. For a $\voa$-module $M$ in the category $\Cat^\mu$ of Section \ref{sec:cat}, the same computation shows that $L_0$ and $L_1$ preserve the subspace $\X^\mu(M)$, but for $x\in\X^\mu(M)$ we find $E_1L_{-1}x=E_0x=\mu x$, so $L_{-1}$ does not preserve it unless $\mu=0$. The operators that do preserve $\X^\mu(M)$ are
\begin{align*}
    &&L^{(\mu)}_n&=L_n-\mu N_n+\mu^2\delta_{n,0}~,& n&\in\{-1,0,1\}~.&
\end{align*}
They satisfy the relations of $\mathfrak{sl}_2$, and $[L^{(\mu)}_{-1},\psi^\pm(z)]=(\partial_z\mp\mu z^{-1})\psi^\pm(z)$: translation acts through the covariant derivative of the connection $\mu\,dz/z$. The first computation applies to any operator $L_{-1}$ on $\X^\mu(M)$ with $[L_{-1},E(z)]=\partial_zE(z)$, and gives $0=E_1L_{-1}x=\mu x$. Hence for $\mu\neq0$ a non-zero $\X^\mu(M)$ is not a M\"obius module for $\uoa$; its fibre at $\mu\,dz/z$ is of twisted type, in agreement with Lemma \ref{lemma:structure}(3). In particular the theory of vertex tensor categories recalled in Section \ref{sec:simple-currents} does not apply to the objects of $\tCat^\mu$ directly, and none of the functors $\X^\mu$, $\Y$, $\z^\mu$ is shown in this paper to be a vertex tensor functor.
\end{remark}

Similarly to $\uoa$, the vertex superalgebra $\woa$ is not conformal, but has a M\"{o}bius structure.
\begin{proposition}\label{prop:mobius 2}
The vertex superalgebra $\woa$ has a M\"{o}bius structure that is compatible with the M\"{o}bius structures of $\uoa$ and $\voa$.
\end{proposition}
\begin{proof}
    Recall that $\woa$ is constructed by tensoring $\uoa$ with $\tPi$ and taking $\abgrp$-invariants. The factor $\tPi$ is conformal (although not a VOA), with Virasoro field given by
\begin{align*}
    &&L^{\tPi}(z)&=:CD:(z)~.&
\end{align*}
It follows then that $\uoa\otimes \tPi$ has a M\"{o}bius structure inherited from the M\"{o}bius structures of its tensor factors. In particular, the M\"{o}bius operators are given by the $\pm1$ and 0 modes of
\begin{align*}
    &&L'(z)&=(L+L^{\tPi})(z)~,&
\end{align*}
where $L(z)$ is the Virasoro field of $\voa$ whose M\"{o}bius modes we restrict to $\uoa$. For this to descend to a M\"{o}bius structure on $\woa$, we must show that the action of these modes is $\abgrp$-equivariant. An element $\tau=e^{t}\in\abgrp$ acts on $\uoa\otimes\tPi$ by the operator $e^{tN_0}\otimes e^{-tD_0}$. Then observe that
\begin{align*}
    &&[L'_m,N_0]&=[L_m,N_0]=0~,& [L'_m,D_0]&=[L^{\tPi}_m,D_0]=0~.&
\end{align*}
It follows that the M\"{o}bius operators are $\abgrp$-equivariant and hence $\woa$ inherits a M\"{o}bius structure from $\uoa$ and $\tPi$. It is compatible with that of $\voa$: since $e^{\pm\gamma}$ is primary of weight zero for $L^{\tPi}$, the generators $\phi^\pm$, $E'$, $N'$ of \eqref{eqn:primed-sf} are, like $\psi^\pm$, $E$, $N$ (Proposition \ref{prop:virasoro}), primary of weight one, so the copy of $\voa$ that they generate carries the M\"obius structure of Proposition \ref{prop:virasoro}.
\end{proof}

\section{Relation to 3d $\mathcal{N}=4$ theories}\label{app:3d}

\subsection{Motivation}

Boundary V(O)SAs of 3d $\mathcal{N}=4$ theories provide a rich playground where to study vertex superalgebras with large centres. An $A$-twisted theory $\mathcal{T}^A$ on a half-space supports a VOSA $\mathcal{V}^A$ at a suitable boundary, and one expects the braided tensor category of line operators $\mathcal{C}^A$ in $\mathcal{T}^A$ to be a category of representations of $\mathcal{V}^A$. Holomorphic symplectic automorphisms of the Coulomb branch $\mathcal{M}_C$ commuting with its conical $\mathbb{C}^\times$-action may descend to a group $G^{out}\cong \mathrm{Aut}_{\mathbb{C}^\times}(\mathcal{M}_C)$ of non-inner automorphisms of $\mathcal{V}^A$, a fact that is reflected in the identification
\begin{equation*}
\mathrm{Ext}_{\mathcal{C}^A}^\bullet (\mathcal{V}^A,\mathcal{V}^A)\cong \mathbb{C}[\mathcal{M}_C]~,
\end{equation*}
which is believed to hold when $\mathcal{M}_C$ is a conical symplectic singularity \cite{costelloVertexOperatorAlgebras2019,costelloHiggsCoulombBranches2018,Creutzig:2021ext}, with $\mathcal{M}_C$ as in \cite{Braverman:2016wma}. Thus one may hope to control the vacuum self-extensions of $\mathcal{V}^A$ by coupling the VOSA to background flat connections: for sufficiently generic ones, one may hope to restrict the allowed functions to functions on a discrete set of fixed points in $\mathcal{M}_C$, thereby reducing vacuum self-extensions to $\mathbb{C}$. For rigid tensor categories of modules for $C_2$-cofinite VOSAs, this would be sufficient to prove that the generic fibres are semisimple. On the other side, the Higgs branch $\mathcal{M}_H$ is expected to be the associated variety of $\mathcal{V}^A$, by the Higgs branch conjecture of Beem and one of the authors \cite{beemFreeFieldRealisation2023}, further investigated by the last two authors \cite{FS2026} and extended by one of the authors from a sheaf perspective in~\cite{Arakawa:2026nut}; its symplectic automorphisms are expected to descend to inner automorphisms of $\mathcal{V}^A$; and background flat connections for the centre of the Lie algebra of $G^{out}$ are expected to be related to Poisson deformations of $\mathcal{M}_H$. For the theory $T[G]$, Gaiotto has related this structure to the Geometric Langlands correspondence \cite{gaiottoTwistedCompactifications3d2018}.

In this paper we focus on the simplest possible case, where $\mathcal{T}$ is a $U(1)$ gauge theory with one hypermultiplet. Here $\mathcal{M}_H$ is a point, $\mathcal{M}_C\cong \mathbb{C}^2$, and
\begin{equation*}
    \mathcal{V}^A \cong \SF \cong V^1(\mathfrak{psl}(1|1))~,
\end{equation*}
the vertex superalgebra of symplectic fermions, whose category of modules is notoriously non-semisimple due to the vacuum self-extensions \cite[\S8.4, example $\rho=0$; Thm.~8.32; Prop.~8.39]{ballin3dMirrorSymmetry2023}
\begin{equation}\label{eq:intro-ext}
    \mathbb{C}[\mathcal{M}_C] \cong \mathbb{C}[u,v] \cong \mathrm{Ext}^{\bullet} (\SF,\SF)~.
\end{equation}
From the bulk gauge theory description, $\SF$ is the BRST reduction of a symplectic boson pair and a pair of free fermions by a $U(1)$ current. A suitable category of representations was constructed in \cite{BN2024}, and then extended to all abelian gauge theories in \cite{ballin3dMirrorSymmetry2023}. The Lie algebra of outer automorphisms of $\mathcal{V}^A$ is $\mathfrak{sl}_2$, acting linearly on $\mathcal{M}_C\cong\mathbb{C}^2$. In this paper we couple $\mathcal{V}^A$ to background flat connections for the maximal torus $\abgrp=\mathbb{C}^\times \subset \mathrm{SL}_2$. The gauged algebra $\voa$ of Part \ref{part:II} is the perturbative boundary vertex superalgebra of the $B$-twist of the same theory, and $\SB\otimes\ff$ of Part \ref{part:III} is its non-perturbative completion.

\subsection{Boundary VOSAs}

Given a 3d $\mathcal{N}=4$ quantum field theory with gauge group $G$ and cotangent matter representation $T^*N$, constructions of a VOSA supported on boundaries of the $A$- and $B$-twists of the theory were given in \cite{costelloVertexOperatorAlgebras2019,costelloHiggsCoulombBranches2018}. For such theories with abelian gauge group, a rigorous construction of these two VOSAs was given in \cite{ballin3dMirrorSymmetry2023}. Here we briefly recall these constructions.

Let $G$ be a group isomorphic to $U(1)^r$ for some $r\in\Z_+$ and let $T^*N\cong N\oplus N^*$ be a faithful $G$ representation with $N\cong \C^n$ for some $n\in\Z_+$. The data of the representation can be encoded in a matrix called the \textit{charge matrix} of the theory:
\begin{align*}
    &&\charge: \Z^r&\to \Z^n~.&
\end{align*}
We require that $\charge$ is unimodular, meaning here that every $r\times r$ minor of $\charge$ takes values in $\{ -1,0,1\}$. This matrix fits into a short exact sequence, and there is a dual exact sequence
\begin{align*}
    &&0\to \Z^r&\xrightarrow{\charge}\Z^n \xrightarrow{\sigma}\Z^{n-r}\to0~,& 0\to \Z^{n-r}&\xrightarrow{\charge^\vee} \Z^n\to\Z^r\to0~,&
\end{align*}
where $\charge^\vee=\sigma^T$ defines the mirror theory with gauge group $G^\vee$ isomorphic to $U(1)^{n-r}$ and cotangent matter representation $T^*N^\vee$ with $N^\vee\cong\C^n$. The example we consider deformations of in this paper is 3d SQED with one hypermultiplet, for which we have $r=1$ and $n=1$. The mirror theory hence is that of a single free hypermultiplet.

\paragraph{$A$-twist boundary VOSA.} The Higgs branch of a 3d $\mathcal{N}=4$ gauge theory is given by the algebraic symplectic reduction of the matter representation by the gauge group. Roughly speaking, the boundary VOSA for the $A$-twist is given by the global sections of a sheaf of symplectic bosons and free fermions on the Higgs branch \cite{kuwabaraVertexAlgebrasAssociated2017}, \cite{Arakawa:2026nut}. In practice, this object is best computed via relative BRST cohomology, which we take to be the definition \cite{costelloVertexOperatorAlgebras2019}.

\begin{definition}
The \textbf{$A$-twist boundary VOSA} for an abelian 3d $\mathcal{N}=4$ gauge theory with gauge group isomorphic to $U(1)^r$, cotangent matter representation $T^*\C^n$ and unimodular charge matrix $\charge$ is given by the relative BRST cohomology:
\begin{align*}
    &&\mathcal{V}^A_\charge&=H^{\frac{\infty}{2}+\bullet}(\widehat{\mathfrak{gl}}(1)^{\oplus r},\mathfrak{gl}(1)^{\oplus r};\SB^{\otimes n}\otimes \ff^{\otimes n})\cong H^\bullet(C^\bullet_{\mathrm{rel}},Q)~,&
\end{align*}
where the differential is given by
\begin{align*}
    &&Q&=\frac{1}{2\pi i}\oint \sum_{k=1}^r (c^k\otimes J^k)(z)~dz~,& J^k&=\sum_{i=1}^n \charge_{ik}\big( :\!\beta_i\gamma_i\!:+:\!f_i^+f^-_i\!:\big)~,&
\end{align*}
and the relative complex is given by
\begin{align*}
    &&C^\bullet_{\mathrm{rel}}&=\lbrace v\in\SB^{\otimes n}\otimes \ff^{\otimes n}\otimes(bc^{\otimes r})^\bullet\mid b^k_0v=J^k_0v=0,~1\leq k\leq r\rbrace~,&
\end{align*}
with the cohomological grading given by $\deg b^k=-1$ and $\deg c^k=1$, and all other generators in degree zero.
\end{definition}

In \cite{ballin3dMirrorSymmetry2023} the BRST cohomology defining $\mathcal{V}^A_\charge$ was expressed in terms of free field realizations, and shown to be a simple current extension of the $p=2$ singlet algebra tensored with several Heisenberg algebras. In \cite{beemFreeFieldRealisation2023,FS2026}, it was shown for SQED with $n> 2$ hypermultiplets, that is when $r=1$ and $\charge=(1,\dots,1)^T$, that
\begin{align*}
    &&\mathcal{V}^A_{\charge}&\cong L_1(\mathfrak{psl}(n|n))~,&
\end{align*}
which is a simple current extension of the even $L_1(\mathfrak{sl}(n))\otimes L_{-1}(\mathfrak{sl}(n))$ subalgebra.

\paragraph{$B$-twist boundary VOSA.} The perturbative $B$-twist is equivalent to a perturbative Chern-Simons theory \cite{costelloHiggsCoulombBranches2018,Garner2023,Garner2024}, and hence the perturbative boundary VOSA may be defined using the data of Chern-Simons theory. This vertex superalgebra is a Kac-Moody VOSA for the $\Z$-graded Lie superalgebra given by
\begin{align*}
    &&\g_\charge&=T^*(\mathfrak{h}\oplus \varPi N)\cong \mathfrak{h}\oplus\varPi( N\oplus N^*)\oplus\mathfrak{h}^*~,&
\end{align*}
where $\mathfrak{h}$ is an abelian Lie algebra of dimension $r$, $T^*N\cong T^*\C^n$ is the matter representation, $\varPi$ is the odd parity shift operator, and $\mathfrak{h}^*$ is the coadjoint representation of $\mathfrak{h}$. The component $\mathfrak{h}$ is in degree zero, $\varPi(N\oplus N^*)$ in degree one, and $\mathfrak{h}^*$ in degree two. The only non-trivial Lie superbracket relations are between the odd elements and the odd elements with $\mathfrak{h}$. The relations, as well as the non-degenerate invariant symmetric pairing required to define a Kac-Moody algebra, are both determined by the choice of $\charge$. The perturbative $B$-twist boundary VOSA is then given by $V^1(\g_\charge)$; for $r=n=1$ this is $\voa$, with the bilinear form that gives the OPEs \eqref{eqn: OPEs}.

This VOSA has a collection of simple modules $U_\mu$ corresponding to monopole operators labelled by gauge group cocharacters $\mu\in\Z^r$. These modules are in fact simple currents \cite{costelloVertexOperatorAlgebras2019,ballin3dMirrorSymmetry2023}, and the full non-perturbative boundary VOSA for the $B$-twist is given by a simple current extension:
\begin{align*}
    &&\mathcal{V}^B_\charge&=\bigoplus_{\mu\in\Z^r} U_\mu~.&
\end{align*}

\printbibliography

\end{document}